\documentclass[11pt,a4paper]{amsart}
\usepackage[T1]{fontenc}
\usepackage{lmodern,amsmath,amssymb,mathtools,mathrsfs,bm}
\usepackage[margin=27mm]{geometry}
\usepackage{microtype,booktabs,longtable}
\usepackage{xcolor}
\usepackage[colorlinks=true,linkcolor=blue,citecolor=blue,urlcolor=blue]{hyperref}
\usepackage{amsmath}
\allowdisplaybreaks[4]
\numberwithin{equation}{section}
\newtheorem{theorem}{Theorem}[section]
\newtheorem{proposition}[theorem]{Proposition}
\newtheorem{lemma}[theorem]{Lemma}
\newtheorem{corollary}[theorem]{Corollary}
\theoremstyle{remark}
\newtheorem{remark}[theorem]{Remark}
\newcommand{\R}{\mathbb R}
\newcommand{\T}{\mathbb T}
\newcommand{\Z}{\mathbb Z}
\newcommand{\C}{\mathbb C}
\newcommand{\dd}{\,\mathrm d}
\newcommand{\ii}{\mathrm i}
\newcommand{\e}{\mathrm e}

\newcommand{\norm}[1]{\left\|#1\right\|}

\newcommand{\nezero}{\neq 0}

\DeclareMathOperator{\Ran}{Ran}
\DeclareMathOperator{\Rea}{Re}

\allowdisplaybreaks[2]
\title[Enhanced dissipation of a sheared magnetic field]{Enhanced dissipation of the sheared magnetic field for the two-dimensional MHD equations}
\author{Nader Masmoudi}
\address{Department of Mathematics, New York University in Abu Dhabi, Saadiyat Island, P.O. Box 129188, Abu Dhabi, United Arab Emirates. Courant Institute of Mathematical Sciences, New York University, 251 Mercer Street, New York, NY 10012, USA,}
\email{masmoudi@cims.nyu.edu}
\author{Weiren Zhao}
\address{Department of Mathematics, New York University in Abu Dhabi, Saadiyat Island, P.O. Box 129188, Abu Dhabi, United Arab Emirates.}
\email{zjzjzwr@126.com, wz19@nyu.edu}
\date{}
\providecommand{\Norm}[2]{\left\|#1\right\|_{#2}}
\providecommand{\CL}[1]{\widetilde L_t^{#1}\mathcal H^s}

\begin{document}
\begin{abstract}
We study the enhanced dissipation caused by the sheared magnetic field and the corresponding stability threshold problem. More precisely, we study the equal viscosity and magnetic resistivity $\nu>0$ near the magnetic shear $(\mathbf U,\mathbf B)=(0,(y,0))$ on $\T\times\R$. We proved that 
the linearized problem has a simple slow eigenvalue of size $-(\nu k^2)^{2/3}$ in each low horizontal mode, while the complementary semigroup decays on the faster scale $(\nu k^2)^{-1/3}$. 
We also proved the $\nu^{3/4}$ stability threshold for perturbations in $H_x^sL_y^2$ with $s>7/6$ and the $\nu^{2/3}$ stability threshold for perturbations in the horizontal Gevrey space $\mathcal{G}_x^{3/2}L_y^2$. We also proved that the size $\nu^{2/3}$ is sharp for nonlinear enhanced dissipation.
\end{abstract}
\maketitle

% Keep the display spacing consistent in the main text and proofs.
\setlength{\abovedisplayskip}{3.5pt plus 1.5pt minus 1pt}
\setlength{\belowdisplayskip}{3.5pt plus 1.5pt minus 1pt}
\setlength{\abovedisplayshortskip}{0pt plus 1pt}
\setlength{\belowdisplayshortskip}{2pt plus 1pt minus .5pt}
\setlength{\jot}{2pt}

\section{Introduction}
In this paper, we consider the MHD posed on $\T=\R/(2\pi\Z)$ 
\begin{equation}\label{eq:full}
\begin{cases}
\partial_t\mathbf U+\mathbf U\cdot\nabla\mathbf U-\nu\Delta\mathbf U+\nabla\mathbf P
 =\mathbf B\cdot\nabla\mathbf B,\\
\partial_t\mathbf B+\mathbf U\cdot\nabla\mathbf B-\mu\Delta\mathbf B
 =\mathbf B\cdot\nabla\mathbf U,\\
\nabla\cdot\mathbf U=\nabla\cdot\mathbf B=0.
\end{cases}
\end{equation}
Here $\mathbf U$ and $\mathbf B$ are the velocity and magnetic field, respectively. The constant $\nu$ is the viscosity and $\mu$ is the magnetic resistivity, which are assumed to be equal throughout this paper, i.e., $\nu=\mu$.
The system has a class of steady states with sheared magnetic fields, namely, 
\begin{align*}
    \mathbf U=(k_f y,0), \quad \mathbf B=(k_my+k_m^0,0)
\end{align*} 
with constant pressure. In this paper, we study the stability of such a steady state with $k_f=0$, $k_m=1$, and $k_m^0=0$. 

\subsection{Historical results}
The stability of magnetohydrodynamic equilibria is a fundamental problem in plasma physics. Classical studies have identified Alfv\'en phase mixing as a mechanism for plasma heating and wave damping in inhomogeneous magnetic fields \cite{hasegawaChen1974phase,heyvaertsPriest1983coronal}. Magnetic fields can also alter the stability of shear flows and lead to magnetic-island formation, as discussed in \cite{stern1963joint,chen1991sufficient,hirota2005resonance}; related instability and island-coalescence phenomena for layered magnetic equilibria have been investigated in \cite{boffetta2000large}. These physical and formal studies motivate the rigorous analysis of long-time dynamics near prescribed velocity and magnetic profiles.

When the magnetic field vanishes $k_m=k_m^0=0$, the two-dimensional Couette flow $(\mathbf U_s,\mathbf B_s)=((y,0),0)$ is a basic equilibrium of the fluid equations. Nonlinear inviscid damping and asymptotic stability for the Euler equations were established in \cite{BM2015}. For the Navier--Stokes equations, enhanced dissipation and viscosity-dependent nonlinear stability thresholds were proved in \cite{BMV2016, MasmoudiZhao2019, liMasmoudiZhao2022asymptotic}.

For the two-dimensional ideal MHD equations ($\nu=\mu=0$), the linearized dynamics depend strongly on the relative strength of the velocity and magnetic shears. Near the affine equilibrium $(\mathbf U_s,\mathbf B_s)=((k_fy,0),(k_my,0))$, Zhai, Zhang, and Zhao \cite{ZhaiZhangZhao2021} rigorously established magnetic-island formation when $|k_f|<|k_m|$, so that linear asymptotic stability fails. For the same family of equilibria with $|k_m|<|k_f|$, Ren, Wei, and Zhang \cite{ren2021long} proved linear damping and destruction of the magnetic island. For more general sheared equilibria satisfying the Stern stability condition $|u_s|\leq |b_s|$, Liu, Masmoudi, Zhai, and Zhao \cite{liu2022linear} studied linear damping and depletion. In the case of zero background velocity and a strictly monotone positive magnetic field, Ren and Zhao \cite{RenZhao2017} proved linear damping in a finite channel. 

For the nonlinear problem near a homogeneous magnetic equilibrium $(\mathbf U_s,\mathbf B_s)=(0,(k_m^0,0))$, $k_m^0>0$, global existence and stability results in ideal and viscous settings can be found in \cite{bardos1988longtime,cai2018global,wei2017global}. For the two-dimensional viscous non-resistive equations ($\nu>0$, $\mu=0$) near a constant magnetic field, Ren, Wu, Xiang, and Zhang \cite{ren2014global} established global existence and decay. 

For the two-dimensional MHD equations near Couette flow in a uniform magnetic field, $(\mathbf U_s,\mathbf B_s)=((y,0),(k_m^0,0))$, $k_m^0>0$, nonlinear stability and stability thresholds have been studied under various assumptions on viscosity and magnetic resistivity; see \cite{dolce2024stability,jin2025stability,knobel2024nonresistive,knobel2025suppression,knobelZillinger2025horizontal,wang2026stability,zhao2024asymptotic}. 

For the two-dimensional viscous non-resistive equations near a nonuniform magnetic equilibrium $(\mathbf U_s,\mathbf B_s)=(0,(b_s(y),0))$, Cai, Han, and Zhao \cite{cai2026global} proved global nonlinear stability for smooth profiles bounded and bounded away from zero, under symmetry assumptions on the perturbations. The present paper instead considers equal positive viscosity and resistivity near the sign-changing magnetic shear $(\mathbf U_s,\mathbf B_s)=(0,(y,0))$, and studies enhanced dissipation and the associated nonlinear stability threshold.

\subsection{Main results}
The background magnetic profile bounded above and bounded away from zero can usually stabilize the system. In this paper, we focus on the case when the background magnetic field changes direction. One of the most important steady states is 
\begin{align*}
    k_m^0=k_f=0\quad \text{and}\quad k_m=1. 
\end{align*}

It is natural to introduce the perturbation $(u, h, p)$. We write
\[
\mathbf U=u,\qquad \mathbf B=(y,0)+h,\qquad \mathbf P=\mathbf P_{\rm s}+p.
\]
Then $(u,h,p)$ solves 
\begin{equation}\label{eq:perturbation}
\begin{cases}
\partial_tu+\nabla p=y\partial_xh+h^y(1,0)+\nu\Delta u-u\cdot\nabla u+h\cdot\nabla h,\\
\partial_th=y\partial_xu-u^y(1,0)+\nu\Delta h-u\cdot\nabla h+h\cdot\nabla u,\\
\nabla\cdot u=\nabla\cdot h=0.
\end{cases}
\end{equation}
Superscripts $x,y$ denote vector components. Subscripts $k$ denote horizontal Fourier modes; in particular
\[
u_0(t,y)=\frac1{2\pi}\int_\T u(t,x,y)\dd x,
\qquad u_{\nezero}=u-u_0,
\]
and similarly for $h$. Finite-energy divergence-free fields satisfy $u_0^y=h_0^y=0$.
The zero-mode unknowns are always $u_0^x,h_0^x$; no normalized vorticity variable is used at $k=0$.

For any field $f$, its horizontal Fourier modes are
\[
f_k(y)=\frac1{2\pi}\int_\T\e^{-\ii kx}f(x,y)\dd x,
\qquad f(x,y)=\sum_{k\in\Z}\e^{\ii kx}f_k(y).
\]
Our full Fourier normalization is
\begin{equation}\label{eq:fourier}
\widehat f(k,\xi)=\frac1{2\pi}\int_{\T\times\R}
 \e^{-\ii(kx+\xi y)}f(x,y)\dd x\dd y,
\qquad
f(x,y)=\frac1{2\pi}\sum_{k\in\Z}\int_\R
 \e^{\ii(kx+\xi y)}\widehat f(k,\xi)\dd\xi.
\end{equation}
For $k\ne0$, we define
\begin{equation}\label{eq:good}
q_k(\xi)=k^2+\xi^2,\quad r_k(\xi)=\sqrt{q_k(\xi)},\quad
a_k=\frac{\widehat\omega_k}{r_k},\quad
b_k=\frac{\widehat j_k}{r_k},\quad G_k=(a_k,b_k)^{\mathsf T},
\end{equation}
where $\omega=\partial_xu^y-\partial_yu^x$ and $j=\partial_xh^y-\partial_yh^x$.
Write $G=(G_k)_{k\ne0}$ for the full nonzero-mode vector. In particular,
\begin{equation}\label{eq:biot}
\begin{aligned}
&\widehat u_k=\frac{\ii(\xi,-k)}{r_k}a_k,
\qquad
\widehat h_k=\frac{\ii(\xi,-k)}{r_k}b_k,\\
&\|G\|_{\mathcal H^s}^2:=\sum_{k\ne0}|k|^{2s}\|G_k\|_2^2
 =\|(u_{\nezero},h_{\nezero})\|_{\dot H_x^sL_y^2}^2.
 \end{aligned}
\end{equation}

For $k\ne0$, the linearized equations for $G_k=(a_k,b_k)^{\mathsf T}$ are
\begin{equation}\label{eq:linear-intro}
\begin{cases}
\partial_t a_k+k\partial_\xi b_k+\dfrac{k\xi}{q_k}b_k
 =-\nu q_k a_k,\\[2mm]
\partial_t b_k+k\partial_\xi a_k-\dfrac{k\xi}{q_k}a_k
 =-\nu q_k b_k.
\end{cases}
\end{equation}

All constants below are independent of $\nu$ and of the horizontal mode, unless stated otherwise.

\begin{theorem}[Linear enhanced dissipation]\label{main:linear}
There are absolute constants $\delta_0\in(0,1)$ and $c,C>0$ with the following properties.
For $k\ne0$, let $\mathbb{S}_{\nu,k}(t)$ be the solution operator associated with the linearized equation \eqref{eq:linear-intro} and let $\delta=\nu k^2$.
Then
\begin{equation}\label{eq:linear-main}
\|\mathbb{S}_{\nu,k}(t)G_k^{\rm in}\|_2
 \le C\e^{-c\delta^{2/3}t}\|G_k^{\rm in}\|_2,
\qquad t\ge0,
\end{equation}
and
\begin{equation}\label{eq:linear-diss-main}
\sqrt\nu\|\e^{c\delta^{2/3}t}r_k \mathbb{S}_{\nu,k}(t)G_k^{\rm in}\|_{L_t^2L_\xi^2}
 \le C\|G_k^{\rm in}\|_2.
\end{equation}
If $0<\delta<\delta_0$, there is a uniformly bounded rank-one spectral projection $P_{\nu,k}$ and a real number $\lambda_{\nu,k}>0$ such that, with $Q_{\nu,k}=I-P_{\nu,k}$,
\begin{equation}\label{eq:split-main}
\mathbb{S}_{\nu,k}(t)G_k^{\rm in}
 =\e^{-\lambda_{\nu,k}t}P_{\nu,k}G_k^{\rm in}
   +\mathbb{S}_{\nu,k}(t)Q_{\nu,k}G_k^{\rm in},\qquad
\|\mathbb{S}_{\nu,k}(t)Q_{\nu,k}\|_{2\to2}
 \le C\e^{-c\delta^{1/3}t},
\end{equation}
where
\begin{equation}\label{eq:lambda-main}
\lambda_{\nu,k}
 =\Lambda_0\delta^{2/3}(1+o(1)),\qquad
\Lambda_0=\frac{2\Gamma(1/6)}{\pi6^{2/3}\Gamma(5/6)}.
\end{equation}
Consequently, the rate $\delta^{2/3}$ in \eqref{eq:linear-main} cannot be improved uniformly on the whole space.
For $\delta\ge\delta_0$, set $P_{\nu,k}=0$ and $Q_{\nu,k}=I$. For every $k\ne0$, the fast evolution also satisfies the time-integrable derivative estimate
\begin{equation}\label{eq:fast-derivative-L1-main}
 \|r_k\mathbb{S}_{\nu,k}(t)Q_{\nu,k}G_k^{\rm in}\|_{L_t^1L_\xi^2}
 \le C\nu^{-2/3}|k|^{-1/3}\|G_k^{\rm in}\|_2.
\end{equation}
The modewise physical-space estimate
\begin{equation}\label{eq:linfty-main}
\|\e^{c\delta^{2/3}t}(u_k,h_k)\|_{L_t^2L_y^\infty}
 \le C\nu^{-1/3}|k|^{-1/6}\|G_k^{\rm in}\|_2
\end{equation}
holds for the linear solution. If $r_kG_k^{\rm in}\in L^2$, then
\begin{equation}\label{eq:growth-main}
\|r_kG_k(t)\|_2
 \le C(1+t)\e^{-c\delta^{2/3}t}\|r_kG_k^{\rm in}\|_2.
\end{equation}
The zero modes solve the one-dimensional heat equation.
\end{theorem}

Throughout the paper, the slow and fast components of $G$ are
\[
 S_k=P_{\nu,k}G_k,\qquad F_k=Q_{\nu,k}G_k,\qquad
 G_k=S_k+F_k\quad(k\ne0).
\]
We write $S=P_\nu G$ and $F=Q_\nu G$ for the corresponding sequences.

\begin{remark}
To the best of our knowledge, this is the first rigorous linear enhanced dissipation result near the sign-changing planar magnetic shear $(\mathbf U,\mathbf B)=(0,(y,0))$ that identifies the sharp slow eigenvalue of order $-(\nu k^2)^{2/3}$ and proves decay of the complementary semigroup on the faster time scale $(\nu k^2)^{-1/3}$. This claim concerns the quantitative spectral splitting and semigroup estimates for this equilibrium; the underlying physical mechanism of Alfv\'en phase mixing has a classical history \cite{hasegawaChen1974phase,heyvaertsPriest1983coronal}.
The enhanced dissipation phenomenon is sometimes referred to by modern authors as the shear-diffusion mechanism. This decay rate is much faster than the diffusive decay of $e^{-\nu t}$. The mechanism leading to the enhanced dissipation is due to mixing. For a mathematical treatment of shear-enhanced dissipation in passive scalar equations, see \cite{BC2017}. A typical example is the linearized equation around the Couette flow 
    \[
    \partial_t \omega+y\partial_x\omega-\nu \Delta \omega=0,
    \qquad
    \partial_t\widehat{\omega}+k\partial_{\xi}\widehat\omega
           +\nu q_k\widehat{\omega}=0.
    \]
    When $\nu=0$, the transport structure $\partial_t\widehat{\omega}+k\partial_{\xi}\widehat\omega $ gives a movement to higher frequencies as $t$ grows. A similar structure also appears in the linearized equations of $(a_k, b_k)$, 
    \begin{equation*}
\begin{cases}
\partial_ta_k+k\partial_\xi b_k+\nu q_ka_k
 =-\dfrac{k\xi}{q_k}b_k,\\
\partial_tb_k+k\partial_\xi a_k+\nu q_kb_k
 =\dfrac{k\xi}{q_k}a_k.
\end{cases}
\end{equation*}
By dropping the right-hand side, the unknowns $a_k\pm b_k$ satisfy the same equation as $\widehat\omega$. Thus we can expect a similar decay scale $(\nu k^2)^{-1/3}$ to the Couette flow case. However, due to the right-hand side, if $\nu=0$, the system has a steady solution $(a_k,b_k)=(0,\frac{1}{\sqrt{k^2+\xi^2}})$ which is expected to slow down the decay when the viscosity is added. The right-hand side creates a tail or feedback to the lower frequencies as the information is sent to the higher frequencies. Our linear result \eqref{eq:split-main} shows that by removing this slow mode, the solution is expected to decay as in the Couette flow case. 
\end{remark}
\begin{remark}
    In our paper, we consider the background velocity to be $0$; then the Stern stability condition holds. Let us now state a generalized Stern stability condition: if there is $c_0$ such that $|u_s-c_0|\leq |b_s|$ for all $y$, then the linearized operator of the ideal MHD equation associated with $(u_s(y),0)$ and $(b_s(y),0)$ has no unstable eigenvalue. 
    
    Let $(u_s(y),0)$ and $(b_s(y),0)$ be the shear flow and the sheared magnetic field such that $\|u_s\|_{C^1}+\|b_s'-1\|_{L^{\infty}}\leq 1/4$. Then by taking $c_0=u(y_*)$ with $y_*$ being such that $b(y_*)=0$, we can easily verify the generalized Stern stability condition. Therefore, the linearized operator of ideal MHD associated with $(u_s(y),0)$ and $(b_s(y),0)$ has no unstable eigenvalue. 
\end{remark}

\begin{theorem}[Nonlinear stability]\label{main:nonlinear}
Fix $s>7/6$. There exist $\nu_0,c_s,C_s,\gamma>0$ such that the
following holds for $0<\nu\le\nu_0$. Let real divergence-free initial
perturbations satisfy
\[
 \epsilon_{\rm in}:=
 \|G^{\rm in}\|_{\mathcal H^s}
 +\|(u_0^{x,\rm in},h_0^{x,\rm in})\|_{L_y^2}
 \le c_s\nu^{3/4}.
\]
Then \eqref{eq:perturbation} has a global mild solution satisfying
the following estimates for all $t\in (0,\infty)$:
\par\noindent\textit{Slow mode control.}
\begin{align}
&\left(\sum_{k\ne0}|k|^{2s}
 \|WS_k\|_{L_t^\infty L_\xi^2}^{\,2}\right)^{1/2}
 +\nu^{2/3}\left(\sum_{k\ne0}|k|^{2s+8/3}
 \|WS_k\|_{L_t^1L_\xi^2}^{\,2}\right)^{1/2}
 \le C_s\epsilon_{\rm in},\label{eq:main-slow-explicit}
\end{align}
\noindent\textit{Fast mode control.}
\begin{align}
&\left(\sum_{k\ne0}|k|^{2s}
 \|WF_k\|_{L_t^\infty L_\xi^2}^{\,2}\right)^{1/2}
 +\nu^{1/6}\left(\sum_{k\ne0}|k|^{2s+2/3}
 \|WF_k\|_{L_t^2L_\xi^2}^{\,2}\right)^{1/2}
 \notag\\
&\quad+\sqrt\nu\left(\sum_{k\ne0}|k|^{2s}
 \|r_kWF_k\|_{L_t^2L_\xi^2}^{\,2}\right)^{1/2}
 +\sqrt\nu\left(\sum_{k\ne0}|k|^{2s+2}
 \|WF_k\|_{L_t^{4/3}L_\xi^2}^{\,2}\right)^{1/2}
 \le C_s\epsilon_{\rm in},\label{eq:main-fast-explicit}
\end{align}
\noindent\textit{Zero mode control.}
\begin{align}
&\|(u_0^x,h_0^x)\|_{L_t^\infty L_y^2}
 +\sqrt\nu\|\partial_y(u_0^x,h_0^x)\|_{L_t^2L_y^2}
 \le C_s\epsilon_{\rm in}.\label{eq:main-mean-explicit}
\end{align}
Here $W(t)=e^{\gamma\nu^{2/3}t}$, and $S_k,F_k$ are the spectral
components of $G_k$ from \eqref{eq:good}.
In particular,
\[
 \|(u_{\ne0},h_{\ne0})(t)\|_{H_x^sL_y^2}
 \le C_s\epsilon_{\rm in}e^{-\gamma\nu^{2/3}t},
 \qquad t\ge0.
\]
\end{theorem}
\begin{remark}
The second term of \eqref{eq:main-fast-explicit} shows the faster
time integrability of the fast component. Indeed,
\eqref{eq:main-slow-explicit}, by interpolation, implies
\[
 \nu^{1/3}\left(\sum_{k\ne0}|k|^{2s+4/3}
       \|WS_k\|_{L_t^2L_\xi^2}^{\,2}\right)^{1/2}
 \le C_s\epsilon_{\rm in}.
\]
Thus the slow $L_t^2$ bound has the factor
$(\nu k^2)^{-1/3}$, whereas the fast $L_t^2$ bound has only
$(\nu k^2)^{-1/6}$. These are the square roots of the respective
linear time scales $(\nu k^2)^{-2/3}$ and
$(\nu k^2)^{-1/3}$. For $\nu k^2\ll1$, the fast time-integral
loss is therefore smaller. The common viscous derivative term
with coefficient $\sqrt\nu$ is a dissipation estimate and does
not by itself distinguish these two time scales; the horizontal
$L_t^{4/3}$ derivative bound is also available for the slow component.
The shared weight $W=e^{\gamma\nu^{2/3}t}$ reflects the decay of the
full nonlinear solution. The estimate does not assert that the
nonlinearly forced fast component has the faster exponential weight
of its homogeneous linear evolution.
\end{remark}

The splitting of the fast mode and slow mode helps obtain a better stability threshold. Indeed, without such splitting, by directly applying the linear estimates in Theorem \ref{main:linear}, we have the following proposition. 
\begin{proposition}\label{main:unsplit}
Fix $s>1/3$. There exist $\nu_0,c_s,C_s,\gamma>0$ such that,
for $0<\nu\le\nu_0$, real divergence-free initial perturbations with
\begin{equation}\label{eq:initial-size}
 \epsilon_{\rm in}:=\|G^{\rm in}\|_{\mathcal H^s}
 +\|(u_0^{x,\rm in},h_0^{x,\rm in})\|_{L_y^2}
 \le c_s\nu^{5/6}
\end{equation}
admit a global mild solution satisfying
\begin{align}
 \|(u_{\ne0},h_{\ne0})(t)\|_{H_x^sL_y^2}
 &\le C_s\epsilon_{\rm in}e^{-\gamma\nu^{2/3}t},
 \label{eq:nl-decay}\\
 \|(u_0^x,h_0^x)\|_{L_t^\infty L_y^2}
 +\sqrt\nu\|\partial_y(u_0^x,h_0^x)\|_{L_t^2L_y^2}
 +\nu^{1/4}\|(u_0^x,h_0^x)\|_{L_t^4L_y^\infty}
 &\le C_s\epsilon_{\rm in}.\label{eq:nl-mean}
\end{align}
\end{proposition}

\begin{theorem}[Nonlinear stability with horizontal Gevrey regularity]
\label{main:gevrey}
Fix $s>5/2$ and $\tau(0)>0$. There exist $\nu_0,c,C,\gamma>0$, depending
only on $s$ and $\tau(0)$, such that for $0<\nu\le\nu_0$ real divergence-free
initial data satisfying
\[
 \epsilon_{\rm in}:=
 \left(\sum_{k\ne0}|k|^{2s}e^{2\tau(0)|k|^{2/3}}\|G_k^{\rm in}\|_2^2
 \right)^{1/2}
 +\|(u_0^{x,\rm in},h_0^{x,\rm in})\|_{L_y^2}
 \le c\nu^{2/3}
\]
give a global mild solution of \eqref{eq:perturbation}. There exists a
nonincreasing, locally absolutely continuous Gevrey radius $\tau(t)$
with $\tau(t)\ge\tau(0)/2$. With $W=e^{\gamma\nu^{2/3}t}$,
the slow and fast components satisfy
\begin{align}
 &\|We^{\tau(t)|D_x|^{2/3}}S\|_{\widetilde L_t^\infty\mathcal H^s}
 +\nu^{1/3}\||k|^{2/3}We^{\tau(t)|D_x|^{2/3}}S\|
     _{\widetilde L_t^2\mathcal H^s}
 \le C\epsilon_{\rm in},\label{eq:gevrey-slow}\\
 &\|We^{\tau(t)|D_x|^{2/3}}F\|_{\widetilde L_t^\infty\mathcal H^s}
 +\nu^{1/6}\||k|^{1/3}We^{\tau(t)|D_x|^{2/3}}F\|
     _{\widetilde L_t^2\mathcal H^s} \notag\\
 &\qquad+\sqrt\nu\|r_kWe^{\tau(t)|D_x|^{2/3}}F_k\|
     _{\widetilde L_t^2\mathcal H^s}
 \le C\epsilon_{\rm in},\label{eq:gevrey-fast}\\
 &\|(u_0^x,h_0^x)\|_{L_t^\infty L_y^2}
 +\sqrt\nu\|\partial_y(u_0^x,h_0^x)\|_{L_t^2L_y^2}
 \le C\epsilon_{\rm in}.\label{eq:gevrey-mean}
\end{align}
The time norms are over $(0,\infty)$, with
\[
 \|f\|_{\widetilde L_t^p\mathcal H^s}
 =\left(\sum_{k\ne0}|k|^{2s}\|f_k\|_{L_t^pL_\xi^2}^2\right)^{1/2}.
\]
\end{theorem}

\begin{theorem}[Sharpness of the enhanced dissipation threshold]
\label{main:sharpness}
Fix $s>5/2$ and $\tau(0)>0$, and let $\epsilon_{\rm in}$ be the
initial norm in Theorem~\ref{main:gevrey}. There exist
$\nu_0,\epsilon_0,c,C>0$ such that for every $0<\nu\le\nu_0$ and
$0<\epsilon\le\epsilon_0$ there are smooth real divergence-free data for
\eqref{eq:perturbation} satisfying
\[
\begin{aligned}
 G_k^{\rm in}&=0\quad (|k|\ne1,\ k\ne0),&
 Q_{\nu,k}G_k^{\rm in}&=0\quad(k\ne0),\\
 (u_0^{x,\rm in},h_0^{x,\rm in})&=0,&
 \epsilon_{\rm in}&\in[C^{-1}\epsilon,C\epsilon] .
\end{aligned}
\]
The corresponding solution exists globally and satisfies
\begin{equation}\label{eq:sharp-nonzero-lower}
 \inf_{0\le t\le c\sqrt{\epsilon}/\nu}
     \|h_{\nezero}(t)\|_{L^2(\T\times\R)}\ge c\epsilon.
\end{equation}
On the same interval, the slow mode $S=P_\nu G$ and the fast mode
$F=Q_\nu G$ satisfy
\begin{equation}\label{eq:sharp-fast-ratio}
 \frac{\|F(t)\|_2}{\|S(t)\|_2}
 \le C\left(\nu^{1/6}+\epsilon^{1/4}
              +\left(\frac{\nu t}{\sqrt\epsilon}\right)^{1/2}\right),
 \qquad 0\le t\le c\sqrt\epsilon/\nu. 
\end{equation}
Consequently, for any $\beta<2/3$, the condition
$\epsilon_{\rm in}\le c_*\nu^\beta$ with $c_*>0$ cannot guarantee
\begin{equation}\label{eq:sharp-ed}
 \|(u_{\nezero},h_{\nezero})(t)\|_{L^2(\T\times\R)}
 \le C_*\epsilon_{\rm in}\e^{-\gamma\nu^{2/3}t}\quad(t\ge0)
\end{equation}
with $C_*,\gamma>0$ independent of $\nu$.
\end{theorem}
\begin{remark}
Theorem \ref{main:sharpness} not only proves the sharpness of the $\nu^{2/3}$ size for the nonlinear enhanced dissipation, but also shows that if the magnetic island formed and dominated by the slow mode $S(t)$ survives for $t\leq c\sqrt{\epsilon}/\nu\gg \nu^{-2/3}$ if $\epsilon \gg \nu^{2/3}$. 
\end{remark}

\subsection{Main ideas}
\subsubsection{Linear analysis and the \texorpdfstring{$\nu^{5/6}$}{nu^(5/6)} threshold}
The linear analysis begins with the normalized variables $G_k$ in
\eqref{eq:good}. The unitary change of variables $\zeta=\xi/k$
reduces each horizontal mode to the same first-order system
$L_\delta=-\mathcal A-\delta V$, with $\delta=\nu k^2$ and
$V=1+\zeta^2$. Skew-adjointness of $\mathcal A$ gives the exact
energy identity \eqref{eq:energy}, but that identity alone does not
quantify the transfer to the frequencies where diffusion is stronger.
Moreover, the inviscid system has the stationary state
$(0,V^{-1/2})^{\mathsf T}$. This state distinguishes the problem
from the uncoupled shear-transport equations and leads to a slower dissipation scale.

The first step is a bounded hypocoercive energy on the full space.
We add a small off-diagonal multiplier correction to the $L^2$
energy, localized to $|\zeta|\lesssim\delta^{-1/3}$. Its commutator
with $\mathcal A$ controls the central region, while $\delta V$
controls the exterior. The correction remains uniformly bounded
because its coefficient is $\delta^{2/3}$ and the multiplier has
size $O(\delta^{-2/3})$. The resulting differential inequality
gives decay at rate $\delta^{2/3}$ together with the weighted
viscous dissipation estimate. Commuting the equation with the
derivative weight also gives the linear-in-time growth bound in
\eqref{eq:growth-main}.

The second step identifies the mode responsible for this slower
rate. We solve the eigenvalue ODE with its normalization at the
origin and construct the solution decaying at infinity. On the
outer scale $|\zeta|\sim\delta^{-1/3}$, the leading recessive
profile is described by a modified Bessel function. Matching
these solutions through the Evans function gives a simple
eigenvalue $-\lambda_{\nu,k}$ with the asymptotic constant in
\eqref{eq:lambda-main}. The eigenfunction converges in $L^2$ to
the inviscid stationary state. Its weighted norm satisfies
$\|\sqrt V\Phi_\delta\|_2\approx \delta^{-1/6}$; hence the eigenvalue energy identity gives
$\lambda_\delta\approx \delta\|\sqrt V\Phi_\delta\|_2^2
\approx \delta^{2/3}$. The slow eigenfunction thus fixes the order of the
full-space decay rate as $\delta\to0$.

The third step estimates the complement of this eigenmode.
The factorization of the inviscid operator reduces its continuous
spectral representation to the scalar Schr\"odinger operator
$-\partial_\zeta^2+V^{-2}$. Uniform bounds for the normalized
scattering states yield a localized spectral estimate. The
condition $P_\delta f=0$ is orthogonality to the adjoint slow
eigenfunction; its convergence to the inviscid stationary state
removes the remaining stationary component. Combining the local
estimate with viscous control outside
$|\zeta|\lesssim\delta^{-1/3}$ gives the projected resolvent bound
of size $\delta^{-1/3}$ in Section~\ref{sec:resolvent}, and thus
fast semigroup decay at rate $\delta^{1/3}$.

Finally, fast decay and the energy identity give the spacetime
estimates needed in the nonlinear argument. The fast $L_t^2$
energy norm costs only $(\nu k^2)^{-1/6}$, compared with
$(\nu k^2)^{-1/3}$ for the slow mode. Combining exponentially
weighted viscous dissipation with Cauchy--Schwarz in time gives
the fast derivative $L_t^1$ estimate
\eqref{eq:fast-derivative-L1-main}. For an $L_t^2$ external force,
the corresponding $L_t^2$-to-energy estimate on the fast subspace has factor $(\nu k^2)^{-1/6}$, compared with $(\nu k^2)^{-1/3}$ for the slow convolution into $L_t^\infty L_\xi^2$. The physical-space slow-profile bounds are obtained
using the parity and oscillatory structure of Fourier inversion,
rather than absolute Fourier integration, which avoids an
unnecessary logarithmic loss. Together, these estimates retain
the two distinct linear time scales in the nonlinear proof.

Estimating the nonlinear forcing together on the slow and fast spectral subspaces gives the sufficient smallness condition $\epsilon_{\rm in}\lesssim\nu^{5/6}$. For example, the term $h^{y,\rm sl}_{\ne0}\partial_yh_0^x$ pairs a slow $L_t^2$ factor of size $\nu^{-1/3}$ with mean dissipation of size $\nu^{-1/2}$. Their product produces the loss $\nu^{-5/6}$. Section~\ref{sec:nonlinear} records this unsplit argument. This restriction concerns that forcing estimate, rather than a sharp obstruction for the nonlinear equation.

\subsubsection{The \texorpdfstring{$\nu^{3/4}$}{nu^(3/4)} threshold}
To obtain the threshold $\nu^{3/4}$, we estimate the slow projected forcing and the Duhamel evolution on the fast subspace separately. Time norms are taken within each horizontal mode before the weighted square sum. In particular, the slow horizontal derivative satisfies a modewise $L_t^{4/3}$ estimate with loss $\nu^{-1/2}$. By Lemma~\ref{spectral:physical-gradient}, the gradient of the physical adjoint slow profile has an $L_y^1$ bound of size $|k|^{1/2}$, uniformly in $\nu$. Writing the nonlinear interaction in divergence form and integrating by parts in the slow projection transfers the derivative from the interacting fields to this adjoint profile. The transferred derivative costs $|k|^{1/2}$ on the adjoint, with a constant uniform in $\nu$. This applies to the slow projection of both slow--slow and slow--fast interactions; their remaining bounds use the physical slow-mode $L_y^\infty$ estimate of Lemma~\ref{spectral:physical}, together with the fast-mode interpolation estimates, time integrability, and horizontal frequency summation. On the fast subspace, the $L_t^2$-to-energy bound has factor $(\nu k^2)^{-1/6}$, and an $L_t^{8/7}$ source controls the horizontal
$L_t^{4/3}$ norm by time convolution. The horizontal convolution
constants are uniform in $\nu$. In the $L_t^2$ source estimates the
slow spectral support $|k|\lesssim\nu^{-1/2}$ is used to bound residual
frequency powers, for example $|k|^{1/6}\lesssim\nu^{-1/12}$.
Combined with the time estimates, this gives the quadratic bound
with loss $\nu^{-3/4}$.

The mean is controlled by its energy and dissipation. One-dimensional Gagliardo--Nirenberg gives its $L_t^4L_y^\infty$ norm with loss $\nu^{-1/4}$, which pairs with the horizontal $L_t^{4/3}$ derivative of the nonzero modes. The cancellation of the velocity mean flux from two slow modes and the improved velocity time integral give the zero-mode energy bound with loss $\nu^{-2/3}$. These estimates close the global bootstrap at $\epsilon_{\rm in}\le c_s\nu^{3/4}$.

\subsubsection{The Gevrey threshold \texorpdfstring{$\nu^{2/3}$}{nu^(2/3)}}
For $k=\ell+m\ne0$, order the frequencies by $0<|\ell|\le |m|$.
The terms slow--fast and fast--slow refer to this frequency order.
Both orders in $(N_a,N_b)_k$ are included.

\emph{Interactions that talk to slow.}
Integration by parts in the dual pairing moves the derivative onto
the adjoint slow profile. The $L_y^1$ gradient estimate in
Lemma~\ref{spectral:physical-gradient} then gives
\[
 \big|\langle P_{\nu,k}(N_a,N_b)_k(G_\ell^{(1)},G_m^{(2)}),
                    S_k\rangle\big|
 \lesssim |k|^{1/2}\|S_k\|_2
       \|(u_\ell^{(1)},h_\ell^{(1)})\|_{L_y^\infty}
       \|(u_m^{(2)},h_m^{(2)})\|_{L_y^\infty}.
\]
Here $G_j^{(i)}$ denotes the slow or fast component and
$(u_j^{(i)},h_j^{(i)})$ its physical fields.
The four cases are
\emph{slow--slow talks to slow} (Lemma~\ref{lem:gevrey-ss-projection}),
\emph{slow--fast talks to slow} (Lemma~\ref{lem:gevrey-sg-projection}),
\emph{fast--slow talks to slow} (Lemma~\ref{lem:gevrey-gs-projection}),
and \emph{fast--fast talks to slow} (Lemma~\ref{lem:gevrey-gg-projection}).
At fixed frequencies, each of the two $L_t^2$ factors costs
$\nu^{-1/3}$, either from slow decay or from interpolation
of the fast physical field in $L_t^2L_y^\infty$.

\emph{Interactions that talk to fast.}
Lemma~\ref{lem:gevrey-fast-horizontal} treats all four cases.
For instance, \emph{slow--slow talks to fast} includes the vertical
term $h_\ell^{y,\rm sl}\partial_y h_m^{\rm sl}$ tested against
the fast component. With the advecting field in $L_t^\infty L_y^\infty$,
the differentiated field and $F_k$ cost $\nu^{-1/2}$ and
$\nu^{-1/6}$ in $L_t^2$, respectively. The same count applies to
the vertical terms in the other three cases.

\emph{Interactions with the zero mode.}
In Lemma~\ref{lem:gevrey-mean}, a vertical derivative on the zero
mode costs $\nu^{-1/2}$ and a fast factor costs $\nu^{-1/6}$ in
$L_t^2$. In the slow-only case, the $u_0^x$ terms cancel in the
real energy and the slow velocity gain gives
$\nu^{1/6}\nu^{-1/2}\nu^{-1/3}=\nu^{-2/3}$.
When opposite frequencies talk to the zero mode, the slow--slow
velocity flux vanishes. The remaining flux costs $\nu^{-1/6}$
in $L_t^2$, followed by $\nu^{-1/2}$ from the heat energy estimate.
Thus the fixed-frequency estimates lose at most $\nu^{-2/3}$,
giving the data scale $\epsilon_{\rm in}\lesssim\nu^{2/3}$.

\emph{Horizontal derivative loss.}
The terms \emph{fast--slow talks to fast} and
\emph{fast--fast talks to fast} include
$h_\ell^{x,\rm fa}\ii m h_m^{\rm sl}$ and
$h_\ell^{x,\rm fa}\ii m h_m^{\rm fa}$, respectively.
For $|\ell|\ll |m|\simeq |k|$, we have $\|h_{\ell}^{x,\rm fa}\|_{L^2L^{\infty}_y}\lesssim \|\partial_yh_{\ell}^{x,\rm fa}\|_{L^2L^{2}_y}^{1/2}\|h_{\ell}^{x,\rm fa}\|_{L^2L^{2}_y}^{1/2}$, and then
\[
 \frac{|m|}{(\nu k^2)^{1/6}\nu^{1/4+1/12}}
 \lesssim \nu^{-2/3}|m|^{2/3}.
\]
At this $\nu^{-2/3}$ loss, the weight $e^{\tau(t)|m|^{2/3}}$
supplies $(-\tau'(t))|m|^{2/3}$ in the energy, giving the
Gevrey-$3/2$ exponent. The corresponding radius loss is
$O(\nu^{-4/3}\epsilon_{\rm in}^2)$ by \eqref{eq:gevrey-radius-budget}.

To study the Gevrey stability, we introduced the solution operator involved energy argument: 
\[
 \mathcal{E}(t)=\sum_{k\ne0}|k|^{2s}W^2 e^{2\tau(t)|k|^{2/3}}
 \left[\|S_k\|_2^2+\|F_k\|_2^2+
   \big((\nu k^2)^{1/3}+\nu k^2\big)
   \int_0^\infty\|\mathbb{S}_{\nu,k}(r)F_k\|_2^2\,dr\right].
\]
The last term $(\nu k^2)^{1/3}
   \int_0^\infty\|\mathbb{S}_{\nu,k}(r)F_k\|_2^2\,dr$ gives the enhanced dissipation. We refer to Section \ref{sec:gevrey} for more details. 

\subsubsection{Sharpness for enhanced dissipation}
We take the slow pair $k=\pm1$ of size $\epsilon$, with $F(0)=0$ and
$(u_0^x,h_0^x)(0)=0$. Write $\Phi=-y^2/2+\phi$ for the total magnetic
flux and $\Phi_0=-y^2/2+\phi_0$ for its horizontal average. Initially
the positive flux lies in a strip of width $O(\sqrt{\epsilon})$
where the perturbation balances the quadratic background. The same
square-root scale appears in Rutherford's calculation of the
magnetic island width
\cite[pp.~1903 and 1906]{rutherford1973tearing}.

First, we study $C_0(t)=\int_{\T\times\R}\Phi_+^2\,\dd x\dd y$.
The convexity of $a\mapsto(a_+)^2$ gives Jensen's inequality at
each $y$,
\[
 (\Phi_0(t,y))_+^2
 \le\frac{1}{2\pi}\int_\T(\Phi(t,x,y))_+^2\,\dd x,\qquad
 2\pi\int_\R(\Phi_0(t,y))_+^2\,\dd y\le C_0(t).
\]
The near conservation of $C_0$ then keeps $\Phi_0$ below $4\epsilon/5$
on $0\le t\le c\sqrt{\epsilon}/\nu$ by \eqref{eq:sharp-mean-gap}
in Lemma~\ref{lem:sharp-lower}.

We next take $C_{4/5}(t)=\int_{\T\times\R}(\Phi-4\epsilon/5)_+^2\,\dd x\dd y$.
By the mean flux gap, only the nonzero magnetic potential can
raise the total flux above this level, namely,
\[
 \Phi(t,x,y)-\frac{4\epsilon}{5}
 =\phi_{\nezero}(t,x,y)+\Phi_0(t,y)-\frac{4\epsilon}{5}
 \le \phi_{\nezero}(t,x,y)-c\epsilon-\frac{y^2}{4}.
\]
The trace estimate gives
$C_{4/5}(t)\lesssim\epsilon^{-3/2}\|h_{\nezero}(t)\|_2^4$
by \eqref{eq:sharp-high-flux}, while its initial value is of order
$\epsilon^{5/2}$.

Faraco and Lindberg used conservation of the mean-square magnetic
potential to bound the magnetic $L^2$ norm from below in periodic
ideal two-dimensional MHD \cite[Corollary~1.2]{faracoLindberg2018subsolutions}.
Here Lemma~\ref{lem:sharp-flux-integrals} bounds the drift of
$\sqrt{C_z}$ by $C\epsilon\sqrt{\nu t}$ for $z=0,4/5$. On
$0\le t\le c\sqrt{\epsilon}/\nu$ with $c$ small, this preserves
the lower bound $C_{4/5}(t)\gtrsim\epsilon^{5/2}$.
Together with \eqref{eq:sharp-high-flux} this gives
$\|h_{\nezero}(t)\|_2\gtrsim\epsilon$ throughout the interval.
For $\epsilon\gg\nu^{2/3}$ its length is much greater than the
enhanced dissipation time $\nu^{-2/3}$.

The magnetic potential at $y=0$ also records the ideal slow component,
namely,
\[
 \phi_k(t,0)=-\frac1{2\pi}
 \left\langle G_k(t),\binom{0}{r_k^{-1}}\right\rangle_{L_\xi^2},
 \qquad k\ne0 .
\]
Since $F_k=Q_{\nu,k}G_k$ is orthogonal to the viscous adjoint slow
profile, its trace is controlled by the difference between the adjoint
and ideal profiles. Lemma~\ref{lem:sharp-fast-trace} gives
\[
 \|\phi^{\rm fa}(t,\cdot,0)\|_{L_x^2}
 \lesssim\nu^{1/6}\|F(t)\|_2 .
\]
Conversely, harmonic extension reconstructs the ideal slow field
from its trace. It minimizes the magnetic energy at fixed trace
(Remark~\ref{rem:sharp-harmonic-minimizer}), with minimum
$2|k||\phi_k(t,0)|^2$ in mode $k$ for normalized horizontal measure.

This minimizing property separates the ideal slow field in the energy.
At $k=\pm1$, we subtract the energy of the two minimizing extensions
from the initial energy to define the defect $E^d(t)$ in
\eqref{eq:sharp-defect}. By orthogonality, the resulting gap accounts
for the energy dissipated up to time $t$ and the squared $L^2$ distance
to the ideal slow field with these traces. Since $Q_\nu$ is
$O(\nu^{1/6})$ on the ideal first harmonics, this gap controls the
viscous fast component by Lemma~\ref{lem:sharp-energy-defect}.
The use of an energy gap relative to a minimizing profile also
appears in the work of Otto and Westdickenberg on relaxation to a
kink in the one-dimensional Cahn--Hilliard equation
\cite{ottoWestdickenberg2014relaxation}.

To control the defect, we use the moments $\widetilde C_z(t)$ with
power $3/2$ from Lemma~\ref{lem:sharp-three-halves-flux}. Integrating
the frozen profile in $y$ gives a positive-part quadratic moment of
the trace, since
\[
 \int_\R (a-Y^2/2)_+^{3/2}\,\dd Y
 = a_+^2\int_\R(1-Y^2/2)_+^{3/2}\,\dd Y .
\]
The resulting lower bound on $\sum_{k\ne0}|\phi_k(t,0)|^2$ gives
the defect estimate in Lemma~\ref{lem:sharp-defect-bound} and hence
the fast-to-slow ratio \eqref{eq:sharp-fast-ratio}.

\section{The equations and the basic linear estimate}\label{sec:basic}
\subsection{Vorticity, current, and zero modes}
With $\nabla^\perp=(-\partial_y,\partial_x)$, write $u=\nabla^\perp\psi$, $h=\nabla^\perp\phi$. The full stream functions are understood distributionally: choose their mean primitives so that $\partial_y\psi_0=-u_0^x$ and $\partial_y\phi_0=-h_0^x$, with arbitrary additive constants. Only the nonzero modes are recovered by $\Delta^{-1}$. Thus the brackets below include the mean/nonzero interactions; the linear term $\partial_{xy}\Delta^{-1}\omega$ depends only on nonzero modes.
Taking curls in \eqref{eq:perturbation}, or using the equation for $\phi$, gives
\begin{equation}\label{eq:vorticity}
\begin{cases}
\partial_t\omega-y\partial_x j
 =\nu\Delta\omega-\{\psi,\omega\}+\{\phi,j\},\\
\partial_tj-y\partial_x\omega-2\partial_{xy}\Delta^{-1}\omega
 =\nu\Delta j-\Delta\{\psi,\phi\},
\end{cases}
\qquad \{f,g\}=f_xg_y-f_yg_x.
\end{equation}
For $k\ne0$, the normalized equations are
\begin{equation}\label{eq:ab}
\begin{cases}
\partial_ta_k+k\partial_\xi b_k+\dfrac{k\xi}{q_k}b_k
 =-\nu q_ka_k+N_a(k,\xi),\\[2mm]
\partial_tb_k+k\partial_\xi a_k-\dfrac{k\xi}{q_k}a_k
 =-\nu q_kb_k+N_b(k,\xi).
\end{cases}
\end{equation}
Here are the complete nonlinear terms for $k\ne0$; throughout these
formulas the time variable is suppressed. Set
$D(k,\xi,\ell,\eta)=k\eta-\xi\ell$.
The zero-mode factors are the Fourier transforms of $u_0^x,h_0^x$.
In particular, no $a_0,b_0$ variables are introduced. We have
\begin{equation}\label{eq:Na}
\begin{aligned}
N_a(k,\xi)
={}&\sum_{\ell\notin\{0,k\}}\int_\R
 \frac{D(k,\xi,\ell,\eta)r_{k-\ell}(\xi-\eta)}
      {r_k(\xi)r_\ell(\eta)}
 \bigl[a_\ell(\eta)a_{k-\ell}(\xi-\eta)
       -b_\ell(\eta)b_{k-\ell}(\xi-\eta)\bigr]
 \frac{\dd\eta}{2\pi}\\
&-\ii k\int_\R
 \frac{r_k(\xi-\eta)^2-\eta^2}{r_k(\xi)r_k(\xi-\eta)}
 \bigl[\widehat u_0^x(\eta)a_k(\xi-\eta)
       -\widehat h_0^x(\eta)b_k(\xi-\eta)\bigr]
 \frac{\dd\eta}{2\pi}.
\end{aligned}
\end{equation}
Exchanging $(\ell,\eta)$ with $(k-\ell,\xi-\eta)$ in the first
integral gives the following symmetrized identity:
\[
\begin{aligned}
N_a(k,\xi)
={}&\frac12\sum_{\ell\notin\{0,k\}}\int_\R
 \frac{D(k,\xi,\ell,\eta)
       [r_{k-\ell}(\xi-\eta)^2-r_\ell(\eta)^2]}
      {r_k(\xi)r_\ell(\eta)r_{k-\ell}(\xi-\eta)}\\[-1mm]
&\hspace{32mm}\times
 \bigl[a_\ell(\eta)a_{k-\ell}(\xi-\eta)
       -b_\ell(\eta)b_{k-\ell}(\xi-\eta)\bigr]
 \frac{\dd\eta}{2\pi}\\
&-\ii k\int_\R
 \frac{r_k(\xi-\eta)^2-\eta^2}{r_k(\xi)r_k(\xi-\eta)}
 \bigl[\widehat u_0^x(\eta)a_k(\xi-\eta)
       -\widehat h_0^x(\eta)b_k(\xi-\eta)\bigr]
 \frac{\dd\eta}{2\pi}.
\end{aligned}
\]
Similarly,
\begin{equation}\label{eq:Nb}
\begin{aligned}
N_b(k,\xi)
={}&\sum_{\ell\notin\{0,k\}}\int_\R
 \frac{D(k,\xi,\ell,\eta)r_k(\xi)}
      {r_\ell(\eta)r_{k-\ell}(\xi-\eta)}
 a_\ell(\eta)b_{k-\ell}(\xi-\eta)
 \frac{\dd\eta}{2\pi}\\
&-\ii k\int_\R\frac{r_k(\xi)}{r_k(\xi-\eta)}
 \bigl[\widehat u_0^x(\eta)b_k(\xi-\eta)
       -\widehat h_0^x(\eta)a_k(\xi-\eta)\bigr]
 \frac{\dd\eta}{2\pi},
\end{aligned}
\end{equation}
and its symmetrized form is
\[
\begin{aligned}
N_b(k,\xi)
={}&\frac12\sum_{\ell\notin\{0,k\}}\int_\R
 \frac{D(k,\xi,\ell,\eta)r_k(\xi)}
      {r_\ell(\eta)r_{k-\ell}(\xi-\eta)}
 \bigl[a_\ell(\eta)b_{k-\ell}(\xi-\eta)
       -b_\ell(\eta)a_{k-\ell}(\xi-\eta)\bigr]
 \frac{\dd\eta}{2\pi}\\
&-\ii k\int_\R\frac{r_k(\xi)}{r_k(\xi-\eta)}
 \bigl[\widehat u_0^x(\eta)b_k(\xi-\eta)
       -\widehat h_0^x(\eta)a_k(\xi-\eta)\bigr]
 \frac{\dd\eta}{2\pi}.
\end{aligned}
\]
These formulas follow from
$\widehat\psi_\ell=-a_\ell/r_\ell$ and
$\widehat\phi_\ell=-b_\ell/r_\ell$ for $\ell\ne0$,
$\widehat\omega_0(\eta)=-\ii\eta\widehat u_0^x(\eta)$,
$\widehat j_0(\eta)=-\ii\eta\widehat h_0^x(\eta)$,
and the convolution normalization in \eqref{eq:fourier}.
For example, the two ordered mean contributions in the vorticity
equation are
\[
\begin{aligned}
&-\ii k\int_\R\frac{r_k(\xi-\eta)}{r_k(\xi)}
 \bigl[\widehat u_0^x(\eta)a_k(\xi-\eta)
       -\widehat h_0^x(\eta)b_k(\xi-\eta)\bigr]
 \frac{\dd\eta}{2\pi},\\
&\phantom{-}\ii k\int_\R\frac{\eta^2}{r_k(\xi)r_k(\xi-\eta)}
 \bigl[\widehat u_0^x(\eta)a_k(\xi-\eta)
       -\widehat h_0^x(\eta)b_k(\xi-\eta)\bigr]
 \frac{\dd\eta}{2\pi}.
\end{aligned}
\]
Their sum is the second line of \eqref{eq:Na}. The two ordered
mean contributions from $-\Delta\{\psi,\phi\}$ are respectively
\[
-\ii k\int_\R\frac{r_k(\xi)}{r_k(\xi-\eta)}
 \widehat u_0^x(\eta)b_k(\xi-\eta)\frac{\dd\eta}{2\pi},
\qquad
\ii k\int_\R\frac{r_k(\xi)}{r_k(\xi-\eta)}
 \widehat h_0^x(\eta)a_k(\xi-\eta)\frac{\dd\eta}{2\pi}.
\]

For the nonlinear estimates we split the interactions at the vector
equation level, according to whether the advecting field or the
advected field has zero horizontal frequency. With this convention,
\[
N_a=N_a^{\nezero,\nezero}+N_a^{0,\nezero}+N_a^{\nezero,0},
\qquad
N_b=N_b^{\nezero,\nezero}+N_b^{0,\nezero}+N_b^{\nezero,0},
\]
where $N_a^{\nezero,\nezero},N_b^{\nezero,\nezero}$ are the
first sums in \eqref{eq:Na} and \eqref{eq:Nb}. The remaining terms
are explicitly
\[
\begin{aligned}
N_a^{0,\nezero}(k,\xi)
 &=-\ii k\int_\R\frac{k^2+\xi(\xi-\eta)}
                  {r_k(\xi)r_k(\xi-\eta)}
 \bigl[\widehat u_0^x(\eta)a_k(\xi-\eta)
       -\widehat h_0^x(\eta)b_k(\xi-\eta)\bigr]
 \frac{\dd\eta}{2\pi},\\
N_a^{\nezero,0}(k,\xi)
 &=\ii k\int_\R\frac{\xi\eta}{r_k(\xi)r_k(\xi-\eta)}
 \bigl[\widehat u_0^x(\eta)a_k(\xi-\eta)
       -\widehat h_0^x(\eta)b_k(\xi-\eta)\bigr]
 \frac{\dd\eta}{2\pi},\\
N_b^{0,\nezero}(k,\xi)
 &=-\ii k\int_\R\frac{k^2+\xi(\xi-\eta)}
                   {r_k(\xi)r_k(\xi-\eta)}
 \bigl[\widehat u_0^x(\eta)b_k(\xi-\eta)
       -\widehat h_0^x(\eta)a_k(\xi-\eta)\bigr]
 \frac{\dd\eta}{2\pi},\\
N_b^{\nezero,0}(k,\xi)
 &=-\ii k\int_\R\frac{\xi\eta}{r_k(\xi)r_k(\xi-\eta)}
 \bigl[\widehat u_0^x(\eta)b_k(\xi-\eta)
       -\widehat h_0^x(\eta)a_k(\xi-\eta)\bigr]
 \frac{\dd\eta}{2\pi}.
\end{aligned}
\]
Indeed, the Fourier curl is $\ii(-\xi,k)\cdot$, and
$\widehat u_k=\ii(\xi,-k)a_k/r_k$,
$\widehat h_k=\ii(\xi,-k)b_k/r_k$.
Taking $r_k^{-1}\operatorname{curl}$ of the vector terms below
gives these four expressions. Adding the two expressions for each
component recovers the mean integral in \eqref{eq:Na} or
\eqref{eq:Nb}. The individual pieces differ from the ordered
vorticity convolution terms above because taking curl differentiates
both factors; their sums agree exactly.

For clarity, the two mean/nonzero interactions can instead be read directly before taking curl, using the Leray projection $\mathbb P$:
\begin{align}
\mathbb P[-u_0^x\partial_xu_{\nezero}+h_0^x\partial_xh_{\nezero}],\qquad
&-u_0^x\partial_xh_{\nezero}+h_0^x\partial_xu_{\nezero},\label{eq:mean-advection}\\
\mathbb P[-u_{\nezero}^y\partial_yu_0^x(1,0)
             +h_{\nezero}^y\partial_yh_0^x(1,0)],\qquad
&-u_{\nezero}^y\partial_yh_0^x(1,0)
             +h_{\nezero}^y\partial_yu_0^x(1,0).
\label{eq:mean-gradient}
\end{align}
The magnetic expressions in each line need not separately be divergence free. Their sum is; applying $\mathbb P$ to each does not alter the total equation and is legitimate for estimates.
Applying $r_k^{-1}\operatorname{curl}$ gives their contributions to $N_a,N_b$. This operator and the Biot--Savart map in \eqref{eq:biot} are isometries on solenoidal mode fields and bounded on arbitrary vector forcing.

Taking the horizontal mean of the vector equations yields the exact zero-mode system
\begin{equation}\label{eq:mean}
\begin{cases}
\partial_tu_0^x-\nu\partial_y^2u_0^x
 =-\partial_y(u_{\nezero}^yu_{\nezero}^x-h_{\nezero}^yh_{\nezero}^x)_0,\\
\partial_th_0^x-\nu\partial_y^2h_0^x
 =-\partial_y(u_{\nezero}^yh_{\nezero}^x-h_{\nezero}^yu_{\nezero}^x)_0.
\end{cases}
\end{equation}
In particular, in the nonlinear term of the zero mode equation, there are only non-zero mode interactions.

\subsection{Unitary rescaling and operator realization}
For $k\ne0$ use the signed coordinate $\zeta=\xi/k$ and set
\begin{equation}\label{eq:rescaling}
\begin{pmatrix}\mathbf a\\\mathbf b\end{pmatrix}(t,k,\zeta)
 =\mathbf G(t,k,\zeta)
 :=|k|^{1/2}G_k(t,k\zeta),\qquad \delta=\nu k^2.
\end{equation}
This is unitary from $L_\xi^2$ to $L_\zeta^2$, including negative $k$.
The homogeneous equation is
\begin{equation}\label{eq:L}
\partial_t\mathbf G=L_\delta\mathbf G,
\qquad L_\delta=-\mathcal A-\delta V,
\qquad
V=1+\zeta^2,\quad
\mathcal A=\begin{pmatrix}0&D_+\\D_-&0\end{pmatrix},\quad
D_\pm=\partial_\zeta\pm\frac\zeta V.
\end{equation}
The operator $\mathcal A$ is skew-adjoint on $H^1(\R;\C^2)$: it is the sum of the constant-coefficient skew-adjoint derivative matrix and a bounded skew-adjoint multiplication matrix.
The realization of $L_\delta$ on
\begin{equation}\label{eq:domain}
\mathcal D(L_\delta)=H^1(\R;\C^2)\cap\{f:Vf\in L^2\}
\end{equation}
is maximal dissipative and has compact resolvent, as proved in Lemma~\ref{resolvent:domain} below. In particular its semigroup is contractive and
\begin{equation}\label{eq:energy}
\frac12\frac{\dd}{\dd t}\|\mathbf G\|_2^2
 =-\delta\|\sqrt V\mathbf G\|_2^2.
\end{equation}

\subsection{A bounded hypocoercive energy}
\begin{proposition}[The basic semigroup estimate]\label{linear:basic}
There are absolute constants $c,C,\delta_0>0$ such that, for every
$0<\delta\le\delta_0$, $t\ge0$, and $f\in L^2(\R;\C^2)$,
\begin{align}
\|\e^{tL_\delta}\|_{L^2\to L^2}
 &\le C\e^{-c\delta^{2/3}t},\label{eq:basic-semigroup}\\
\sqrt\delta\|\e^{c\delta^{2/3}t}\sqrt V\e^{tL_\delta}f\|_{L_t^2L_\zeta^2}
 &\le C\|f\|_2.\label{eq:basic-weighted-dissipation}
\end{align}
\end{proposition}
\begin{proof}
Choose an even $\chi\in C_c^\infty(\R)$ such that $0\le\chi\le1$,
$\chi=1$ on $[-1,1]$, and $\chi=0$ outside $[-2,2]$.
For $R=\delta^{-1/3}\ge1$, put
\[
h_R(\zeta)=\chi(\zeta/R)\arctan\zeta,
\qquad m_R(\zeta)=V(\zeta)h_R(\zeta),
\qquad J=\begin{pmatrix}0&1\\1&0\end{pmatrix}.
\]
The multiplication operator $m_RJ$ is self-adjoint and satisfies
\[
\|m_RJ\|_{2\to2}=\|m_R\|_\infty
 \le\frac\pi2(1+4R^2)\le\frac{5\pi}{2}R^2.
\]
We compute the commutator componentwise. For
$\mathbf G=(\mathbf a,\mathbf b)^{\mathsf T}$,
\begin{align*}
[\mathcal A,m_RJ]\mathbf G
&=\begin{pmatrix}0&D_+\\D_-&0\end{pmatrix}
  \begin{pmatrix}0&m_R\\m_R&0\end{pmatrix}
  \begin{pmatrix}\mathbf a\\\mathbf b\end{pmatrix}
 -\begin{pmatrix}0&m_R\\m_R&0\end{pmatrix}
  \begin{pmatrix}0&D_+\\D_-&0\end{pmatrix}
  \begin{pmatrix}\mathbf a\\\mathbf b\end{pmatrix}\\
&=\begin{pmatrix}D_+(m_R\mathbf a)-m_RD_-\mathbf a\\
                  D_-(m_R\mathbf b)-m_RD_+\mathbf b\end{pmatrix}\\
&=\begin{pmatrix}(m_R'+2\zeta m_R/V)\mathbf a\\
                  (m_R'-2\zeta m_R/V)\mathbf b\end{pmatrix}.
\end{align*}
Since $m_R'=2\zeta h_R+Vh_R'$, this proves the exact identity
\begin{equation}\label{eq:commutator}
[\mathcal A,m_RJ]
 =\begin{pmatrix}Vh_R'+4\zeta h_R&0\\0&Vh_R'\end{pmatrix}.
\end{equation}
Choose a small absolute constant $\theta>0$, independently of $\delta$, and define
\begin{equation}\label{eq:energy-def}
\mathscr E_\delta(\mathbf G)=\|\mathbf G\|_2^2
 -\theta\delta^{2/3}\langle m_RJ\mathbf G,\mathbf G\rangle.
\end{equation}
The correction is real. The identity $\delta^{2/3}R^2=1$ and the preceding multiplier bound give
\begin{equation}\label{eq:equiv-energy}
\frac12\|\mathbf G\|_2^2\le\mathscr E_\delta(\mathbf G)
 \le\frac32\|\mathbf G\|_2^2
\end{equation}
when $5\pi\theta/2\le1/2$.

For $\partial_t\mathbf G=-\mathcal A\mathbf G-\delta V\mathbf G$, skew-adjointness gives
\begin{align*}
\frac{\dd}{\dd t}\langle m_RJ\mathbf G,\mathbf G\rangle
 &=\langle[\mathcal A,m_RJ]\mathbf G,\mathbf G\rangle
   -2\delta\Rea\langle m_RJV\mathbf G,\mathbf G\rangle,\\
\frac{\dd}{\dd t}\mathscr E_\delta(\mathbf G)
 &=-2\delta\langle V\mathbf G,\mathbf G\rangle
   -\theta\delta^{2/3}\langle[\mathcal A,m_RJ]\mathbf G,\mathbf G\rangle
   +2\theta\delta^{5/3}\Rea\langle m_RJV\mathbf G,\mathbf G\rangle.
\end{align*}
Because $V$ commutes with $m_RJ$,
\[
2\theta\delta^{5/3}|\langle m_RJV\mathbf G,\mathbf G\rangle|
 \le2\theta\delta^{2/3}\|m_R\|_\infty
       \delta\langle V\mathbf G,\mathbf G\rangle
 \le5\pi\theta\delta\langle V\mathbf G,\mathbf G\rangle.
\]
Reducing $\theta$ to have $5\pi\theta\le1$ therefore yields
\begin{equation}\label{eq:energy-matrix-bound}
\frac{\dd}{\dd t}\mathscr E_\delta(\mathbf G)
 \le-\left\langle\left(\delta VI+
          \theta\delta^{2/3}[\mathcal A,m_RJ]\right)\mathbf G,\mathbf G\right\rangle.
\end{equation}

We next give the pointwise coercivity in all three regions. First,
$\zeta h_R(\zeta)\ge0$ and
\[
Vh_R'=\chi(\zeta/R)+\frac VR\chi'(\zeta/R)\arctan\zeta.
\]
On the support of $\chi'(\zeta/R)$ one has $R\le|\zeta|\le2R$, so
$|V\chi'(\zeta/R)\arctan\zeta/R|\le C_\chi R$.
It follows that
\begin{align*}
\tfrac12\delta V+\theta\delta^{2/3}Vh_R'
&\ge
\begin{cases}
\theta\delta^{2/3},& |\zeta|\le R,\\
\tfrac12\delta R^2-C_\chi\theta\delta^{2/3}R,
      &R<|\zeta|<2R,\\
\tfrac12\delta V,& |\zeta|\ge2R.
\end{cases}
\end{align*}
Since $\delta R^2=\delta^{2/3}R=\delta^{1/3}$, choosing
$C_\chi\theta\le1/4$ makes the middle expression at least
$\delta^{1/3}/4\ge\delta^{2/3}/4$ for $\delta\le1$.
The last expression has the same lower bound. Thus, including the nonnegative term $4\theta\delta^{2/3}\zeta h_R$ in the first diagonal entry,
\[
\delta VI+\theta\delta^{2/3}[\mathcal A,m_RJ]
 \ge\tfrac12\delta VI+c\delta^{2/3}I
\]
as a pointwise matrix inequality. Equations \eqref{eq:energy-matrix-bound} and \eqref{eq:equiv-energy} imply
\begin{equation}\label{eq:hypo}
\frac{\dd}{\dd t}\mathscr E_\delta(\mathbf G)
 +c\delta^{2/3}\mathscr E_\delta(\mathbf G)
 +\tfrac12\delta\|\sqrt V\mathbf G\|_2^2\le0.
\end{equation}
Choose $c_0>0$ small enough that $2c_0<c$. Multiplying by
$\e^{2c_0\delta^{2/3}t}$ and integrating gives
\[
\e^{2c_0\delta^{2/3}t}\mathscr E_\delta(\mathbf G(t))
 +\frac\delta2\int_0^t\e^{2c_0\delta^{2/3}r}
                \|\sqrt V\mathbf G(r)\|_2^2\dd r
 \le\mathscr E_\delta(\mathbf G(0)).
\]
This proves both asserted semigroup estimates. The calculations hold first on the smooth core and extend by the graph norm and semigroup approximation.
\end{proof}

For $\delta\ge\delta_0$, \eqref{eq:energy} gives $\|\e^{tL_\delta}\|\le\e^{-\delta t}$.
Since $\delta\ge\delta_0^{1/3}\delta^{2/3}$, this and its weighted energy identity extend the preceding conclusions to all $\delta>0$ with fixed constants.
Also $[\zeta,L_\delta]=J$, so Duhamel's formula yields
\[
\|\zeta\e^{tL_\delta}f\|_2
 \le C\e^{-c\delta^{2/3}t}(\|\zeta f\|_2+t\|f\|_2).
\]
Rescaling and using $r_k\approx  |k|(1+|\zeta|)$ proves \eqref{eq:growth-main}.

\section{The slow eigenvalue and its eigenfunction}\label{spectral:section}

In this section, $\lambda$ always denotes a decay parameter: the corresponding
spectral point of $L_\delta$ is $-\lambda$.  Set
\[
 \rho=\delta^{1/3},\qquad
 c_{\mathrm B}=6^{-2/3}\frac{\Gamma(1/6)}{\Gamma(5/6)},\qquad
 \Lambda_0=\frac{2c_{\mathrm B}}{\pi}.
\]
The constant $c_{\mathrm B}$ is the value of the normalized Bessel profile at the origin.

\begin{proposition}[The slow spectral point]\label{spectral:slow}
For all sufficiently small $\delta>0$, $L_\delta$ has a real, algebraically
simple eigenvalue $-\lambda_\delta$, where
\begin{equation}\label{spectral:lambda}
 \lambda_\delta=\Lambda_0\delta^{2/3}
                  +O(\delta^{8/9})>0.
\end{equation}
For every fixed $R_1>\Lambda_0$, after possibly decreasing the upper bound
on $\delta$,
\[
 \sigma(L_\delta)\cap\{z:|z|<R_1\delta^{2/3}\}
       =\{-\lambda_\delta\}.
\]
The eigenfunction can be chosen real and normalized by
\[
 \Phi_\delta=(\mathbf a_\delta,\mathbf b_\delta)^T,
 \qquad \Phi_\delta(0)=(0,1)^T.
\]
Its first component is odd and its second component is even.
\end{proposition}

\subsection{The regular eigenvalue system and its recessive limit}
The equation $L_\delta\Phi=-\lambda\Phi$ is
\[
 D_+\mathbf b=(\lambda-\delta V)\mathbf a,
 \qquad D_-\mathbf a=(\lambda-\delta V)\mathbf b.
\]
Introduce exactly the scalar unknowns
\[
 \mathbf a=V^{1/2}A,\qquad \mathbf b=V^{-1/2}B.
\]
Then
\begin{equation}\label{spectral:AB}
 A'=(\lambda/V-\delta)B,
 \qquad B'=V(\lambda-\delta V)A.
\end{equation}
On intervals where the denominators do not vanish, scalar elimination gives
\begin{align}
 A''+\frac{2\lambda\zeta}{V(\lambda-\delta V)}A'
          -(\lambda-\delta V)^2 A&=0,\label{spectral:Aode}\\
 B''-\frac{[V(\lambda-\delta V)]'}{V(\lambda-\delta V)}B'
          -(\lambda-\delta V)^2 B&=0.\label{spectral:Bode}
\end{align}
The apparent singularities at turning points arise only from elimination;
we always use the regular system \eqref{spectral:AB} there.

Put
\[
 \lambda=\Lambda\rho^2,\qquad X=\rho\zeta,
 \qquad A=\rho^2\alpha,\qquad B=\beta.
\]
The exact system, with primes now denoting differentiation in $X$, is
\begin{equation}\label{spectral:scaled}
 \alpha'=\left(\frac{\Lambda\rho}{X^2+\rho^2}-1\right)\beta,
 \qquad
 \beta'=(X^2+\rho^2)(\Lambda\rho-X^2-\rho^2)\alpha.
\end{equation}
For fixed $X>0$, its limit is $\alpha'=-\beta$, $\beta'=-X^4\alpha$.
The substitution $\alpha(X)=X^{1/2}w(X^3/3)$ transforms
$\alpha''=X^4\alpha$ into the modified Bessel equation of order $1/6$.
The recessive solution, normalized by $\beta_*(0)=1$, is
\begin{equation}\label{spectral:Bessel}
 \begin{aligned}
 \alpha_*(X)&=C_0X^{1/2}K_{1/6}(X^3/3),\\
 \beta_*(X)&=C_0X^{5/2}K_{5/6}(X^3/3),\\
 C_0&=\bigl(2^{-1/6}3^{5/6}\Gamma(5/6)\bigr)^{-1}.
 \end{aligned}
\end{equation}
Here $K$ denotes the modified Bessel function of the second kind.
Its differentiation recurrence gives $\beta_*=-\alpha_*'$.
The standard positive-real-axis asymptotics \cite[\S\S10.29--10.31,10.40]{lozier2003nist} give
\begin{equation}\label{spectral:Bessel-asymptotics}
 \begin{aligned}
 &\alpha_*(0)=c_{\mathrm B},\qquad
 \beta_*(X)=1+O(X^5),\qquad
 \frac{\alpha_*(X)}{\beta_*(X)}=c_{\mathrm B}-X+O(X^5)
                   &&(X\downarrow0),\\
 &\alpha_*(X)\approx  X^{-1}e^{-X^3/3},\qquad
 \beta_*(X)\approx  Xe^{-X^3/3}
                   &&(X\to\infty).
 \end{aligned}
\end{equation}
Both functions are strictly positive for $X>0$.

\subsection{Construction at infinity, uniform in the spectral parameter}
Fix a compact set $K\subset\mathbb C$ of values of $\Lambda$. Differentiating the rescaled variables in \eqref{spectral:scaled} gives
\begin{equation}\label{spectral:rescaled-perturbation}
 \frac d{dX}
 \begin{pmatrix}
  \dfrac{\sqrt{X^2+\rho^2}}X\alpha\\[3pt]
  \dfrac X{\sqrt{X^2+\rho^2}}\beta
 \end{pmatrix}
 =\left\{
 \begin{pmatrix}0&-1\\-X^4&0\end{pmatrix}
 +\begin{pmatrix}
 -\dfrac{\rho^2}{X(X^2+\rho^2)}&
 -\dfrac{\rho^2-\Lambda\rho}{X^2}\\[5pt]
 -(\rho^2-\Lambda\rho)X^2&
 \dfrac{\rho^2}{X(X^2+\rho^2)}
 \end{pmatrix}\right\}
 \begin{pmatrix}
  \dfrac{\sqrt{X^2+\rho^2}}X\alpha\\[3pt]
  \dfrac X{\sqrt{X^2+\rho^2}}\beta
 \end{pmatrix}.
\end{equation}
The perturbation has an entry of size $O_K(\rho X^2)$ and is therefore
not integrable on $[1,\infty)$.  We first construct the solution on
$[R_0,\infty)$, then propagate across $[1,R_0]$, and only afterwards
compare with the Bessel profiles on $[X_m,1]$.
To diagonalize the leading large-$X$ part, introduce the auxiliary amplitude and ratio
\[
 \mathfrak p=\frac{\sqrt{X^2+\rho^2}}X\alpha
             +\frac{\beta}{X\sqrt{X^2+\rho^2}},\qquad
 \mathfrak r=\frac{(X^2+\rho^2)\alpha-\beta}
                   {(X^2+\rho^2)\alpha+\beta}.
\]
The auxiliary amplitude and ratio satisfy
\begin{align}
 \mathfrak r'&=2(X^2+\rho^2-\Lambda\rho)\mathfrak r
          +\frac{X}{X^2+\rho^2}(1-\mathfrak r^2),\label{spectral:Riccati}\\
 \mathfrak p'&=\left[-X^2-\rho^2+\Lambda\rho-\frac1X
          +\frac{X}{X^2+\rho^2}\mathfrak r\right]\mathfrak p.
             \label{spectral:amplitude}
\end{align}

Choose a fixed $R_0\ge2$, sufficiently large below, and then choose
$\rho$ sufficiently small that
$|\rho^2-\Lambda\rho|\le R_0^2/2$ uniformly on $K$.  The recessive ratio
is the fixed point of
\begin{equation}\label{spectral:fixedpoint}
 \mathfrak r(X)=-\int_X^\infty
 \exp\left\{-2\left[\frac{Y^3-X^3}{3}
             +(\rho^2-\Lambda\rho)(Y-X)\right]\right\}
 \frac{Y}{Y^2+\rho^2}\,[1-\mathfrak r(Y)^2]\,dY.
\end{equation}
We use the norm $\sup_{X\ge R_0}X^3|\mathfrak r(X)|$ and its closed ball
of radius $4$.  For $Y\ge X\ge R_0$, the exponential in
\eqref{spectral:fixedpoint} has modulus at most $e^{-X^2(Y-X)}$, and
\begin{equation}\label{spectral:kernel-bound}
 \int_X^\infty e^{-X^2(Y-X)}Y^{-m}\,dY\le X^{-m-2}
 \quad(m\ge0).
\end{equation}
Consequently the right-hand side has norm at most $1+16R_0^{-6}$,
and the difference of its values at two points of the ball has norm at
most $8R_0^{-6}$ times the distance.  Increasing $R_0$ if necessary
makes the ball invariant and the contraction constant at most $1/2$.
This constructs a unique $\mathfrak r_{\rho,\Lambda}$ in the ball.
Uniform convergence of the holomorphic successive approximations also
proves holomorphic dependence on $\Lambda$.

At $\rho=0$, the ratio
\[
 \mathfrak r_0(X)=
 \frac{\alpha_*(X)-\beta_*(X)/X^2}
      {\alpha_*(X)+\beta_*(X)/X^2}
\]
satisfies \eqref{spectral:Riccati} and the boundary condition at infinity.
The Bessel asymptotics imply $\mathfrak r_0=O(X^{-3})$, so $R_0$ can
also be chosen to put this ratio in the same ball.  It is therefore the
fixed point at $\rho=0$.

The mean-value formula for the exponential bounds the difference of
the two kernels by $C_K\rho(Y-X)e^{-cX^2(Y-X)}$.
Moreover,
$|Y/(Y^2+\rho^2)-1/Y|\le\rho^2Y^{-3}$.  Applying
\eqref{spectral:kernel-bound}, and its version with an additional
factor $Y-X$, gives the explicit perturbation estimate
\begin{align*}
 &X^3\left|\int_X^\infty
 \left[
 e^{-2[(Y^3-X^3)/3+(\rho^2-\Lambda\rho)(Y-X)]}
        \frac{Y}{Y^2+\rho^2}
 -e^{-2(Y^3-X^3)/3}\frac1Y
 \right](1-\mathfrak r(Y)^2)\,dY\right|\\
 &\qquad\le C_K\rho X^3
       \int_X^\infty (Y-X)e^{-cX^2(Y-X)}Y^{-1}\,dY
       +C\rho^2X^3\int_X^\infty
                    e^{-cX^2(Y-X)}Y^{-3}\,dY\\
 &\qquad\le C_K(\rho+\rho^2)X^{-2}.
\end{align*}
This holds for every $\mathfrak r$ in the above ball.  Comparing the
two fixed-point equations and absorbing the contraction term proves
\begin{equation}\label{spectral:ratio-infinity-error}
 \sup_{X\ge R_0}X^3
 |\mathfrak r_{\rho,\Lambda}(X)-\mathfrak r_0(X)|\le C_K\rho.
\end{equation}
In particular the difference at $R_0$ is at most $C_K\rho R_0^{-3}$.

Set $\mathfrak p_{\rho,\Lambda}(R_0)
      =\alpha_*(R_0)+\beta_*(R_0)/R_0^2>0$
and solve \eqref{spectral:amplitude}.  Explicit integration yields
\begin{align*}
 \mathfrak p_{\rho,\Lambda}(X)
 &=\mathfrak p_{\rho,\Lambda}(R_0)\frac{R_0}{X}
 \exp\left\{-\frac{X^3-R_0^3}{3}
       -(\rho^2-\Lambda\rho)(X-R_0)
       +\int_{R_0}^X\frac{Y\mathfrak r_{\rho,\Lambda}(Y)}
                              {Y^2+\rho^2}\,dY\right\},\\
 |\mathfrak p_{\rho,\Lambda}(X)|
 &\le C_KX^{-1}\exp(-X^3/3+C_K\rho X).
\end{align*}
The second diagonal amplitude is $\mathfrak r_{\rho,\Lambda}
\mathfrak p_{\rho,\Lambda}$, and satisfies the separate estimate
\begin{equation}\label{spectral:diagonal-tail}
 |\mathfrak r_{\rho,\Lambda}(X)\mathfrak p_{\rho,\Lambda}(X)|
       \le C_KX^{-4}e^{-X^3/3+C_K\rho X},\qquad X\ge R_0.
\end{equation}
At $\rho=0$, the same construction gives
$\mathfrak p_0=\alpha_*+\beta_*/X^2$.
The explicit amplitude formula and
\eqref{spectral:ratio-infinity-error} also yield
\begin{align}
 \left|\log\frac{\mathfrak p_{\rho,\Lambda}(X)}{\mathfrak p_0(X)}
                  +(\rho^2-\Lambda\rho)(X-R_0)\right|
     &\le C_K\rho,\label{spectral:amplitude-log-error}\\
 |\mathfrak p_{\rho,\Lambda}-\mathfrak p_0|(X)
       &\le C_K\rho(1+X)X^{-1}e^{-X^3/3+C_K\rho X},\label{spectral:amplitude-error}\\
 |\mathfrak r_{\rho,\Lambda}\mathfrak p_{\rho,\Lambda}
                       -\mathfrak r_0\mathfrak p_0|(X)
       &\le C_K\rho(1+X)X^{-4}e^{-X^3/3+C_K\rho X}.
       \label{spectral:second-amplitude-error}
\end{align}
The logarithm in \eqref{spectral:amplitude-log-error} denotes its
continuous value equal to zero at $R_0$; equivalently this equation is
an estimate on the exponent in the explicit formula.  Indeed the
remaining integrand is bounded by $C_K\rho Y^{-4}+C\rho^2Y^{-6}$,
which is integrable.  The next two estimates follow from
$|e^z-1|\le |z|e^{|z|}$ and
\eqref{spectral:ratio-infinity-error}.  In particular a relative
$O_K(\rho)$ estimate for the amplitudes on the whole half-line is
not asserted: the phase shift contains $(\rho^2-\Lambda\rho)X$.
Define
\begin{equation}\label{spectral:reconstruct}
 \alpha_s=\frac{X\mathfrak p_{\rho,\Lambda}}
                   {2\sqrt{X^2+\rho^2}}(1+\mathfrak r_{\rho,\Lambda}),
 \qquad
 \beta_s=\frac{X\sqrt{X^2+\rho^2}\mathfrak p_{\rho,\Lambda}}2
                        (1-\mathfrak r_{\rho,\Lambda}).
\end{equation}
Equations \eqref{spectral:Riccati}--\eqref{spectral:amplitude} show
that this pair solves \eqref{spectral:scaled}, and the displayed
exponential bound proves decay at infinity.  Thus choosing the initial
amplitude at $R_0$ does not impose an arbitrary terminal direction:
the direction has already been selected by the integral equation
\eqref{spectral:fixedpoint}.
The reconstruction and \eqref{spectral:amplitude-error}--
\eqref{spectral:second-amplitude-error} imply
\begin{align}
 |\alpha_s(X)|+X^{-2}|\beta_s(X)|
     &\le C_KX^{-1}e^{-X^3/3+C_K\rho X},\label{spectral:stable-tail}\\
 |\alpha_s-\alpha_*|(X)+X^{-2}|\beta_s-\beta_*|(X)
     &\le C_K\rho(1+X)X^{-1}e^{-X^3/3+C_K\rho X},
        \qquad X\ge R_0.\label{spectral:Bessel-tail-error}
\end{align}

The coefficient matrix of \eqref{spectral:scaled} has trace zero.
Its determinant pairing with the constructed solution is therefore
constant for every other solution.  A nonzero pairing forces that
other solution to grow at least exponentially, because
$(\alpha_s,\beta_s)$ decays exponentially.  Hence the square-integrable
space at $+\infty$ is exactly this one-dimensional space.

We now detail the continuation across the fixed interval $[1,R_0]$.
Before taking any ratio, continue the two diagonal amplitudes by their
regular linear system
\begin{equation}\label{spectral:diagonal-system}
 \frac d{dX}
 \begin{pmatrix}\mathfrak p_{\rho,\Lambda}\\
        \mathfrak r_{\rho,\Lambda}\mathfrak p_{\rho,\Lambda}
 \end{pmatrix}
 =\begin{pmatrix}
 -X^2-\rho^2+\Lambda\rho-X^{-1}&\dfrac X{X^2+\rho^2}\\[4pt]
 \dfrac X{X^2+\rho^2}&X^2+\rho^2-\Lambda\rho-X^{-1}
 \end{pmatrix}
 \begin{pmatrix}\mathfrak p_{\rho,\Lambda}\\
        \mathfrak r_{\rho,\Lambda}\mathfrak p_{\rho,\Lambda}
 \end{pmatrix}.
\end{equation}
Here the notation in the second entry initially denotes the continued
amplitude; division by the first entry will be justified below.  The
initial difference at $R_0$ is bounded by
$\mathfrak p_0(R_0)|\mathfrak r_{\rho,\Lambda}(R_0)
 -\mathfrak r_0(R_0)|\le C_K\rho$.
The limiting matrix is obtained by putting $\rho=0$, and its difference
from the displayed matrix is
\[
 \begin{pmatrix}
 -\rho^2+\Lambda\rho&-\dfrac{\rho^2}{X(X^2+\rho^2)}\\[4pt]
 -\dfrac{\rho^2}{X(X^2+\rho^2)}&\rho^2-\Lambda\rho
 \end{pmatrix}.
\]
Both matrices are bounded on this fixed interval and their difference
is $O_K(\rho)$.  The backward integral equation therefore gives
\begin{align*}
 &|\mathfrak p_{\rho,\Lambda}-\mathfrak p_0|(X)
 +|\mathfrak r_{\rho,\Lambda}\mathfrak p_{\rho,\Lambda}
                        -\mathfrak r_0\mathfrak p_0|(X)\\
 &\qquad\le C_K\rho+C_K\int_X^{R_0}
 \bigl(|\mathfrak p_{\rho,\Lambda}-\mathfrak p_0|
 +|\mathfrak r_{\rho,\Lambda}\mathfrak p_{\rho,\Lambda}
                      -\mathfrak r_0\mathfrak p_0|\bigr)(Y)\,dY.
\end{align*}
Backward Gronwall yields an $O_K(\rho)$ bound uniformly for
$1\le X\le R_0$.  Positivity of the two Bessel functions gives
\[
 \min_{[1,R_0]}\mathfrak p_0>0,
 \qquad |\mathfrak r_0(X)|
   =\frac{|\alpha_*(X)-\beta_*(X)/X^2|}
           {\alpha_*(X)+\beta_*(X)/X^2}<1.
\]
After reducing $\rho$, we obtain
\begin{align}
 |\mathfrak p_{\rho,\Lambda}(X)|
    &\ge\frac12\min_{[1,R_0]}\mathfrak p_0>0,\label{spectral:fixed-denominator}\\
 \sup_{1\le X\le R_0}|\mathfrak r_{\rho,\Lambda}(X)|
    &\le C_K,\qquad
 \sup_{1\le X\le R_0}|\mathfrak r_{\rho,\Lambda}(X)-\mathfrak r_0(X)|
       \le C_K\rho.\label{spectral:fixed-ratio}
\end{align}
The second assertion follows by subtracting the two quotients and
using \eqref{spectral:fixed-denominator}.  Thus the ratio is now
well defined on this interval, although the weighted ball used at
infinity imposed no condition there.  For complex $\Lambda$ these
are bounds on moduli, not inequalities ordering complex numbers.
Reconstructing the original and the rescaled variables gives
\begin{equation}\label{spectral:fixed-interval}
 \sup_{1\le X\le R_0}\left\{
 |(\alpha_s,\beta_s)-(\alpha_*,\beta_*)|
 +\left|
 \begin{pmatrix}
 \dfrac{\sqrt{X^2+\rho^2}}X\alpha_s\\[3pt]
 \dfrac X{\sqrt{X^2+\rho^2}}\beta_s
 \end{pmatrix}
 -\begin{pmatrix}\alpha_*\\\beta_*\end{pmatrix}
 \right|\right\}\le C_K\rho.
\end{equation}

\subsection{Matching at the origin and the Evans functions}
Set $X_m=\rho^{1/3}$.  On $[X_m,1]$, the limiting matrix in
\eqref{spectral:rescaled-perturbation} is uniformly bounded, whereas
the integral of the norm of its perturbation on $[X,1]$ is at most
\begin{equation}\label{spectral:intermediate-coefficients}
 C_K\int_X^1(\rho^2Y^{-3}+\rho Y^{-2}+\rho Y^2)\,dY
 \le C_K\left(\frac{\rho^2}{X^2}+\frac\rho X+\rho\right),
 \qquad X_m\le X\le1.
\end{equation}
The fundamental solution of the limiting system and its inverse
are uniformly bounded on $[0,1]$, by its bounded coefficient matrix.
Variation of constants from $1$ to $X$, followed by Gronwall and
\eqref{spectral:fixed-interval}, consequently gives
\begin{equation}\label{spectral:intermediate-error}
 \sup_{X\le Y\le1}
 \left|
 \begin{pmatrix}
 \dfrac{\sqrt{Y^2+\rho^2}}Y\alpha_s(Y)\\[3pt]
 \dfrac Y{\sqrt{Y^2+\rho^2}}\beta_s(Y)
 \end{pmatrix}
 -\begin{pmatrix}\alpha_*(Y)\\\beta_*(Y)\end{pmatrix}
 \right|
 \le C_K\left(\rho+\frac\rho X+\frac{\rho^2}{X^2}\right).
\end{equation}
For clarity, the exponential factor supplied by Gronwall is bounded
uniformly: the right-hand side of \eqref{spectral:intermediate-coefficients}
at $X=X_m$ is $O_K(\rho^{2/3})$.  Moreover
\[
 \left|\frac{\sqrt{X^2+\rho^2}}X-1\right|
 +\left|\frac X{\sqrt{X^2+\rho^2}}-1\right|
       \le C\frac{\rho^2}{X^2},\qquad X\ge X_m.
\]
The Bessel profiles are bounded on $[0,1]$, so undoing these factors
in \eqref{spectral:intermediate-error} proves the same error bound
for $(\alpha_s,\beta_s)$ itself.  In particular,
\begin{equation}\label{spectral:matching-error}
 |(\alpha_s,\beta_s)(X_m)-(\alpha_*,\beta_*)(X_m)|
       \le C_K\left(\rho+\frac\rho{X_m}
                       +\frac{\rho^2}{X_m^2}\right)
       \le C_K\rho^{2/3}.
\end{equation}
In particular $|\beta_s(X_m)|\ge1/2$ for small $\rho$, and
the subtraction of quotients has the explicit bound
\begin{align*}
 \left|\frac{\alpha_s}{\beta_s}-\frac{\alpha_*}{\beta_*}\right|(X_m)
 &\le
 \frac{|\alpha_s-\alpha_*|(X_m)}{|\beta_s(X_m)|}
 +\frac{|\alpha_*(X_m)|\,|\beta_s-\beta_*|(X_m)}
                  {|\beta_s(X_m)\beta_*(X_m)|}\\
 &\le C_K\left(\rho+\frac\rho{X_m}
                        +\frac{\rho^2}{X_m^2}\right)
 \le C_K\rho^{2/3}.
\end{align*}
Here $|\beta_*(X_m)|\ge3/4$ follows from
\eqref{spectral:Bessel-asymptotics}.  Therefore
\begin{equation}\label{spectral:stable-ratio}
 \frac{\alpha_s(X_m)}{\beta_s(X_m)}
       =c_{\mathrm B}-X_m+O_K(\rho^{2/3}).
\end{equation}
This proves explicitly that forming the ratio does not amplify the
matching error.

Let $(\alpha_{\mathrm o},\beta_{\mathrm o})$ solve
\eqref{spectral:scaled} with initial data $(0,1)$ at $X=0$.
For fixed $\rho>0$ the coefficients are smooth on this interval, so
the initial-value problem has a unique solution.  Its exact integral
equations are
\begin{align*}
 \alpha_{\mathrm o}(X)
   &=\int_0^X\left(\frac{\Lambda\rho}{Y^2+\rho^2}-1\right)
                         \beta_{\mathrm o}(Y)\,dY,\\
 \beta_{\mathrm o}(X)
   &=1+\int_0^X(Y^2+\rho^2)(\Lambda\rho-Y^2-\rho^2)
                         \alpha_{\mathrm o}(Y)\,dY.
\end{align*}
The integral of the absolute value of the first coefficient on
$[0,X_m]$ is at most
$|\Lambda|\arctan(X_m/\rho)+X_m$, which is bounded uniformly on $K$.
The integral of the absolute
value of the second coefficient is bounded by
\[
 C_K(X_m^5+\rho X_m^3+\rho^3X_m+\rho^4X_m)
       =O_K(\rho^{5/3}).
\]
The two integral equations consequently give uniform boundedness of
the solution and then
\[
 \beta_{\mathrm o}(X)=1+O_K(\rho^{5/3}),\qquad
 \alpha_{\mathrm o}(X_m)
       =\Lambda\arctan(X_m/\rho)-X_m+O_K(\rho^{5/3}).
\]
For completeness, the boundedness follows by first estimating
$\sup|\alpha_{\mathrm o}|\le C_K\sup|\beta_{\mathrm o}|$ and then
$\sup|\beta_{\mathrm o}|\le1+C_K\rho^{5/3}
\sup|\alpha_{\mathrm o}|$, and absorbing the final term.
Thus $|\beta_{\mathrm o}(X_m)|\ge1/2$.  The error in replacing
$\beta_{\mathrm o}$ by $1$ in the first integral is bounded by
$C_K\sup_{[0,X_m]}|\beta_{\mathrm o}-1|=O_K(\rho^{5/3})$;
division by $\beta_{\mathrm o}(X_m)=1+O_K(\rho^{5/3})$ has the
same error size.
It follows that
\[
 \frac{\alpha_{\mathrm o}(X_m)}{\beta_{\mathrm o}(X_m)}
       =\frac{\pi\Lambda}{2}-X_m+O_K(\rho^{2/3}).
\]
The $O_K(\rho^{2/3})$ term cannot here be replaced by
$o_K(\rho^{2/3})$: the expansion of the arctangent itself contains
$-\Lambda\rho/X_m=-\Lambda\rho^{2/3}$.

Define the slow-parity Evans function by
\begin{equation}\label{spectral:Evans-odd}
 E_{\mathrm o}(\Lambda,\rho)
   =\frac{\alpha_{\mathrm o}(X_m)}{\beta_{\mathrm o}(X_m)}
      -\frac{\alpha_s(X_m)}{\beta_s(X_m)}
   =\frac{\pi\Lambda}{2}-c_{\mathrm B}+O_K(\rho^{2/3}).
\end{equation}
The denominators are nonzero, and all the solutions depend
holomorphically on $\Lambda$.  Its zeros are exactly the parameters
for which the center solution is proportional to the recessive
solution.  Odd reflection of $\mathbf a$ and even reflection of
$\mathbf b$ then give a full-line eigenfunction.

For the opposite parity, let $(\alpha_{\mathrm e},\beta_{\mathrm e})$
have data $(1,0)$ at zero.  The same integral estimates give
$\alpha_{\mathrm e}(X_m)=1+O_K(\rho^{5/3})$ and
$\beta_{\mathrm e}(X_m)=O_K(\rho^{5/3})$.  The corresponding factor is
\begin{equation}\label{spectral:Evans-even}
 E_{\mathrm e}(\Lambda,\rho)
  =\frac{\beta_s\alpha_{\mathrm e}-\alpha_s\beta_{\mathrm e}}
          {\alpha_{\mathrm e}\beta_s}(X_m)
  =1+O_K(\rho^{5/3}).
\end{equation}
In particular it has no zeros on a fixed compact set for small
$\rho$.  The two parity spaces exhaust the full-line problem:
the involution
$(\mathbf a,\mathbf b)(\zeta)\mapsto
(-\mathbf a(-\zeta),\mathbf b(-\zeta))$
commutes with $L_\delta$.  Splitting any eigenfunction into the two
invariant parity spaces, and using the one-dimensional recessive
space, proves the asserted correspondence for all eigenfunctions.

Rouch\'e's theorem applied to \eqref{spectral:Evans-odd} on
$|\Lambda|=R_1>\Lambda_0$ gives exactly one zero, counted with its
analytic multiplicity.  It is simple, and
$\Lambda=\Lambda_0+O(\rho^{2/3})$.  The coefficients are real for real
parameters, so complex conjugation would otherwise give a second
zero.  The zero is therefore real, and positive for small $\rho$.
The compact-resolvent realization of $L_\delta$ makes this an
exhaustion of the spectrum in the indicated disk.  Algebraic
simplicity of the operator eigenvalue will also follow directly from
the adjoint pairing below, without requiring an Evans multiplicity
theorem.

\subsection{Uniform bounds, normalization, and the spectral projection}
\begin{lemma}\label{spectral:profile}
For $\zeta>0$ and all sufficiently small $\delta$,
\begin{align}
 0<\mathbf a_\delta(\zeta)<\mathbf b_\delta(\zeta)
   &\le \frac C{\langle\zeta\rangle}
                  e^{-c\delta\zeta^3},\label{spectral:positive}\\
 |\mathbf a_\delta(\zeta)|+
 \left|\mathbf b_\delta(\zeta)-\langle\zeta\rangle^{-1}\right|
   &\le C\frac{\min\{\delta^{1/3}|\zeta|,1\}}
                   {\langle\zeta\rangle}.\label{spectral:pointwise}
\end{align}
The second estimate holds on the whole real line, and implies
\begin{equation}\label{spectral:L2limit}
 \left\|\frac{\Phi_\delta}{\sqrt\pi}-\Phi_{\mathrm{inv}}\right\|_2
       \le C\delta^{1/6},\qquad
 \Phi_{\mathrm{inv}}=\frac1{\sqrt\pi}(0,V^{-1/2})^T.
\end{equation}
Furthermore,
\begin{equation}\label{spectral:weighted-profile}
 \|\mathbf a_\delta\|_2\le C\delta^{1/6},\qquad
 \|\Phi_\delta\|_2\approx 1,\qquad
 \|\sqrt V\Phi_\delta\|_2\approx \delta^{-1/6}.
\end{equation}
\end{lemma}
\begin{proof}
The real eigenfunction satisfies
\[
 \mathbf a_\delta'=\frac\zeta V\mathbf a_\delta
                    +(\lambda_\delta-\delta V)\mathbf b_\delta,
 \qquad
 \mathbf b_\delta'=-\frac\zeta V\mathbf b_\delta
                    +(\lambda_\delta-\delta V)\mathbf a_\delta.
\]
Therefore
\[
 (\mathbf a_\delta^2-\mathbf b_\delta^2)'
       =\frac{2\zeta}V(\mathbf a_\delta^2+\mathbf b_\delta^2).
\]
Square integrability supplies a sequence $\zeta_n\to\infty$ on which
both components tend to zero.  Monotonicity then implies
$\mathbf a_\delta^2-\mathbf b_\delta^2\le0$ for $\zeta>0$.
Equality at any positive point would, by integrating the displayed
identity and using uniqueness of the ODE, force the solution to
vanish identically.  Thus $|\mathbf a_\delta|<\mathbf b_\delta$;
the sign of the second component is fixed by its value $1$ at zero.

For $A=\mathbf a_\delta/\sqrt V$ and
$B=\sqrt V\mathbf b_\delta$, the first equation of
\eqref{spectral:AB} changes sign exactly at
$\zeta=(\lambda_\delta/\delta-1)^{1/2}$.
It follows that $A$ first strictly increases and then strictly
decreases.  The sequence just used gives $A(\zeta_n)\to0$, so
$A>0$ at every positive finite point.  Consequently $B$ also first
increases and then decreases.  On its increasing interval,
\[
 \frac{B'}B=(\lambda_\delta-\delta V)
                  \frac{\mathbf a_\delta}{\mathbf b_\delta}
       \le\lambda_\delta,
\]
and hence
\begin{equation}\label{spectral:Bbounded}
 0<B(\zeta)\le
 \exp\bigl(\lambda_\delta\sqrt{\lambda_\delta/\delta-1}\bigr)
       \le e^{C\delta^{1/2}}\le C.
\end{equation}
At $X_m$, the center and stable second components both tend to $1$.
Their proportionality constant at the eigenvalue is thus bounded.
The formula \eqref{spectral:reconstruct} and its exponential bound
imply $B(\zeta)\le C e^{-c(\rho\zeta)^3}$ for
$\rho\zeta\ge1$.  The bound \eqref{spectral:Bbounded} supplies the
remaining interval.  This proves \eqref{spectral:positive}.

Integrating the first equation of \eqref{spectral:AB} from zero gives
\[
 0<A(\zeta)\le C\lambda_\delta\arctan\zeta
       \le C\rho^2\min\{\zeta,1\}.
\]
Thus, using also $\mathbf a_\delta<\mathbf b_\delta$,
\[
 \sqrt V\,|\mathbf a_\delta|
       \le C\min\{\rho^2(1+\zeta^2)\min\{\zeta,1\},1\}
       \le C\min\{\rho\zeta,1\}.
\]
For the second component, $|B'|\le C(\lambda_\delta+\delta V)$.
The exact integration from zero, retaining its zero there, gives
\[
 |B(\zeta)-1|\le
 C\bigl[(\lambda_\delta+\delta)\zeta+\delta\zeta^3\bigr].
\]
On $0\le\zeta\le\rho^{-1}$ the right-hand side is at most
$C\rho\zeta$.  On the remaining interval use
\eqref{spectral:Bbounded}.  Parity now proves
\eqref{spectral:pointwise} on $\mathbb R$.

Finally,
\[
 \int_{\mathbb R}\frac{\min\{\rho|\zeta|,1\}^2}
                           {1+\zeta^2}\,d\zeta\le C\rho.
\]
This proves \eqref{spectral:L2limit} and the first two assertions
of \eqref{spectral:weighted-profile}.  The exponential bound gives
$\int V|\Phi_\delta|^2\le C\rho^{-1}$.  Conversely,
\eqref{spectral:pointwise} gives $B\ge1/2$ on
$0\le\zeta\le c\rho^{-1}$ for a fixed sufficiently small $c>0$,
so $\int V|\Phi_\delta|^2\ge c\rho^{-1}$.
\end{proof}

Since $L_\delta^*=
\operatorname{diag}(-1,1)L_\delta\operatorname{diag}(-1,1)$,
the adjoint eigenfunction is
\[
 \Phi_\delta^*=(-\mathbf a_\delta,\mathbf b_\delta)^T,
 \qquad
 \langle\Phi_\delta,\Phi_\delta^*\rangle
     =\|\mathbf b_\delta\|_2^2-\|\mathbf a_\delta\|_2^2
     \longrightarrow\pi.
\]
A Jordan vector would solve
$(L_\delta+\lambda_\delta)Y=\Phi_\delta$; pairing with
$\Phi_\delta^*$ contradicts this nonzero limit.  The already
one-dimensional eigenspace is therefore algebraically simple.  Its
Riesz projection and complement are
\begin{equation}\label{spectral:projection}
 P_\delta\mathbf G
   =\frac{\langle\mathbf G,\Phi_\delta^*\rangle}
          {\langle\Phi_\delta,\Phi_\delta^*\rangle}\Phi_\delta,
 \qquad Q_\delta=I-P_\delta,
 \qquad \|P_\delta\|+\|Q_\delta\|\le C.
\end{equation}
This also completes the proof of Proposition~\ref{spectral:slow}.

\subsection{A physical-space bound for the slow mode}
The following bound avoids estimating the horizontal magnetic
component by the absolute integral of its Fourier transform.  That
absolute integral has an unnecessary logarithmic loss.

\begin{lemma}\label{spectral:physical}
Let $\nu>0$, $k\in\mathbb Z\setminus\{0\}$, and
$0<\delta=\nu k^2<\delta_0$, with $\delta_0$ sufficiently small.
Suppose
\[
 S_k(\xi)
 \in\operatorname{span}\bigl\{|k|^{-1/2}\Phi_\delta(\xi/k)\bigr\},
 \qquad
 \Phi_\delta=\binom{\mathbf a_\delta}{\mathbf b_\delta},
 \qquad \Phi_\delta(0)=\binom01.
\]
Define
\[
 \begin{aligned}
 u_k^{\rm sl}(y)&:=\mathcal F_\xi^{-1}
 \left[\frac{\ii(\xi,-k)^{\mathsf T}}{\sqrt{k^2+\xi^2}}(S_k(\xi))_1\right](y),\\
 h_k^{\rm sl}(y)&:=\mathcal F_\xi^{-1}
 \left[\frac{\ii(\xi,-k)^{\mathsf T}}{\sqrt{k^2+\xi^2}}(S_k(\xi))_2\right](y).
 \end{aligned}
\]
Then
\begin{equation}\label{spectral:physical-bound}
 \|(u_k^{\rm sl},h_k^{\rm sl})\|_{L_y^\infty}
 \le C|k|^{1/2}\|S_k\|_{L_\xi^2},
\end{equation}
where $C$ is independent of $\nu,k$, and $S_k$.
\end{lemma}
\begin{proof}
It suffices to work with the profile at $|k|=1$.  We first claim
$\|\mathbf a_\delta\|_{L^1(\mathbb R)}\le C$.
On $0\le\zeta\le\rho^{-1}$, the bound for $A$ in the preceding proof
gives $\mathbf a_\delta\le C\rho^2\langle\zeta\rangle$,
whose integral on that interval is bounded.  For
$\zeta\ge\rho^{-1}$ and small $\delta$,
\[
 -B'=(\delta V-\lambda_\delta)\sqrt V\,\mathbf a_\delta
       \ge c\delta\zeta^3\mathbf a_\delta
       \ge c\mathbf a_\delta.
\]
Integrating and using the boundedness and decay of $B$ proves the
claim, with the negative half-line following by parity.

Up to signs and factors of modulus one, the velocity multipliers
are $\zeta\mathbf a_\delta/\sqrt V$ and
$\mathbf a_\delta/\sqrt V$; their absolute integrals are bounded.
The vertical magnetic multiplier is $B/V$, also uniformly
integrable by \eqref{spectral:Bbounded}.  The horizontal magnetic
multiplier is $\ii\zeta B/V$.  Since $B$ is even, its inverse transform
is a constant multiple of
\[
 \int_0^\infty\frac{\zeta}{1+\zeta^2}B(\zeta)
                        \sin(y\zeta)\,d\zeta.
\]
The primitives
\[
 \int_0^R\frac{\zeta}{1+\zeta^2}\sin(y\zeta)\,d\zeta
\]
are bounded uniformly in $R\ge0$ and $y\in\mathbb R$.
Here is a direct proof, including the required integration by parts.
The part below $1$ is bounded in absolute value by
$\int_0^1\zeta/(1+\zeta^2)\,d\zeta=\tfrac12\log2$.
For $\zeta\ge1$ write
$\frac{\zeta}{1+\zeta^2}=\frac1\zeta-\frac1{\zeta(1+\zeta^2)}$.
The second term has a uniformly bounded absolute integral.  When
$y\ne0$, the substitution $s=|y|\zeta$ reduces the first term to
an interval integral of $\sin s/s$, up to the sign of $y$.
Below $s=1$, its absolute integral is at most $1$.  For
$1\le a\le b$, ordinary integration by parts gives
\[
 \int_a^b\frac{\sin s}{s}\,ds
     =\left[-\frac{\cos s}{s}\right]_a^b
                    -\int_a^b\frac{\cos s}{s^2}\,ds,
 \qquad
 \left|\int_a^b\frac{\sin s}{s}\,ds\right|\le\frac3a\le3.
\]
Splitting an interval at $1$ proves the desired uniform bound.
The case $y=0$ has a zero integrand.

The positive function $B$ first increases and then decreases, is
bounded by an absolute constant, and tends to zero.  More explicitly,
with the turning point already identified in the preceding lemma,
\[
 \operatorname{Var}_{[0,\infty)}B
   =2B\left(\sqrt{\lambda_\delta/\delta-1}\right)-B(0)
   \le C.
\]
Consequently $dB$ is a finite signed Lebesgue--Stieltjes measure,
with total variation bounded independently of $\delta$.  For every
finite $R$, integration by parts for a continuous function of bounded
variation and an absolutely continuous primitive gives
\begin{align*}
 &\int_0^R B(\zeta)\frac{\zeta}{1+\zeta^2}
                                  \sin(y\zeta)\,d\zeta\\
 &\quad=B(R)\int_0^R\frac{s}{1+s^2}\sin(ys)\,ds
    -\int_{(0,R]}\left(\int_0^\zeta
             \frac{s}{1+s^2}\sin(ys)\,ds\right)dB(\zeta).
\end{align*}
The endpoint at zero vanishes because the primitive is zero there.
In the present situation $B$ is continuously differentiable, so the
last Stieltjes integral is also the usual integral against
$B'(\zeta)\,d\zeta$; the bounded-variation formulation records the
uniform estimate without taking the absolute value of the original
oscillatory kernel.  The primitive bound gives
\[
 \left|\int_0^R B(\zeta)\frac{\zeta}{1+\zeta^2}
                                    \sin(y\zeta)\,d\zeta\right|
 \le C\bigl(|B(R)|+\operatorname{Var}_{[0,R]}B\bigr)\le C.
\]
As $R\to\infty$, the boundary term tends to zero.  Dominated
convergence with respect to the finite measure $|dB|$ justifies
the limit in the Stieltjes integral.  Equivalently, for each fixed
$\delta>0$ the cubic tail bound for $B$ makes the original integral
absolutely convergent.  We have therefore proved its bound uniformly
in both $y$ and $\delta$.

All four inverse transforms are consequently uniformly bounded.
The change of variables $\xi=k\zeta$ in Fourier inversion contributes
$|k|^{1/2}$, and $\|\Phi_\delta\|_2\approx 1$, together with homogeneity, yields
\eqref{spectral:physical-bound}.
\end{proof}

\begin{lemma}
\label{spectral:physical-gradient}
Under the assumptions and definitions of Lemma~\ref{spectral:physical},
\begin{equation}\label{eq:adjoint-profile-W11}
 \|(\ii k,\partial_y)(u_k^{\rm sl},h_k^{\rm sl})\|_{L_y^1}
 \le C|k|^{1/2}\|S_k\|_{L_\xi^2}.
\end{equation}
The same bound holds for fields reconstructed from a vector in
the span of $|k|^{-1/2}\Phi_\delta^*(\xi/k)$, with the $L_\xi^2$ norm
of that vector on the right. Here
$\Phi_\delta^*=(-\mathbf a_\delta,\mathbf b_\delta)^{\mathsf T}$.
\end{lemma}
\begin{proof}
For the functions $A,B$ in \eqref{spectral:AB}, evaluated at
the parameter $\delta=\nu k^2$, the profile equations and the cubic tail
estimate give
\begin{gather*}
 \|B\|_2\lesssim\delta^{-1/6},\qquad
 \|B'\|_2\lesssim\delta^{1/6},\\
 \|A\|_{2}+\delta^{1/3}\|\zeta A\|_2+\delta^{2/3}\|\zeta^2A\|_2
    \lesssim \delta^{1/2},\\
 \|A'\|_{L^2}\lesssim \delta^{2/3},\quad
 \|(\zeta A)'\|_2\lesssim \delta^{1/2},\quad
 \|(\zeta^2 A)'\|_2\lesssim \delta^{1/6}.
\end{gather*}
Indeed, these follow by differentiating
$A=\mathbf a_\delta/\sqrt{1+\zeta^2}$ and
$B=\sqrt{1+\zeta^2}\mathbf b_\delta$ in
\eqref{spectral:AB}, and integrating separately on
$|\zeta|\le\delta^{-1/3}$ and its complement.
The Fourier moment inequality
\[
 \|\mathcal F_\zeta^{-1}g\|_{L^1}
 \lesssim\|g\|_2^{1/2}\|g'\|_2^{1/2}
\]
therefore controls the velocity stream and its first two derivatives.
For the magnetic stream, use
\[
 \frac{\mathbf b_\delta}{\sqrt{1+\zeta^2}}
       =\frac{B}{1+\zeta^2},\qquad
 \|\mathcal F_\zeta^{-1}B\|_1\lesssim1,\qquad
 (1-\partial_y^2)^{-1}f=\tfrac12e^{-|\cdot|}*f.
\]
The kernel and its first derivative are in $L^1$, and
$\partial_y^2(1-\partial_y^2)^{-1}
=(1-\partial_y^2)^{-1}-I$ is bounded on $L^1$.
Rescaling $\xi=k\zeta$, using $\|\Phi_\delta\|_2\approx 1$,
and applying homogeneity gives \eqref{eq:adjoint-profile-W11}.
The adjoint profile changes only the sign of the velocity component,
so the same bound holds for the adjoint fields.
\end{proof}

\section{The projected resolvent and the faster semigroup}
\label{sec:resolvent}

All scalar products in this section are linear in the first argument.
The variable is $\zeta\in\mathbb R$, and the Hilbert space for the
first-order system is $L^2(\mathbb R;\mathbb C^2)$.  Recall
\[
 V=1+\zeta^2,\qquad D_\pm=\partial_\zeta\pm\frac{\zeta}{V},\qquad
 \mathcal A=\begin{pmatrix}0&D_+\\D_-&0\end{pmatrix},
 \qquad L_\delta=-\mathcal A-\delta V.
\]
In particular, $\mathcal A^*=-\mathcal A$ on $H^1(\mathbb R;\mathbb C^2)$.

\subsection{Domains and existence of the resolvent}

\begin{lemma}\label{resolvent:domain}
For every $\delta>0$, the closure of $L_\delta$ initially defined on
$C_c^\infty(\mathbb R;\mathbb C^2)$ has domain
\[
 \mathcal D(L_\delta)=
 H^1(\mathbb R;\mathbb C^2)\cap
 \{\mathbf G:V\mathbf G\in L^2(\mathbb R;\mathbb C^2)\}.
\]
The operator $-L_\delta-\delta$ is maximal accretive.  Consequently
$e^{tL_\delta}$ is a strongly continuous semigroup satisfying
$\|e^{tL_\delta}\|_{2\to2}\le e^{-\delta t}$, and
\begin{equation}\label{resolvent:elementary-resolvent}
 \|(\ii\tau-L_\delta)^{-1}\|_{2\to2}\le\delta^{-1}
 \qquad(\tau\in\mathbb R).
\end{equation}
The resolvent is compact.
\end{lemma}

\begin{proof}
Write
\[
 \mathcal A=J\partial_\zeta+
 \frac{\zeta}{V}\begin{pmatrix}0&1\\-1&0\end{pmatrix},
 \qquad J=\begin{pmatrix}0&1\\1&0\end{pmatrix}.
\]
A constant unitary matrix diagonalizes $J$.  The resulting scalar
operators $\pm\partial_\zeta+\delta(V-1)$ are maximal accretive:
their negative generators have the explicit contraction semigroups
\[
 f(\zeta)\longmapsto
 \exp\left(-\delta\int_0^t
       ((\zeta\mp r)^2)\,dr\right)f(\zeta\mp t).
\]
The remaining matrix multiplication operator is bounded and
skew-adjoint.  For a sufficiently large positive real resolvent
parameter, its addition preserves surjectivity by the Neumann series;
accretivity then gives maximal accretivity.  Adding the constant
$\delta$ proves the contraction and resolvent assertions.

For completeness, the domain is identified without relying on a
formal sum of unbounded operators.  Integration by parts gives, for
$\mathbf G\in C_c^\infty$,
\[
 \|(J\partial_\zeta+\delta V)\mathbf G\|_2^2
 =\|\partial_\zeta\mathbf G\|_2^2+
   \delta^2\|V\mathbf G\|_2^2
   -\delta\langle JV'\mathbf G,\mathbf G\rangle.
\]
Since $\delta|V'|\le\frac12\delta^2V^2+C_\delta$, the bounded
matrix term in $\mathcal A$ can be absorbed to obtain
\begin{equation}\label{resolvent:graph}
 \|\partial_\zeta\mathbf G\|_2^2+
 \delta^2\|V\mathbf G\|_2^2
 \le C_\delta\bigl(\|L_\delta\mathbf G\|_2^2+
                         \|\mathbf G\|_2^2\bigr).
\end{equation}
Cutoff and mollification approximate every function in the displayed
domain in its natural norm; the same operations show that
$C_c^\infty$ is a core for the explicit transport generators.
Thus the generator and the closure on $C_c^\infty$ agree, and
\eqref{resolvent:graph} proves the asserted domain.
Finally, bounded subsets of this graph domain are relatively compact
in $L^2$: use Rellich compactness on bounded intervals and
$\|1_{|\zeta|>R}\mathbf G\|_2\le (1+R^2)^{-1}\|V\mathbf G\|_2$
outside them.  This proves compactness of the resolvent.
\end{proof}

\subsection{The inviscid spectral representation}

Set
\[
 H=D_-^*D_-=-D_+D_-=-\partial_\zeta^2+V^{-2},
 \qquad g=\frac{1}{\sqrt\pi\sqrt V},\qquad
 \Phi_{\mathrm{inv}}=\begin{pmatrix}0\\g\end{pmatrix}.
\]
The domain of $H$ is $H^2(\mathbb R)$.  Direct solution of the
first-order equations gives
\begin{equation}\label{resolvent:kernels}
 \ker D_-=\{0\},\qquad \ker D_+=\operatorname{span}\{g\},
 \qquad\ker\mathcal A=\operatorname{span}\{\Phi_{\mathrm{inv}}\}.
\end{equation}
The polar decomposition of $D_-$ is
\[
 D_-=\mathcal V H^{1/2},\qquad
 \mathcal V^*\mathcal V=I,\qquad
 \mathcal V\mathcal V^*=I-\langle\,\cdot\,,g\rangle g.
\]
Here $\mathcal V$ is the bounded extension of $D_-H^{-1/2}$ from its initial domain.  The statement about its final space uses
\emph{the closure} of the range:
\[
 \overline{\operatorname{Ran}D_-}
       =(\ker D_-^*)^\perp=\{g\}^\perp.
\]
In particular, no boundedness of $H^{-1/2}$ or closedness of
$\operatorname{Ran}D_-$ is being assumed.

We give the scattering ingredients needed below.  The scalar Jost
solutions of $Hf_\pm=\mu^2f_\pm$, $\mu>0$, are normalized by
\[
 f_+(\zeta,\mu)\sim e^{\ii\mu\zeta}\quad(\zeta\to+\infty),
 \qquad
 f_-(\zeta,\mu)\sim e^{-\ii\mu\zeta}\quad(\zeta\to-\infty),
\]
with the corresponding differentiated asymptotics.  They are
constructed by the Volterra equations, for example
\begin{equation}\label{resolvent:jost-volterra}
 f_+(\zeta,\mu)=e^{\ii\mu\zeta}
 +\int_\zeta^\infty
   \frac{\sin(\mu(z-\zeta))}{\mu}
   V(z)^{-2} f_+(z,\mu)\,dz.
\end{equation}
Evenness and reality of the potential give
\[
 f_-(\zeta,\mu)=f_+(-\zeta,\mu),\qquad
 f_\pm(\zeta,-\mu)=\overline{f_\pm(\zeta,\mu)}.
\]
Write $\operatorname{Wr}(f_-,f_+)=f_-f_+'-f_-'f_+$.  This Wronskian is nonzero
for $\mu>0$: otherwise $f_+$ would be proportional to $f_-$,
whereas the conserved current $\operatorname{Im}(\overline f f')$
is positive at the right end for $f_+$ and negative at the left
end for every nonzero multiple of $f_-$.  Define the transmission
coefficient $\mathcal T(\mu)=2\ii\mu/\operatorname{Wr}(f_-,f_+)$.  Conservation of the
Wronskian gives the scattering identities
\begin{align}
 \mathcal T(\mu)f_+(\zeta,\mu)
   &=\overline{f_-(\zeta,\mu)}+R_-(\mu)f_-(\zeta,\mu),
       \label{resolvent:scattering}\\
 \mathcal T(\mu)f_-(\zeta,\mu)
   &=\overline{f_+(\zeta,\mu)}+R_+(\mu)f_+(\zeta,\mu),\notag\\
 |\mathcal T(\mu)|^2+|R_\pm(\mu)|^2&=1.\notag
\end{align}
At zero energy one can solve the equation explicitly:
\begin{equation}\label{resolvent:zero-jost}
 f_\pm(\zeta,0)=\sqrt V\left(\frac\pi2\mp\arctan\zeta\right),
 \qquad \operatorname{Wr}(f_-(\cdot,0),f_+(\cdot,0))=-\pi.
\end{equation}
The Volterra equations and their differentiated versions show
continuity of this Wronskian at $\mu=0$.  Thus
\begin{equation}\label{resolvent:transmission}
 |\mathcal T(\mu)|\le C\min\{\mu,1\}\qquad(\mu>0).
\end{equation}

Define the two normalized scattering states by
\begin{equation}\label{resolvent:scalar-states}
 \varphi_L(\zeta,\mu)=\frac{\mathcal T(\mu)}{\sqrt{2\pi}}f_+(\zeta,\mu),
 \qquad
 \varphi_R(\zeta,\mu)=\frac{\mathcal T(\mu)}{\sqrt{2\pi}}f_-(\zeta,\mu).
\end{equation}
The one-dimensional distorted Fourier theorem gives a unitary map
\begin{equation}\label{resolvent:scalar-transform}
 (\mathcal F_H f)_j(\mu)
       =\int_{\mathbb R}f(\zeta)
                   \overline{\varphi_j(\zeta,\mu)}\,d\zeta,
 \qquad
 \mathcal F_H:L^2(\mathbb R)\longrightarrow
       L^2((0,\infty);\mathbb C^2),
\end{equation}
which diagonalizes $H$ as multiplication by $\mu^2$ and $H^{1/2}$
as multiplication by $\mu$; see \cite[Lemma~2.11]{chen20221}.
We check the hypotheses to specify precisely the theorem being used.
The real potential $V^{-2}$ satisfies
$\langle\zeta\rangle^{\vartheta}V^{-2}\in L^1$ for every $\vartheta<3$, so in particular for some $\vartheta>5/2$.  It has no zero resonance
by \eqref{resolvent:zero-jost}.  Nonnegativity excludes negative
eigenvalues.  A zero eigenfunction would have zero quadratic form,
and hence vanish.  At positive energy every solution is a linear
combination of $f_+(\zeta,\mu)$ and its conjugate at $+\infty$;
their asymptotics exclude nonzero $L^2$ solutions.  Thus there are no
bound states, as required.  This standard scalar spectral theorem is
the only scattering completeness theorem invoked here.

\begin{lemma}\label{resolvent:uniform-states}
For $j=L,R$,
\[
 \sup_{\mu>0,\,\zeta\in\mathbb R}
 \left(|\varphi_j(\zeta,\mu)|+
       \frac{|D_-\varphi_j(\zeta,\mu)|}{\mu}\right)<\infty.
\]
\end{lemma}

\begin{proof}
We include the low-energy estimate, where normalization is essential.
For $0<\mu\le1$, the bound
$|\sin(\mu(z-\zeta))/\mu|\le |z-\zeta|$ in
\eqref{resolvent:jost-volterra}, followed by the Volterra version
of Gronwall's inequality, gives
\[
 |f_+(\zeta,\mu)|\le C\quad(\zeta\ge0),\qquad
 |f_-(\zeta,\mu)|\le C\quad(\zeta\le0).
\]
For instance, on $\zeta\ge0$ the iterated kernel is bounded using
$\int_0^\infty zV(z)^{-2}\,dz<\infty$.
On the other half-line, splitting the integral at zero and dividing
by $1+|\zeta|$ yields
\[
 \frac{|f_+(\zeta,\mu)|}{1+|\zeta|}
 \le C+\int_\zeta^0(1+|z|)V(z)^{-2}
          \frac{|f_+(z,\mu)|}{1+|z|}\,dz
 \qquad(\zeta<0).
\]
Hence $|f_+(\zeta,\mu)|\le C\langle\zeta\rangle$ on the whole
line.  Differentiating \eqref{resolvent:jost-volterra} gives
\[
 \partial_\zeta f_+(\zeta,\mu)=\ii\mu e^{\ii\mu\zeta}
 -\int_\zeta^\infty\cos(\mu(z-\zeta))
                 V(z)^{-2}f_+(z,\mu)\,dz,
\]
and consequently $\|\partial_\zeta f_+\|_\infty\le C$ and
$\|D_-f_+\|_\infty\le C$.  Reflection gives the same estimates
for $f_-$.  Together with \eqref{resolvent:transmission}, these
prove the required bound on $\mu^{-1}D_-\varphi_j$.

The undifferentiated scattering states are bounded on their natural
half-lines directly from \eqref{resolvent:scalar-states}.  On the
other half-lines use \eqref{resolvent:scattering}, the just-proved
natural-half-line bounds, and $|R_\pm|\le1$.  This proves their
uniform boundedness on the whole line.  Finally, for $\mu\ge1$
use $|\sin(\mu(z-\zeta))/\mu|\le\mu^{-1}$ in the Volterra
equation on the whole line.  It gives $\|f_\pm\|_\infty\le C$
and $\|\partial_\zeta f_\pm\|_\infty\le C\mu$.  Since
$|\mathcal T|\le1$, the high-energy bounds follow as well.
\end{proof}

For $\mathbf G=(\mathbf a,\mathbf b)^T$, polar decomposition
gives the orthogonal coordinates
$\mathbf a$, $\mathcal V^*\mathbf b$, and $\langle\mathbf b,g\rangle$.
In these coordinates $\mathcal A$ becomes
\[
 \begin{pmatrix}0&-H^{1/2}\\H^{1/2}&0\end{pmatrix}\oplus0.
\]
For $\sigma\in\{-1,1\}$ and $j=L,R$, set
\begin{equation}\label{resolvent:system-states}
 \Xi_{\sigma,j}(\zeta,\mu)=\frac1{\sqrt2}
 \begin{pmatrix}
 \varphi_j(\zeta,\mu)\\
 -\sigma \ii\mu^{-1}D_-\varphi_j(\zeta,\mu)
 \end{pmatrix}.
\end{equation}
Then $\mathcal A\Xi_{\sigma,j}=\sigma \ii\mu\Xi_{\sigma,j}$.
The continuous spectral coefficients are
\[
 \widetilde{\mathbf G}_{\sigma,j}(\mu)=\frac1{\sqrt2}
 \bigl[(\mathcal F_H\mathbf a)_j(\mu)
        +\sigma \ii(\mathcal F_H\mathcal V^*\mathbf b)_j(\mu)\bigr].
\]
For compactly supported smooth $\mathbf G$, this equals
$\int\mathbf G(\zeta)\cdot
\overline{\Xi_{\sigma,j}(\zeta,\mu)}\,d\zeta$.
Indeed $\mathcal V^*=H^{-1/2}D_-^*$ on its natural core, and
integration by parts identifies the second component; density then
extends the equality.  Combining the two unitary maps proves, in
the $L^2$ sense,
\begin{align}
 \mathbf G&=\langle\mathbf G,\Phi_{\mathrm{inv}}\rangle \Phi_{\mathrm{inv}}+
   \sum_{\sigma=\pm1}\sum_{j=L,R}\int_0^\infty
       \Xi_{\sigma,j}(\cdot,\mu)
                  \widetilde{\mathbf G}_{\sigma,j}(\mu)\,d\mu,
       \label{resolvent:expansion}\\
 \|\mathbf G\|_2^2&=|\langle\mathbf G,\Phi_{\mathrm{inv}}\rangle|^2+
       \sum_{\sigma,j}\int_0^\infty
            |\widetilde{\mathbf G}_{\sigma,j}(\mu)|^2\,d\mu,
       \label{resolvent:parseval}\\
 \|(\mathcal A+\ii\tau)\mathbf G\|_2^2
       &=\tau^2|\langle\mathbf G,\Phi_{\mathrm{inv}}\rangle|^2+
       \sum_{\sigma,j}\int_0^\infty
          |\tau+\sigma\mu|^2
            |\widetilde{\mathbf G}_{\sigma,j}(\mu)|^2\,d\mu.
       \label{resolvent:spectral-residual}
\end{align}
The last identity is valid for $\mathbf G\in\mathcal D(\mathcal A)$.
The representation of $e^{t\mathcal A}$ follows by multiplying
each continuous coefficient by $e^{\sigma \ii\mu t}$ and leaving
the coefficient of $\Phi_{\mathrm{inv}}$ unchanged.

\begin{remark}
    Note that the physical meaning of the projection $\langle \mathbf G,\Phi_{\mathrm{inv}}\rangle=0$ is $\int_{\mathbb{R}}\frac{\widehat{j}(k,\xi)}{k^2+\xi^2}d\xi=-\int_{\mathbb{R}}\widehat{\phi}(k,\xi)d\xi=0$ for all $k\neq 0$, which means $h^y(x,y=0)=0$ for $x\in \mathbb{T}$. 
\end{remark}

\subsection{A local estimate uniform on the imaginary axis}

\begin{lemma}\label{resolvent:local}
There is an absolute constant $C$ such that, for every $R\ge1$,
$\tau\in\mathbb R$, and
$\mathbf w\in H^1(\mathbb R;\mathbb C^2)$ supported in $[-2R,2R]$,
\begin{equation}\label{resolvent:local-estimate}
 \|\mathbf w\|_2\le
 CR\|(\mathcal A+\ii\tau)\mathbf w\|_2+
 C|\langle\mathbf w,\Phi_{\mathrm{inv}}\rangle|.
\end{equation}
\end{lemma}

\begin{proof}
Lemma~\ref{resolvent:uniform-states} implies
$|\widetilde{\mathbf w}_{\sigma,j}(\mu)|\le C\|\mathbf w\|_1$.
For any $\kappa>0$, split each integral in
\eqref{resolvent:parseval} into
$|\tau+\sigma\mu|\le\kappa/R$ and its complement.
Each of these intervals, intersected with $(0,\infty)$, has length
at most $2\kappa/R$, independently of $\tau$.  Therefore
\[
 \|\mathbf w\|_2^2\le |\langle\mathbf w,\Phi_{\mathrm{inv}}\rangle|^2
  +C\frac\kappa R\|\mathbf w\|_1^2
  +\frac{R^2}{\kappa^2}
       \|(\mathcal A+\ii\tau)\mathbf w\|_2^2.
\]
The support assumption gives $\|\mathbf w\|_1^2\le4R\|\mathbf w\|_2^2$.
Choose one fixed $\kappa>0$ small enough to absorb the middle term;
then take square roots.  The constants do not depend on $R$ or
$\tau$.  In particular, the spectral interval need not be centered
at zero, and this argument proves uniformity for all $\tau$.
\end{proof}

\subsection{Removal of the slow eigenmode}

We use the real eigenfunction constructed above, with the
pointwise normalization
\[
 L_\delta\Phi_\delta=-\lambda_\delta\Phi_\delta,
 \qquad\Phi_\delta(0)=\begin{pmatrix}0\\1\end{pmatrix},
 \qquad\lambda_\delta>0.
\]
The previously proved profile estimate implies
\begin{equation}\label{resolvent:profile-projection}
 \left\|\frac{\Phi_\delta}{\sqrt\pi}-\Phi_{\mathrm{inv}}\right\|_2
       \le C\delta^{1/6},\qquad
 \|\mathbf a_\delta\|_2\le C\delta^{1/6}.
\end{equation}
The adjoint eigenfunction and the corresponding projections are
\begin{equation}\label{resolvent:projection}
 \Phi_\delta^*=\begin{pmatrix}-\mathbf a_\delta\\\mathbf b_\delta\end{pmatrix},
 \qquad
 P_\delta\mathbf G=
  \frac{\langle\mathbf G,\Phi_\delta^*\rangle}
       {\langle\Phi_\delta,\Phi_\delta^*\rangle}\Phi_\delta,
 \qquad Q_\delta=I-P_\delta.
\end{equation}
Indeed, conjugating $L_\delta$ by $\operatorname{diag}(-1,1)$
gives $L_\delta^*$.  Moreover,
\[
 \langle\Phi_\delta,\Phi_\delta^*\rangle
   =\|\mathbf b_\delta\|_2^2-\|\mathbf a_\delta\|_2^2
      \longrightarrow\pi.
\]
Thus $P_\delta$ and $Q_\delta$ are uniformly bounded for sufficiently
small $\delta$, commute with $L_\delta$ and its resolvent, and
\begin{equation}\label{resolvent:adjoint-profile-projection}
 \left\|\frac{\Phi_\delta^*}{\sqrt\pi}-\Phi_{\mathrm{inv}}\right\|_2
       \le C\delta^{1/6}.
\end{equation}
The factor $1/\sqrt\pi$ in this estimate is necessary because
the eigenfunction is normalized at $\zeta=0$, not in $L^2$.

\begin{proposition}\label{resolvent:projected}
There exist $\delta_0,C>0$ such that
\begin{equation}\label{resolvent:projected-bound}
 \sup_{\tau\in\mathbb R}
 \|(\ii\tau-L_\delta)^{-1}Q_\delta\|_{2\to2}
       \le C\delta^{-1/3},\qquad 0<\delta<\delta_0.
\end{equation}
\end{proposition}

\begin{proof}
By Lemma~\ref{resolvent:domain} the resolvent already exists on
the whole imaginary axis.  It suffices to estimate a solution
\[
 (\ii\tau+\mathcal A+\delta V)\mathbf w=\mathbf f,
 \qquad P_\delta\mathbf w=0.
\]
Taking real parts yields
\begin{equation}\label{resolvent:tail-energy}
 \delta\|\sqrt V\mathbf w\|_2^2
    =\operatorname{Re}\langle\mathbf f,\mathbf w\rangle
    \le\|\mathbf f\|_2\|\mathbf w\|_2,
 \qquad
 \|1_{|\zeta|\ge R}\mathbf w\|_2
 \le\delta^{-1/2}R^{-1}
          \|\mathbf f\|_2^{1/2}\|\mathbf w\|_2^{1/2}.
\end{equation}
Choose a real cutoff $\chi\in C_c^\infty((-2,2))$, equal to one
on $[-1,1]$, with $0\le\chi\le1$, and write
$\chi_R(\zeta)=\chi(\zeta/R)$.  Since
\[
 (\mathcal A+\ii\tau)(\chi_R\mathbf w)
 =\chi_R\mathbf f-\delta V\chi_R\mathbf w
       +[\mathcal A,\chi_R]\mathbf w,
 \qquad [\mathcal A,\chi_R]=R^{-1}\chi'(\zeta/R)J,
\]
Lemma~\ref{resolvent:local} and
$\|\mathbf w\|_2\le\|\chi_R\mathbf w\|_2+
\|1_{|\zeta|\ge R}\mathbf w\|_2$ give
\begin{align*}
 \|\mathbf w\|_2
 &\le CR\|\mathbf f\|_2+C\delta R^3\|\mathbf w\|_2
       +C\|1_{|\zeta|\ge R}\mathbf w\|_2
       +C|\langle\chi_R\mathbf w,\Phi_{\mathrm{inv}}\rangle|.
\end{align*}
The cutoff in the last scalar product must be retained.  Orthogonality
to the adjoint eigenfunction gives the correct estimate
\begin{align*}
 |\langle\chi_R\mathbf w,\Phi_{\mathrm{inv}}\rangle|
 &\le |\langle\mathbf w,\Phi_{\mathrm{inv}}-\Phi_\delta^*/\sqrt\pi\rangle|
       +|\langle(\chi_R-1)\mathbf w,\Phi_{\mathrm{inv}}\rangle|\\
 &\le C\delta^{1/6}\|\mathbf w\|_2
       +\|1_{|\zeta|\ge R}\mathbf w\|_2.
\end{align*}
Consequently
\begin{align*}
 \|\mathbf w\|_2
 &\le CR\|\mathbf f\|_2
       +C(\delta R^3+\delta^{1/6})\|\mathbf w\|_2\\
 &\quad+C\delta^{-1/2}R^{-1}
           \|\mathbf f\|_2^{1/2}\|\mathbf w\|_2^{1/2}.
\end{align*}
Choose a fixed sufficiently small $d>0$ and then
$R=d\delta^{-1/3}$.  For sufficiently small $\delta$ one has
$R\ge1$ and the middle term is absorbed.  Young's inequality
absorbs another quarter of $\|\mathbf w\|_2$ and leaves
\[
 \|\mathbf w\|_2\le
 C\bigl(R+\delta^{-1}R^{-2}\bigr)\|\mathbf f\|_2
 \le C\delta^{-1/3}\|\mathbf f\|_2.
\]
For any $\mathbf G$, take
$\mathbf f=Q_\delta\mathbf G$ and use the uniform bound on
$Q_\delta$.  This proves \eqref{resolvent:projected-bound}.
\end{proof}

\begin{corollary}\label{resolvent:fast-semigroup}
After decreasing $\delta_0$ if necessary, there are constants $c,C>0$
independent of $\delta$ and $t$ such that
\begin{equation}\label{resolvent:fast-decay}
 \|e^{tL_\delta}\mathbf G-e^{-\lambda_\delta t}P_\delta\mathbf G\|_2
 \le C e^{-c\delta^{1/3}t}\|Q_\delta\mathbf G\|_2,
 \qquad t\ge0,\quad 0<\delta<\delta_0.
\end{equation}
\end{corollary}

\begin{proof}
We apply Wei's quantitative Gearhart--Pr\"uss theorem
\cite{Wei2021} on the closed invariant Hilbert subspace
$\Ran Q_\delta$, equipped with the inherited $L^2$ norm.
The restriction of $\e^{tL_\delta}$ to this subspace is a strongly
continuous contraction semigroup, because the full semigroup is contractive
and $Q_\delta$ commutes with it. Consequently the negative of its generator,
the part of $-L_\delta$ on $\mathcal D(L_\delta)\cap\Ran Q_\delta$,
is maximal accretive on $\Ran Q_\delta$.
This statement does not require $Q_\delta$ to be an orthogonal projection.

Proposition~\ref{resolvent:projected} and invariance of the resolvent give
\[
\inf_{\substack{\tau\in\R,\ f\in\mathcal D(L_\delta)\cap\Ran Q_\delta\\
                 \|f\|_2=1}}
   \|(-L_\delta-\ii\tau)f\|_2\ge c\delta^{1/3}.
\]
Wei's theorem therefore yields directly
\[
\|\e^{tL_\delta}|_{\Ran Q_\delta}\|_{2\to2}
 \le \exp\left(\frac\pi2-c\delta^{1/3}t\right),\qquad t\ge0.
\]
Combining this with
$\e^{tL_\delta}P_\delta=\e^{-\lambda_\delta t}P_\delta$
proves \eqref{resolvent:fast-decay}.
\end{proof}

\subsection{Return to the original Fourier modes}
The projections in Theorem~\ref{main:linear} are the conjugates by the unitary rescaling \eqref{eq:rescaling}:
\begin{equation}\label{eq:projection-original}
(P_{\nu,k}G_k)(\xi)
 =|k|^{-1/2}\Bigl(P_{\nu k^2}
     [|k|^{1/2}G_k(k\,\cdot)]\Bigr)(\xi/k),
\qquad \lambda_{\nu,k}=\lambda_{\nu k^2}.
\end{equation}
For $\nu k^2\ge\delta_0$ we set $P_{\nu,k}=0$, $Q_{\nu,k}=I$;
the symbol $\lambda_{\nu,k}$ is only needed when $\nu k^2<\delta_0$.
The slow eigenfunction estimates imply, for every $k$ for which $P_{\nu,k}\ne0$,
\begin{equation}\label{eq:slow-original}
\|(P_{\nu,k}G_k)_1\|_2\le C\delta^{1/6}\|P_{\nu,k}G_k\|_2,
\qquad
\|r_kP_{\nu,k}G_k\|_2\le C|k|\delta^{-1/6}\|P_{\nu,k}G_k\|_2.
\end{equation}
The second bound has a matching lower bound on the nonzero eigenspace.
Thus the spatial $H^1$ multiplier costs $|k|\delta^{-1/6}$ on a slow eigenfunction, rather than $|k|\delta^{-1/3}$.
Since its lifetime in $L_t^2$ is of order $\lambda_{\nu,k}^{-1/2}\approx \delta^{-1/3}$, its integrated derivative norm satisfies
\begin{equation}\label{eq:eigen-diss-loss}
\|r_k\e^{-\lambda_{\nu,k}t}P_{\nu,k}G_k\|_{L_t^2L_\xi^2}
 \approx  |k|\delta^{-1/2}\|P_{\nu,k}G_k\|_2
 =\nu^{-1/2}\|P_{\nu,k}G_k\|_2.
\end{equation}
This is consistent with the energy identity and shows why applying the pointwise algebraic-growth estimate before time integration loses more powers of $\nu$.

\begin{proof}[Completion of the proof of Theorem~\ref{main:linear}]
Proposition~\ref{linear:basic}, the large-$\delta$ energy bound, and \eqref{eq:rescaling} prove \eqref{eq:linear-main}--\eqref{eq:linear-diss-main}.
Proposition~\ref{spectral:slow} and Corollary~\ref{resolvent:fast-semigroup} prove \eqref{eq:split-main}--\eqref{eq:lambda-main}.
Taking data in the slow eigenspace proves the stated obstruction to any faster uniform full-space exponential rate.
The commutator calculation following Proposition~\ref{linear:basic} proves \eqref{eq:growth-main}.

We next prove \eqref{eq:fast-derivative-L1-main}. For $0<\delta<\delta_0$, \eqref{eq:split-main} gives exponential decay of the fast evolution at rate $c\delta^{1/3}$. For $\delta\ge\delta_0$, we have $Q_{\nu,k}=I$, and the energy identity gives
\[
 \|\mathbb{S}_{\nu,k}(t)G_k^{\rm in}\|_2
 \le e^{-\delta t}\|G_k^{\rm in}\|_2.
\]
Since $\delta\ge\delta_0^{2/3}\delta^{1/3}$ in this range, decreasing $c>0$ yields, for every $\delta>0$,
\[
 \|e^{c\delta^{1/3}t}\mathbb{S}_{\nu,k}(t)Q_{\nu,k}G_k^{\rm in}
        \|_{L_t^2L_\xi^2}
 \le C\delta^{-1/6}\|G_k^{\rm in}\|_2.
\]
Here and below $c$ is chosen strictly smaller than the fast decay rate, and the uniform boundedness of $Q_{\nu,k}$ is used. The skew-adjointness of the inviscid part gives the exact identity
\[
 \frac12\frac d{dt}
   \|\mathbb{S}_{\nu,k}(t)Q_{\nu,k}G_k^{\rm in}\|_2^2
 +\nu\|r_k\mathbb{S}_{\nu,k}(t)Q_{\nu,k}G_k^{\rm in}\|_2^2=0.
\]
Multiplying by $e^{2c\delta^{1/3}t}$ and integrating, we obtain
\begin{align*}
 &\nu\|e^{c\delta^{1/3}t}r_k\mathbb{S}_{\nu,k}(t)
                  Q_{\nu,k}G_k^{\rm in}\|_{L_t^2L_\xi^2}^2\\
 &\quad\le \tfrac12\|Q_{\nu,k}G_k^{\rm in}\|_2^2
   +c\delta^{1/3}
      \|e^{c\delta^{1/3}t}\mathbb{S}_{\nu,k}(t)
                  Q_{\nu,k}G_k^{\rm in}\|_{L_t^2L_\xi^2}^2
 \le C\|G_k^{\rm in}\|_2^2.
\end{align*}
The calculation is first justified for data in the generator domain and then extended to $L^2$ data by density. Cauchy--Schwarz in time now gives
\begin{align*}
 \|r_k\mathbb{S}_{\nu,k}(t)Q_{\nu,k}G_k^{\rm in}\|_{L_t^1L_\xi^2}
 &\le \|e^{-c\delta^{1/3}t}\|_{L_t^2}
       \|e^{c\delta^{1/3}t}r_k\mathbb{S}_{\nu,k}(t)
                      Q_{\nu,k}G_k^{\rm in}\|_{L_t^2L_\xi^2}\\
 &\le C\delta^{-1/6}\nu^{-1/2}\|G_k^{\rm in}\|_2
  =C\nu^{-2/3}|k|^{-1/3}\|G_k^{\rm in}\|_2,
\end{align*}
which proves the asserted estimate.

It remains to verify \eqref{eq:linfty-main}. For $\delta<\delta_0$, the physical slow-profile bound of Lemma~\ref{spectral:physical} gives, after time integration,
\[
\|\e^{c\delta^{2/3}t}(u_k^{\rm sl},h_k^{\rm sl})\|_{L_t^2L_y^\infty}
 \le C|k|^{1/2}\delta^{-1/3}\|G_k^{\rm in}\|_2
 =C\nu^{-1/3}|k|^{-1/6}\|G_k^{\rm in}\|_2.
\]
Here the slow and fast physical fields are recovered from $S_k(t)$ and $F_k(t)$ by \eqref{eq:biot}.
For the fast part, Corollary~\ref{resolvent:fast-semigroup} and the weighted energy estimate applied to its initial data yield
\[
\|\e^{c\delta^{2/3}t}(u_k^{\rm fa},h_k^{\rm fa})\|_{L_t^2L_y^2}
 \le C\delta^{-1/6}\|G_k^{\rm in}\|_2,
\qquad
\|\e^{c\delta^{2/3}t}\partial_y(u_k^{\rm fa},h_k^{\rm fa})\|_{L_t^2L_y^2}
 \le C\nu^{-1/2}\|G_k^{\rm in}\|_2.
\]
The one-dimensional inequality $\|f\|_\infty^2\le C\|f\|_2\|f'\|_2$ and Cauchy--Schwarz in time give the factor
$\delta^{-1/12}\nu^{-1/4}=\nu^{-1/3}|k|^{-1/6}$.
For $\delta\ge\delta_0$, the contraction and energy bounds instead give
$C\delta^{-1/4}\nu^{-1/4}$, which is at most a constant times the same factor because $\delta\ge\delta_0$.
Finally the $k=0$ part of the linearized vector system is exactly the heat equation in \eqref{eq:mean} with zero right-hand side.
\end{proof}

\section{Nonlinear estimates and the stability threshold}\label{sec:nonlinear}

Throughout this section $s>1/3$ and $0<\nu\leq\nu_0$.
The constants may depend on $s$, but not on $\nu$ or the time interval.
We estimate the quadratic forcing in the velocity and magnetic-field
equations.  The variables $G_k$ are used to record the linear estimates
and the slow spectral projection.

For $k\ne0$, the exact horizontal-mode equations are
\begin{equation}\label{eq:physical-mode-system}
\begin{cases}
\partial_tu_k=\nu(\partial_y^2-k^2)u_k
 +\mathbb P_k\bigl(\ii kyh_k+h_k^y(1,0)\bigr)+\mathcal N^u_k,\\
\partial_th_k=\nu(\partial_y^2-k^2)h_k
 +\ii kyu_k-u_k^y(1,0)+\mathcal N^h_k,
\end{cases}
\end{equation}
where $\mathbb P_k$ is the Leray projection in the $k$th mode and
\begin{align}
\mathcal N^u_k
 &=-\mathbb P_k\sum_{\ell\in\mathbb Z}
 \Bigl[
  \bigl(\ii(k-\ell)u_\ell^x+u_\ell^y\partial_y\bigr)u_{k-\ell}
 -\bigl(\ii(k-\ell)h_\ell^x+h_\ell^y\partial_y\bigr)h_{k-\ell}
 \Bigr],\label{eq:physical-Nu}\\
\mathcal N^h_k
 &=-\mathbb P_k\sum_{\ell\in\mathbb Z}
 \Bigl[
  \bigl(\ii(k-\ell)u_\ell^x+u_\ell^y\partial_y\bigr)h_{k-\ell}
 -\bigl(\ii(k-\ell)h_\ell^x+h_\ell^y\partial_y\bigr)u_{k-\ell}
 \Bigr].\label{eq:physical-Nh}
\end{align}
The derivative in each bracket acts on the field following that
bracket.  We reconstruct the nonzero-mode forcing fields by
\[
 \mathcal N^u_{\ne0}(t,x,y)
    =\sum_{k\ne0}e^{\ii kx}\mathcal N^u_k(t,y),\qquad
 \mathcal N^h_{\ne0}(t,x,y)
    =\sum_{k\ne0}e^{\ii kx}\mathcal N^h_k(t,y),
\]
and use the same convention for each interaction class below.
The full sum in \eqref{eq:physical-Nh} is already
divergence free: for solenoidal $u,h$,
\[
 \operatorname{div}(h\cdot\nabla u-u\cdot\nabla h)
 =\sum_{i,j}\bigl(\partial_i h^j\partial_j u^i
                   -\partial_i u^j\partial_j h^i\bigr)=0.
\]
Thus its projection leaves the induction equation unchanged.

For each of $\mathcal N^u_k,\mathcal N^h_k$, split the sum into
$\ell\notin\{0,k\}$, $\ell=0$, and $\ell=k$:
\begin{equation}\label{eq:physical-N-split}
 \mathcal N^{u,h}_k
 =\mathcal N^{u,h;\ne0,\ne0}_k
   +\mathcal N^{u,h;0,\ne0}_k
   +\mathcal N^{u,h;\ne0,0}_k.
\end{equation}
The first superscript in the pair records the frequency of the advecting field.
The interaction of two nonzero modes is
\begin{align}
 \mathcal N^{u;\ne0,\ne0}_k
 &=-\mathbb P_k\sum_{\ell\notin\{0,k\}}
 \Bigl[
 \bigl(\ii(k-\ell)u_\ell^x+u_\ell^y\partial_y\bigr)u_{k-\ell}
 -\bigl(\ii(k-\ell)h_\ell^x+h_\ell^y\partial_y\bigr)h_{k-\ell}
 \Bigr],\label{eq:physical-Nu-nn}\\
 \mathcal N^{h;\ne0,\ne0}_k
 &=-\mathbb P_k\sum_{\ell\notin\{0,k\}}
 \Bigl[
 \bigl(\ii(k-\ell)u_\ell^x+u_\ell^y\partial_y\bigr)h_{k-\ell}
 -\bigl(\ii(k-\ell)h_\ell^x+h_\ell^y\partial_y\bigr)u_{k-\ell}
 \Bigr].\label{eq:physical-Nh-nn}
\end{align}
Since $u_0^y=h_0^y=0$, the two mixed interactions are
\begin{align}
 \mathcal N^{u;0,\ne0}_k
   &=\mathbb P_k\bigl[-\ii k u_0^x u_k+\ii k h_0^x h_k\bigr],&
 \mathcal N^{h;0,\ne0}_k
   &=\mathbb P_k\bigl[-\ii k u_0^x h_k+\ii k h_0^x u_k\bigr],
                                                    \label{eq:physical-N-0n}\\
 \mathcal N^{u;\ne0,0}_k
   &=\mathbb P_k\bigl[(-u_k^y\partial_yu_0^x
                         +h_k^y\partial_yh_0^x)(1,0)\bigr],&
 \mathcal N^{h;\ne0,0}_k
   &=\mathbb P_k\bigl[(-u_k^y\partial_yh_0^x
                         +h_k^y\partial_yu_0^x)(1,0)\bigr].
                                                    \label{eq:physical-N-n0}
\end{align}
The individual magnetic pieces need not be solenoidal; projecting
each piece is legitimate because their sum is solenoidal.
The interaction of two zero modes vanishes.

\subsection{Estimates used for Proposition~\ref{main:unsplit}}
The zero-mode fields are $(u_0^x,h_0^x)$, with $u_0^y=h_0^y=0$.
We use time norms taken before the horizontal square sum:
\[
 \|f\|_{\widetilde L_t^p\mathcal H^s}
 =\left(\sum_{k\ne0}|k|^{2s}
       \|f_k\|_{L^p(0,T;L_\xi^2)}^2\right)^{1/2}.
\]
The same convention applies to physical vector fields. Set
$W=e^{\gamma\nu^{2/3}t}$ with $\gamma>0$ small. We use the following stability norms.

Write $M=(u_0^x,h_0^x)$ for the physical zero mode. For $0<T\le\infty$, define $\|G\|_{X_1}$ by
\begin{align*}
&\|WG\|_{\widetilde L_t^\infty\mathcal H^s}
+\nu^{1/3}\||k|^{2/3}WG\|_{\widetilde L_t^2\mathcal H^s}
+\sqrt\nu\|r_kWG\|_{\widetilde L_t^2\mathcal H^s}\\
&\quad+\sqrt\nu\||k|WG\|_{\widetilde L_t^{4/3}\mathcal H^s}
+\nu^{1/6}\||k|^{1/3}WQ_{\nu,k}G_k\|_{\widetilde L_t^2\mathcal H^s}
+\nu^{1/6}\||k|^{1/3}Wa_k\|_{\widetilde L_t^2\mathcal H^s}.
\end{align*}
The zero-mode energy norm is
\[
 \|M\|_{Z_1}=\|(u_0^x,h_0^x)\|_{L_t^\infty L_y^2}
       +\sqrt\nu\|\partial_y(u_0^x,h_0^x)\|_{L_t^2L_y^2}.
\]
All time intervals in this section are $(0,T)$.

\begin{lemma}\label{lem:forced-nonlinear}
For the norm $\|G\|_{X_1}$ defined above, the physical Duhamel equation
satisfies
\begin{equation}\label{eq:forced-X}
 \|G\|_{X_1}\le C_s\left(\|G^{\rm in}\|_{\mathcal H^s}
 +\|W(\mathcal N^u_{\ne0},\mathcal N^h_{\ne0})
                  \|_{\widetilde L_t^1\dot H_x^sL_y^2}\right).
\end{equation}
Moreover,
\begin{equation}\label{eq:physical-mode-Linfty}
 \left(\sum_{k\ne0}|k|^{2s+1/3}
 \|W(u_k,h_k)\|_{L_t^2L_y^\infty}^2\right)^{1/2}
 \le C_s\nu^{-1/3}\|G\|_{X_1}.
\end{equation}
\end{lemma}
\begin{proof}
Let $\mathscr S_{\nu,k}$ be the physical semigroup obtained from
$\mathbb{S}_{\nu,k}$ by \eqref{eq:biot}. Then
\begin{equation}\label{eq:physical-Duhamel}
 \binom{u_k}{h_k}(t)=\mathscr S_{\nu,k}(t)\binom{u_k^{\rm in}}{h_k^{\rm in}}
 +\int_0^t\mathscr S_{\nu,k}(t-r)
                   \binom{\mathcal N_k^u}{\mathcal N_k^h}(r)\,dr.
\end{equation}
Put $\delta=\nu k^2$. Theorem~\ref{main:linear} gives
\begin{align*}
 \|W\mathbb{S}_{\nu,k}(\cdot)f\|_{L_t^\infty L_\xi^2}
 +\delta^{1/3}\|W\mathbb{S}_{\nu,k}(\cdot)f\|_{L_t^2L_\xi^2}
 +\sqrt\nu\|r_kW\mathbb{S}_{\nu,k}(\cdot)f\|_{L_t^2L_\xi^2}
 &\le C\|f\|_2,\\
 \delta^{1/6}\|W\mathbb{S}_{\nu,k}(\cdot)Q_{\nu,k}f\|_{L_t^2L_\xi^2}
 &\le C\|f\|_2,\\
 \sqrt\nu|k|\|W\mathbb{S}_{\nu,k}(\cdot)f\|_{L_t^{4/3}L_\xi^2}
 &\le C\sqrt\nu|k|\delta^{-1/2}\|f\|_2\\
 &=C\|f\|_2.
\end{align*}
On the slow subspace,
\begin{equation}\label{eq:slow-component-dissipation}
\begin{aligned}
 \|(P_{\nu,k}G_k)_1\|_2&\le C\delta^{1/6}\|P_{\nu,k}G_k\|_2,\\
 \|r_kP_{\nu,k}G_k\|_2&\le C\nu^{-1/6}|k|^{2/3}
                                      \|P_{\nu,k}G_k\|_2.
\end{aligned}
\end{equation}
Hence, writing $(\,\cdot\,)_1$ for the velocity component,
\begin{align*}
 \delta^{1/6}\|(W\mathbb{S}_{\nu,k}(\cdot)f)_1\|_{L_t^2L_\xi^2}
 &\le C\delta^{1/3}
       \|W\mathbb{S}_{\nu,k}(\cdot)P_{\nu,k}f\|_{L_t^2L_\xi^2}\\
 &\quad+C\delta^{1/6}
       \|W\mathbb{S}_{\nu,k}(\cdot)Q_{\nu,k}f\|_{L_t^2L_\xi^2}
 \le C\|f\|_2.
\end{align*}
For $\delta\ge\delta_0$, $P_{\nu,k}=0$, and the same bounds hold.
Minkowski in \eqref{eq:physical-Duhamel} therefore yields
\begin{align*}
 \|G\|_{X_1}
 &\le C_s\left(\sum_{k\ne0}|k|^{2s}
 \left[\|G_k^{\rm in}\|_2+
       \|W(\mathcal N_k^u,\mathcal N_k^h)\|_{L_t^1L_y^2}\right]^2
                                                    \right)^{1/2}\\
 &\le C_s\left(\|G^{\rm in}\|_{\mathcal H^s}
       +\|W(\mathcal N^u_{\ne0},\mathcal N^h_{\ne0})
                  \|_{\widetilde L_t^1\dot H_x^sL_y^2}\right).
\end{align*}

For the slow physical fields, Lemma~\ref{spectral:physical} gives
\begin{align*}
 &\left(\sum_{k\ne0}|k|^{2s+1/3}
       \|W(u_k,h_k)^{\rm sl}\|_{L_t^2L_y^\infty}^2\right)^{1/2}\\
 &\qquad\le C\left(\sum_{k\ne0}|k|^{2s+4/3}
       \|WP_{\nu,k}G_k\|_{L_t^2L_\xi^2}^2\right)^{1/2}
 \le C_s\nu^{-1/3}\|G\|_{X_1}.
\end{align*}
For the fast fields, interpolation gives
\[
 \|W(u_k,h_k)^{\rm fa}\|_{L_t^2L_y^\infty}^2
 \le C\|WQ_{\nu,k}G_k\|_{L_t^2L_\xi^2}
       \|r_kWQ_{\nu,k}G_k\|_{L_t^2L_\xi^2}.
\]
Consequently,
\begin{align*}
 &\left(\sum_{k\ne0}|k|^{2s+1/3}
       \|W(u_k,h_k)^{\rm fa}\|_{L_t^2L_y^\infty}^2\right)^{1/2}\\
 &\quad\le C
 \left(\sum_{k\ne0}|k|^{2s+2/3}
       \|WQ_{\nu,k}G_k\|_{L_t^2L_\xi^2}^2\right)^{1/4}
 \left(\sum_{k\ne0}|k|^{2s}
       \|r_kWQ_{\nu,k}G_k\|_{L_t^2L_\xi^2}^2\right)^{1/4}\\
 &\quad\le C_s(\nu^{-1/6}\|G\|_{X_1})^{1/2}
                  (\nu^{-1/2}\|G\|_{X_1})^{1/2}
 =C_s\nu^{-1/3}\|G\|_{X_1}.
\end{align*}
Adding the two estimates proves \eqref{eq:physical-mode-Linfty}.
\end{proof}

\begin{lemma}\label{lem:horizontal-product}
If $s>1/3$, and $c,d$ are nonnegative sequences on $\mathbb Z$, then
\begin{equation}\label{eq:horizontal-product}
 \|c*d\|_{\ell^2_s}
      \leq C_s\|c\|_{\ell^2_{s+1/6}}\|d\|_{\ell^2_s},
 \qquad
 \|c\|_{\ell^2_s}^2=\sum_k\langle k\rangle^{2s}|c_k|^2.
\end{equation}
\end{lemma}

\begin{proof}
It suffices to prove
\begin{equation}\label{eq:horizontal-Schur}
 \sup_k\sum_\ell
  \frac{\langle k\rangle^{2s}}
       {\langle\ell\rangle^{2s+1/3}
        \langle k-\ell\rangle^{2s}}<\infty.
\end{equation}
For $|\ell|\leq |k|/2$, the sum is bounded by
$C_s\sum_\ell\langle\ell\rangle^{-2s-1/3}<\infty$.
For $|k-\ell|\leq |k|/2$, it is bounded by
\[
 C_s\langle k\rangle^{-1/3}
   \sum_{|m|\leq |k|/2}\langle m\rangle^{-2s},
\]
which is uniformly bounded for $s>1/3$ (with the usual logarithmic
bound when $s=1/2$).  On the remaining set the terms with
$|\ell|\leq2|k|$ have total at most
$C_s\langle k\rangle^{2/3-2s}$, and those with $|\ell|>2|k|$
have the same bound by summation of
$C_s\langle k\rangle^{2s}\langle\ell\rangle^{-4s-1/3}$.
The finitely many small $k$ cause no difficulty.
This proves \eqref{eq:horizontal-Schur}.  Cauchy--Schwarz in $\ell$
then bounds the square of the $k$th weighted convolution by
\[
 C_s\sum_\ell
  \bigl(\langle\ell\rangle^{s+1/6}c_\ell\bigr)^2
  \bigl(\langle k-\ell\rangle^s d_{k-\ell}\bigr)^2.
\]
Summing in $k$ proves \eqref{eq:horizontal-product}.
\end{proof}
\begin{lemma}\label{prop:nonzero-nonlinear}
For $s>1/3$,
\begin{equation}\label{eq:physical-nn-bound}
 \|W(\mathcal N^{u;\ne0,\ne0},\mathcal N^{h;\ne0,\ne0})
       \|_{\widetilde L_t^1\dot H_x^sL_y^2}
 \le C_s\nu^{-5/6}\|G\|_{X_1}^2.
\end{equation}
\end{lemma}
\begin{proof}
The Fourier symbol of $\mathbb P_k$ satisfies
\[
 \widehat{\mathbb P_k}(\xi)
 =I-\frac{1}{k^2+\xi^2}
       \binom{k}{\xi}(k,\xi),
 \qquad \widehat{\mathbb P_k}^{\,*}
       =\widehat{\mathbb P_k}^{\,2}=\widehat{\mathbb P_k}.
\]
Thus
\begin{equation}\label{eq:Leray-orthogonal}
 \|\mathbb P_k f_k\|_2^2+\|(I-\mathbb P_k)f_k\|_2^2=\|f_k\|_2^2.
\end{equation}
Set, for $k\ne0$,
\[
 c_k(t)=\|W(u_k,h_k)(t)\|_{L_y^\infty},\qquad
 d_k(t)=\|W(\ii k,\partial_y)(u_k,h_k)(t)\|_{L_y^2},
 \qquad c_0=d_0=0.
\]
Equations \eqref{eq:physical-Nu-nn}--\eqref{eq:physical-Nh-nn}
and $W\ge1$ imply
\[
 \|W(\mathcal N_k^{u;\ne0,\ne0},
           \mathcal N_k^{h;\ne0,\ne0})(t)\|_{L_y^2}
 \le C\sum_{\ell\notin\{0,k\}}c_\ell(t)d_{k-\ell}(t).
\]
By Minkowski, Lemma~\ref{lem:horizontal-product}, and time
Cauchy--Schwarz,
\begin{align*}
 &\|W(\mathcal N^{u;\ne0,\ne0},\mathcal N^{h;\ne0,\ne0})
               \|_{\widetilde L_t^1\dot H_x^sL_y^2}\\
 %&\quad\le C\int_0^T\|c(t)*d(t)\|_{\ell_s^2}\,dt\\
 %&\quad\le C_s
    %   \left(\int_0^T\|c(t)\|_{\ell_{s+1/6}^2}^2\,dt\right)^{1/2}
      % \left(\int_0^T\|d(t)\|_{\ell_s^2}^2\,dt\right)^{1/2}\\
 &\quad\le C_s
 \left(\sum_{\ell\ne0}|\ell|^{2s+1/3}
       \|W(u_\ell,h_\ell)\|_{L_t^2L_y^\infty}^2\right)^{1/2}
 \left(\sum_{m\ne0}|m|^{2s}
       \|r_mWG_m\|_{L_t^2L_\xi^2}^2\right)^{1/2}\\
 &\quad\le C_s(\nu^{-1/3}\|G\|_{X_1})(\nu^{-1/2}\|G\|_{X_1})
 =C_s\nu^{-5/6}\|G\|_{X_1}^2.
\end{align*}
\end{proof}

\begin{lemma}\label{prop:zero-nonlinear}
For $s>1/3$, the mean flux satisfies
\begin{equation}\label{eq:mean-flux-L2}
 \|\mathcal R_0\|_{L_t^2L_y^2}\le C_s\nu^{-1/6}\|G\|_{X_1}^2.
\end{equation}
Consequently
\begin{equation}\label{eq:zero-energy-bound}
 \|(u_0^x,h_0^x)\|_{L_t^\infty L_y^2}
 +\sqrt\nu\|\partial_y(u_0^x,h_0^x)\|_{L_t^2L_y^2}
 \le C\|(u_0^{x,\rm in},h_0^{x,\rm in})\|_2
             +C_s\nu^{-2/3}\|G\|_{X_1}^2.
\end{equation}
\end{lemma}
\begin{proof}
The zero-mode equation is
\begin{equation}\label{eq:mean-heat-flux}
 \partial_t\binom{u_0^x}{h_0^x}
 -\nu\partial_y^2\binom{u_0^x}{h_0^x}
 =-\partial_y\mathcal R_0,\qquad
 \mathcal R_0=\binom{(u^yu^x-h^yh^x)_0}{(u^yh^x-h^yu^x)_0}.
\end{equation}
For the velocity flux,
\begin{equation}\label{eq:mean-u-flux}
 \widehat{\mathcal R_0^u}(\xi)
 =\sum_{k\ne0}\int
 \frac{k(\xi-2\eta)}{2r_k(\eta)r_k(\xi-\eta)}
 [a_k(\eta)a_{-k}(\xi-\eta)-b_k(\eta)b_{-k}(\xi-\eta)]
 \frac{d\eta}{2\pi}.
\end{equation}
Write $a_k^{\rm sl}=(P_{\nu,k}G_k)_1$ and
$b_k^{\rm sl}=(P_{\nu,k}G_k)_2$. The slow-profile parity gives,
for $f=a^{\rm sl},b^{\rm sl}$,
\[
 f_k(\eta)f_{-k}(\xi-\eta)
 =f_k(\xi-\eta)f_{-k}(\eta).
\]
Consequently,
\[
 \int_{\mathbb R}
 \frac{k(\xi-2\eta)f_k(\eta)f_{-k}(\xi-\eta)}
      {2r_k(\eta)r_k(\xi-\eta)}\,d\eta=0,
 \qquad \mathcal R_0^{u;{\rm s},{\rm s}}=0.
\]
By \eqref{eq:biot} and Cauchy--Schwarz,
\begin{align*}
 \|u_k^y\|_{L_y^\infty}
 &\le C\left(\int_{\mathbb R}\frac{k^2}{k^2+\xi^2}\,d\xi\right)^{1/2}
              \|a_k\|_2
 \le C|k|^{1/2}\|a_k\|_2,\\
 \|h_k^y\|_{L_y^\infty}
 &\le C|k|^{1/2}\|b_k\|_2,\qquad
 \|(u_k,h_k)\|_{L_y^2}\le C\|G_k\|_2 .
\end{align*}
The same estimates apply to $P_{\nu,k}G_k$ and $Q_{\nu,k}G_k$.
Since every magnetic-flux product contains a velocity factor,
\begin{align*}
 \|\mathcal R_0^u(t)\|_{L_y^2}
 &\le C\sum_{k\ne0}|k|^{1/2}
       \|Q_{\nu,k}G_k(t)\|_2\|G_{-k}(t)\|_2,\\
 \|\mathcal R_0^h(t)\|_{L_y^2}
 &\le C\sum_{k\ne0}|k|^{1/2}
       \|a_k(t)\|_2\|G_{-k}(t)\|_2.
\end{align*}
Thus $W\ge1$ and $|k|^{1/6-2s}\le1$ imply
\begin{align*}
 \|\mathcal R_0\|_{L_t^2L_y^2}
 &\le C\sum_{k\ne0}|k|^{1/2}
 \bigl(\|Q_{\nu,k}G_k\|_{L_t^2L_\xi^2}
              +\|a_k\|_{L_t^2L_\xi^2}\bigr)
       \|G_{-k}\|_{L_t^\infty L_\xi^2}\\
 &\le C
 \left[\sum_{k\ne0}|k|^{2s+2/3}
 \bigl(\|WQ_{\nu,k}G_k\|_{L_t^2L_\xi^2}
              +\|Wa_k\|_{L_t^2L_\xi^2}\bigr)^2\right]^{1/2}
 \left[\sum_{k\ne0}|k|^{2s}
       \|WG_k\|_{L_t^\infty L_\xi^2}^2\right]^{1/2}\\
 &\le C_s\nu^{-1/6}\|G\|_{X_1}^2.
\end{align*}
Finally, pairing \eqref{eq:mean-heat-flux} with
$(u_0^x,h_0^x)$ and integrating by parts gives
\begin{align*}
 \frac12\frac{d}{dt}\|(u_0^x,h_0^x)\|_2^2
 +\nu\|\partial_y(u_0^x,h_0^x)\|_2^2
 &\le \|\mathcal R_0\|_2\|\partial_y(u_0^x,h_0^x)\|_2\\
 &\le \frac{\nu}{2}\|\partial_y(u_0^x,h_0^x)\|_2^2
       +\frac{1}{2\nu}\|\mathcal R_0\|_2^2.
\end{align*}
Integrating on $(0,T)$ yields
\begin{align*}
 &\|(u_0^x,h_0^x)\|_{L_t^\infty L_y^2}
 +\sqrt\nu\|\partial_y(u_0^x,h_0^x)\|_{L_t^2L_y^2}\\
 &\qquad\le C\|(u_0^{x,\rm in},h_0^{x,\rm in})\|_2
       +C\nu^{-1/2}\|\mathcal R_0\|_{L_t^2L_y^2}\\
 &\qquad\le C\|(u_0^{x,\rm in},h_0^{x,\rm in})\|_2
       +C_s\nu^{-2/3}\|G\|_{X_1}^2.
\end{align*}
\end{proof}
\begin{lemma}\label{lem:zero-nonzero-forcing}
For $s>1/3$ and $0<T\le\infty$, the terms in
\eqref{eq:physical-N-0n}--\eqref{eq:physical-N-n0} satisfy
\begin{align}
 \|W(\mathcal N^{u;0,\ne0},\mathcal N^{h;0,\ne0})
          \|_{\widetilde L_t^1\dot H_x^sL_y^2}
 &\le C_s\nu^{-3/4}\|G\|_{X_1}\|M\|_{Z_1},
 \label{eq:zero-advects-nonzero}\\
 \|W(\mathcal N^{u;\ne0,0},\mathcal N^{h;\ne0,0})
          \|_{\widetilde L_t^1\dot H_x^sL_y^2}
 &\le C_s\nu^{-5/6}\|G\|_{X_1}\|M\|_{Z_1}.
 \label{eq:nonzero-advects-zero}
\end{align}
\end{lemma}
\begin{proof}
By Gagliardo--Nirenberg,
\begin{align*}
 \|(u_0^x,h_0^x)\|_{L_t^4L_y^\infty}^4
 &\le C\|(u_0^x,h_0^x)\|_{L_t^\infty L_y^2}^{\,2}
          \|\partial_y(u_0^x,h_0^x)\|_{L_t^2L_y^2}^{\,2}\\
 &\le C\nu^{-1}\|M\|_{Z_1}^4.
\end{align*}
Hence \eqref{eq:physical-N-0n} and the Leray contraction give
\begin{align*}
 &\|W(\mathcal N^{u;0,\ne0},\mathcal N^{h;0,\ne0})
          \|_{\widetilde L_t^1\dot H_x^sL_y^2}\\
 &\quad\le C\|(u_0^x,h_0^x)\|_{L_t^4L_y^\infty}
 \left(\sum_{k\ne0}|k|^{2s+2}
              \|W(u_k,h_k)\|_{L_t^{4/3}L_y^2}^2\right)^{1/2}\\
 &\quad\le C_s(\nu^{-1/4}\|M\|_{Z_1})(\nu^{-1/2}\|G\|_{X_1})
 =C_s\nu^{-3/4}\|G\|_{X_1}\|M\|_{Z_1}.
\end{align*}
Similarly, \eqref{eq:physical-N-n0} implies
\begin{align*}
 &\|W(\mathcal N^{u;\ne0,0},\mathcal N^{h;\ne0,0})
          \|_{\widetilde L_t^1\dot H_x^sL_y^2}\\
 &\quad\le C\|\partial_y(u_0^x,h_0^x)\|_{L_t^2L_y^2}
 \left(\sum_{k\ne0}|k|^{2s}
       \|W(u_k^y,h_k^y)\|_{L_t^2L_y^\infty}^2\right)^{1/2}\\
 &\quad\le C_s(\nu^{-1/2}\|M\|_{Z_1})(\nu^{-1/3}\|G\|_{X_1})
 =C_s\nu^{-5/6}\|G\|_{X_1}\|M\|_{Z_1},
\end{align*}
where \eqref{eq:physical-mode-Linfty} and $|k|\ge1$ were used.
\end{proof}

\begin{proof}[Proof of Proposition~\ref{main:unsplit}]
The modewise linear estimates bound $\|G\|_{X_1}$ by the initial norm
and its physical forcing in $\widetilde L_t^1\allowbreak\dot H_x^sL_y^2$.
The added horizontal $L_t^{4/3}$ term follows from
$|k|(\nu k^2)^{-(2/3)(3/4)}\allowbreak=\nu^{-1/2}$ in the slow band;
in the remaining modes ordinary heat decay is stronger.
The nonzero--nonzero estimate \eqref{eq:physical-nn-bound} remains
valid, because its two time factors have exponent $2$, for which
the time and horizontal square norms commute. Its
$L_t^1\dot H_x^sL_y^2$ bound also bounds the modewise source norm.
Thus its loss is $\nu^{-5/6}$ for every $s>1/3$.

By Lemma~\ref{lem:zero-nonzero-forcing}, the sum of the two
zero--nonzero forcing norms is bounded by
\[
 C_s(\nu^{-3/4}+\nu^{-5/6})\|G\|_{X_1}\|M\|_{Z_1}
 \le 2C_s\nu^{-5/6}\|G\|_{X_1}\|M\|_{Z_1}.
\]

Finally, the mean-flux estimate \eqref{eq:mean-flux-L2} uses only
the energy supremum and the improved $L_t^2$ bounds of the velocity
and the fast component. These are all included in $\|G\|_{X_1}$.
The slow--slow velocity-flux cancellation is unchanged. The heat
energy estimate on the full vertical frequency line therefore gives
\[
 \|M\|_{Z_1}\le C\|(u_0^{x,\rm in},h_0^{x,\rm in})\|_2
                +C_s\nu^{-2/3}\|G\|_{X_1}^2.
\]
Combining the estimates yields
\begin{equation}\label{eq:closed-bootstrap}
 \|G\|_{X_1}+\|M\|_{Z_1}
 \le C_s\epsilon_{\rm in}
       +C_s\nu^{-5/6}\bigl(\|G\|_{X_1}+\|M\|_{Z_1}\bigr)^2.
\end{equation}
For $\epsilon_{\rm in}\le c_s\nu^{5/6}$ this improves the small
bootstrap bound uniformly in $T$. Polarization gives a contraction
of the physical Duhamel map and the mean heat equation on that
small ball, proving existence and uniqueness there. Strong
continuity follows from the linear evolutions and the integrable
forcing bounds. The time supremum with weight $W$ proves
\eqref{eq:nl-decay}; the zero-mode energy and Gagliardo--Nirenberg
estimate prove \eqref{eq:nl-mean}.
\end{proof}

\section{Proof of nonlinear stability with Sobolev regularity}
\label{sec:three-quarters}
We prove Theorem~\ref{main:nonlinear} at the data scale $\nu^{3/4}$.
The proof uses time norms taken separately in each horizontal mode,
and estimates the slow projected forcing and the Duhamel term on the fast subspace separately.
The norms in this section differ from those in Section~\ref{sec:nonlinear}.
They do not assert an improvement of the full unprojected forcing bound.
The nonlinear solution is estimated directly in the stability norm defined below.

Recall that $N_a,N_b$ are the nonlinearities defined in
\eqref{eq:Na}--\eqref{eq:Nb}. Equivalently, for $k\ne0$,
\begin{equation*}
 \binom{N_a(k,\xi)}{N_b(k,\xi)}
 =\frac1{r_k(\xi)}
 \binom{\ii k\widehat{\mathcal N_k^u}^{\,y}(\xi)
                 -\ii\xi\widehat{\mathcal N_k^u}^{\,x}(\xi)}
       {\ii k\widehat{\mathcal N_k^h}^{\,y}(\xi)
                 -\ii\xi\widehat{\mathcal N_k^h}^{\,x}(\xi)},
\end{equation*}
where $\mathcal N_k^u,\mathcal N_k^h$ are given by
\eqref{eq:physical-Nu}--\eqref{eq:physical-Nh}.
By \eqref{eq:ab} and \eqref{eq:mean-heat-flux}, the solution satisfies
\begin{align}
 G_k(t)
 &=\underbrace{\mathbb{S}_{\nu,k}(t)G_k^{\rm in}}_{\text{linear term}}
 +\underbrace{\int_0^t\mathbb{S}_{\nu,k}(t-r)
            \binom{N_a(k,\cdot)}{N_b(k,\cdot)}(r)\,dr}
                  _{\text{nonlinear term}},\quad k\ne0,
 \label{eq:ch6-integral-nonzero}\\
 \binom{u_0^x}{h_0^x}(t)
 &=\underbrace{e^{\nu t\partial_y^2}
                  \binom{u_0^{x,\rm in}}{h_0^{x,\rm in}}}
                    _{\text{linear term}}
 -\underbrace{\int_0^te^{\nu(t-r)\partial_y^2}
                         \partial_y\mathcal R_0(r)\,dr}
                    _{\text{nonlinear term}}.
 \label{eq:ch6-integral-zero}
\end{align}
The projections commute with $\mathbb{S}_{\nu,k}(t)$, giving
the two identities below. The slow identity is on
$0<\nu k^2<\delta_0$, with $S_k=0$ for $\nu k^2\ge\delta_0$.
\begin{align}
 S_k(t)
 &=e^{-\lambda_{\nu,k}t}S_k(0)
 +\int_0^te^{-\lambda_{\nu,k}(t-r)}P_{\nu,k}
                         \binom{N_a}{N_b}_k(r)\,dr,
 \label{eq:ch6-integral-slow}\\
 F_k(t)
 &=\mathbb{S}_{\nu,k}(t)F_k(0)
 +\int_0^t\mathbb{S}_{\nu,k}(t-r)Q_{\nu,k}
                         \binom{N_a}{N_b}_k(r)\,dr.
 \label{eq:ch6-integral-fast}
\end{align}
We estimate the linear terms by Theorem~\ref{main:linear}, then
the time convolutions, and finally their nonlinear sources.
\subsection{The stability norm}

Write $M=(u_0^x,h_0^x)$ and $W=e^{\gamma\nu^{2/3}t}$.
The physical slow and fast fields are recovered from $S_k,F_k$ by
\eqref{eq:biot}. The slow band is
$|k|\le K_\nu=C\nu^{-1/2}$.
All time norms are taken before the horizontal square sum:
\[
 \|f\|_{\widetilde L_t^p\mathcal H^s}
 =\left(\sum_{k\ne0}|k|^{2s}\|f_k\|_{L_t^pL_\xi^2}^2\right)^{1/2}.
\]
All norms below are taken on $(0,T)$. To distinguish these norms
from $X_1,Z_1$ in Section~\ref{sec:nonlinear}, we set
\begin{align*}
 \|G\|_{X_2}={}&
 \|WS\|_{\widetilde L_t^\infty\mathcal H^s}
 +\nu^{2/3}\||k|^{4/3}WS\|_{\widetilde L_t^1\mathcal H^s}\\
 &+\|WF\|_{\widetilde L_t^\infty\mathcal H^s}
 +\nu^{1/6}\||k|^{1/3}WF\|_{\widetilde L_t^2\mathcal H^s}\\
 &+\sqrt\nu\|r_kWF_k\|_{\widetilde L_t^2\mathcal H^s}
 +\sqrt\nu\||k|WF\|_{\widetilde L_t^{4/3}\mathcal H^s},\\
 \|M\|_{Z_2}={}&\|M\|_{L_t^\infty L_y^2}
                   +\sqrt\nu\|\partial_yM\|_{L_t^2L_y^2}.
\end{align*}
For a nonzero-mode response $f$, evaluate $\|f\|_{X_2}$ by using
$P_\nu f$ and $Q_\nu f$ in the respective slow and fast terms.

\subsection{Linear estimates}
We first estimate the linear terms in
\eqref{eq:ch6-integral-slow} and \eqref{eq:ch6-integral-fast}.
\begin{lemma}\label{lem:ch6-linear}
Let $s>7/6$ and $0<T\le\infty$. All time norms below are on $(0,T)$.
For $k\ne0$ and $G_k^{\rm in}\in L_\xi^2$, the homogeneous
linear evolution satisfies
\begin{align}
 &\|W\mathbb{S}_{\nu,k}(t)P_{\nu,k}G_k^{\rm in}\|_{L_t^\infty L_\xi^2}
 +(\nu k^2)^{2/3}
 \|W\mathbb{S}_{\nu,k}(t)P_{\nu,k}G_k^{\rm in}\|_{L_t^1L_\xi^2}
 \lesssim\|P_{\nu,k}G_k^{\rm in}\|_2,
 \label{upgrade:slow-times}\\
 &\|W\mathbb{S}_{\nu,k}(t)Q_{\nu,k}G_k^{\rm in}\|_{L_t^\infty L_\xi^2}
 +(\nu k^2)^{1/6}
 \|W\mathbb{S}_{\nu,k}(t)Q_{\nu,k}G_k^{\rm in}\|_{L_t^2L_\xi^2}
 \notag\\
 &\quad+\sqrt\nu
 \|r_kW\mathbb{S}_{\nu,k}(t)Q_{\nu,k}G_k^{\rm in}\|_{L_t^2L_\xi^2}
 +\sqrt\nu|k|
 \|W\mathbb{S}_{\nu,k}(t)Q_{\nu,k}G_k^{\rm in}\|_{L_t^{4/3}L_\xi^2}
 \lesssim\|Q_{\nu,k}G_k^{\rm in}\|_2.
 \label{eq:ch6-homogeneous-fast}
\end{align}
\begin{gather}
 \left\|W\mathcal F_\xi^{-1}
 \left[\frac{\ii\binom{\xi}{-k}}{r_k}
       \bigl(\mathbb{S}_{\nu,k}(t)P_{\nu,k}G_k^{\rm in}\bigr)^{\mathsf T}\right]
       \right\|_{L_t^\infty L_y^\infty}
 \lesssim |k|^{1/2}\|P_{\nu,k}G_k^{\rm in}\|_2,\notag\\
 \left\|W\mathcal F_\xi^{-1}
 \left[\frac{\ii\binom{\xi}{-k}}{r_k}
       \bigl(\mathbb{S}_{\nu,k}(t)P_{\nu,k}G_k^{\rm in}\bigr)^{\mathsf T}\right]
       \right\|_{L_t^{8/3}L_y^\infty}
 \lesssim\nu^{-1/4}\|P_{\nu,k}G_k^{\rm in}\|_2,\notag\\
 |k|\|W\mathbb{S}_{\nu,k}(t)P_{\nu,k}G_k^{\rm in}\|_{L_t^{4/3}L_\xi^2}
 +\|r_kW\mathbb{S}_{\nu,k}(t)P_{\nu,k}G_k^{\rm in}\|_{L_t^2L_\xi^2}
 \lesssim\nu^{-1/2}\|P_{\nu,k}G_k^{\rm in}\|_2,\notag\\
 \|r_kW\mathbb{S}_{\nu,k}(t)P_{\nu,k}G_k^{\rm in}\|_{L_t^\infty L_\xi^2}
 \lesssim\nu^{-1/6}|k|^{2/3}\|P_{\nu,k}G_k^{\rm in}\|_2,
 \label{upgrade:slow-bounds}\\
 \left\|W\mathcal F_\xi^{-1}
 \left[\frac{\ii\binom{\xi}{-k}}{r_k}
       \bigl(\mathbb{S}_{\nu,k}(t)Q_{\nu,k}G_k^{\rm in}\bigr)^{\mathsf T}\right]
       \right\|_{L_t^4L_y^\infty}
 \lesssim\nu^{-1/4}\|Q_{\nu,k}G_k^{\rm in}\|_2,\notag\\
 \left\|W\mathcal F_\xi^{-1}
 \left[\frac{-\ii k}{r_k}
       \bigl(\mathbb{S}_{\nu,k}(t)Q_{\nu,k}G_k^{\rm in}\bigr)^{\mathsf T}\right]
       \right\|_{L_t^2L_y^\infty}
 \lesssim\nu^{-1/4}\|Q_{\nu,k}G_k^{\rm in}\|_2,\notag\\
 \left\|W\mathcal F_\xi^{-1}
 \left[\frac{-\ii k}{r_k}
       \bigl(\mathbb{S}_{\nu,k}(t)Q_{\nu,k}G_k^{\rm in}\bigr)^{\mathsf T}\right]
       \right\|_{L_t^{8/3}L_y^\infty}
 \lesssim\nu^{-1/4}\|Q_{\nu,k}G_k^{\rm in}\|_2,\notag\\
 |k|^{1/2}\left\|W\mathcal F_\xi^{-1}
 \left[\frac{\ii\binom{\xi}{-k}}{r_k}
       \bigl(\mathbb{S}_{\nu,k}(t)Q_{\nu,k}G_k^{\rm in}\bigr)^{\mathsf T}\right]
       \right\|_{L_t^{8/5}L_y^\infty}
 \lesssim\nu^{-1/2}\|Q_{\nu,k}G_k^{\rm in}\|_2.
 \label{upgrade:fast-physical}
\end{gather}
All constants are independent of $\nu,k,T$.
\end{lemma}
\begin{proof}
By Theorem~\ref{main:linear},
\begin{align*}
 \|W\mathbb{S}_{\nu,k}(t)P_{\nu,k}G_k^{\rm in}\|_{L_t^pL_\xi^2}
 &\lesssim(\nu k^2)^{-2/(3p)}\|P_{\nu,k}G_k^{\rm in}\|_2,\\
 \|W\mathbb{S}_{\nu,k}(t)Q_{\nu,k}G_k^{\rm in}\|_{L_t^pL_\xi^2}
 &\lesssim(\nu k^2)^{-1/(3p)}\|Q_{\nu,k}G_k^{\rm in}\|_2,\qquad 1\le p\le\infty,\\
 \sqrt\nu\|r_kW\mathbb{S}_{\nu,k}(t)Q_{\nu,k}G_k^{\rm in}\|_{L_t^2L_\xi^2}
 &\lesssim\|Q_{\nu,k}G_k^{\rm in}\|_2.
\end{align*}
The fast semigroup estimate and the energy identity
\eqref{eq:energy} give, respectively,
\[
 \|\mathbb{S}_{\nu,k}(t)Q_{\nu,k}\|_{2\to2}
 \le C e^{-c(\nu k^2)^{1/3}t},
 \qquad
 \|\mathbb{S}_{\nu,k}(t)Q_{\nu,k}\|_{2\to2}
 \le C e^{-\nu k^2t}.
\]
Taking the geometric mean and choosing $\gamma>0$ sufficiently small,
\[
 \|W\mathbb{S}_{\nu,k}(t)Q_{\nu,k}\|_{2\to2}
 \le C e^{-c((\nu k^2)^{1/3}+\nu k^2)t}.
\]
Consequently,
\begin{align*}
 &\sqrt\nu|k|
 \|W\mathbb{S}_{\nu,k}(t)Q_{\nu,k}\|_{L_t^{4/3}(L^2\to L^2)}\\
 &\quad\lesssim
 (\nu k^2)^{1/2}\big((\nu k^2)^{1/3}+\nu k^2\big)^{-3/4}\\
 &\quad\lesssim
 \min\big\{(\nu k^2)^{1/4},(\nu k^2)^{-1/4}\big\}
 \le1.
\end{align*}
These prove \eqref{upgrade:slow-times} and
\eqref{eq:ch6-homogeneous-fast}. Apply the profile estimate
\eqref{eq:slow-component-dissipation} and the physical interpolation
inequalities of Lemma~\ref{lem:ch6-interpolation} to these homogeneous
evolutions, with the physical fields defined by
\eqref{eq:physical-sl-fa-definition}. 
This proves \eqref{upgrade:slow-bounds}--\eqref{upgrade:fast-physical}.
\end{proof}
\begin{lemma}\label{lem:ch6-convolution}
Let $s>7/6$ and $0<T\le\infty$. For the slow response,
\begin{equation}\label{eq:ch6-slow-convolution}
 \left\|\left\{\int_0^t\mathbb{S}_{\nu,k}(t-r)
                                  P_{\nu,k}f_k(r)\,dr\right\}_k\right\|_{X_2}
 \lesssim_s\|WP_\nu f\|_{\widetilde L_t^1\mathcal H^s}.
\end{equation}
For a forcing $f$, set
\[
 (\mathcal T_Qf)_k(t)=\int_0^t\mathbb{S}_{\nu,k}(t-r)Q_{\nu,k}f_k(r)\,dr.
\]
The response satisfies
\begin{align}
 \|\mathcal T_Qf\|_{X_2}&\lesssim\Norm{Wf}{\CL1},
                                                   \label{upgrade:L1-map}\\
 \|W\mathcal T_Qf\|_{\widetilde L_t^\infty\mathcal H^s}
 +\nu^{1/6}\||k|^{1/3}W\mathcal T_Qf\|_{\widetilde L_t^2\mathcal H^s}
 +\sqrt\nu\|r_kW(\mathcal T_Qf)_k\|_{\widetilde L_t^2\mathcal H^s}&\lesssim
       \nu^{-1/6}\Norm{|k|^{-1/3}Wf}{\CL2},
                                                   \label{upgrade:L2-map}\\
 \sqrt\nu\Norm{|k|W\mathcal T_Qf}{\CL{4/3}}
       &\lesssim\Norm{Wf}{\CL{8/7}}.
                                                   \label{upgrade:horizontal-map}
\end{align}

All constants are independent of $\nu,T$.
\end{lemma}
\begin{proof}
Theorem~\ref{main:linear} and $W(t)=W(t-r)W(r)$ give
\begin{align*}
 &\left\|W\int_0^te^{-\lambda_{\nu,k}(t-r)}
                         P_{\nu,k}f_k(r)\,dr\right\|_{L_t^\infty L_\xi^2}\\
 &\quad+(\nu k^2)^{2/3}
 \left\|W\int_0^te^{-\lambda_{\nu,k}(t-r)}
                         P_{\nu,k}f_k(r)\,dr\right\|_{L_t^1L_\xi^2}
 \lesssim \|WP_{\nu,k}f_k\|_{L_t^1L_\xi^2}.
\end{align*}
Taking the weighted square sum proves \eqref{eq:ch6-slow-convolution}.
The homogeneous fast bounds and Minkowski give
\[
 \|\mathcal T_Qf\|_{X_2}
 \lesssim_s
 \left(\sum_{k\ne0}|k|^{2s}
           \|Wf_k\|_{L_t^1L_\xi^2}^2\right)^{1/2}.
\]
The pointwise semigroup estimate
\[
 \|W(t)\mathbb{S}_{\nu,k}(t)Q_{\nu,k}\|_{2\to2}
 \le Ce^{-c(\nu k^2)^{1/3}t}
\]
and time convolution give directly
\begin{align*}
 \|W(\mathcal T_Q f)_k\|_{L_t^\infty L_\xi^2}
 &\lesssim
 \|e^{-c(\nu k^2)^{1/3}t}\|_{L_t^2}
 \|Wf_k\|_{L_t^2L_\xi^2}
 \lesssim(\nu k^2)^{-1/6}\|Wf_k\|_{L_t^2L_\xi^2},\\
 \|W(\mathcal T_Q f)_k\|_{L_t^2L_\xi^2}
 &\lesssim
 \|e^{-c(\nu k^2)^{1/3}t}\|_{L_t^1}
 \|Wf_k\|_{L_t^2L_\xi^2}
 \lesssim(\nu k^2)^{-1/3}\|Wf_k\|_{L_t^2L_\xi^2}.
\end{align*}
For the dissipative derivative, the weighted equation is
\[
 \partial_t\!\left(W(\mathcal T_Qf)_k\right)
 =L_{\nu,k}\!\left(W(\mathcal T_Qf)_k\right)
  +\gamma\nu^{2/3}W(\mathcal T_Qf)_k+WQ_{\nu,k}f_k,
 \qquad(\mathcal T_Qf)_k(0)=0,
\]
where $L_{\nu,k}$ is the generator of $\mathbb{S}_{\nu,k}$.
Its energy identity yields
\begin{align*}
 &\frac12\frac{d}{dt}\|W(\mathcal T_Qf)_k\|_2^2
       +\nu\|r_kW(\mathcal T_Qf)_k\|_2^2\\
 &\qquad=\gamma\nu^{2/3}\|W(\mathcal T_Qf)_k\|_2^2
       +\operatorname{Re}\langle WQ_{\nu,k}f_k,
                                  W(\mathcal T_Qf)_k\rangle .
\end{align*}
Integrating and using the preceding $L_t^2$ estimate gives
\begin{align*}
 \nu\|r_kW(\mathcal T_Qf)_k\|_{L_t^2L_\xi^2}^{\,2}
 &\le\gamma\nu^{2/3}
       \|W(\mathcal T_Qf)_k\|_{L_t^2L_\xi^2}^{\,2}\\
 &\quad+C\|Wf_k\|_{L_t^2L_\xi^2}
             \|W(\mathcal T_Qf)_k\|_{L_t^2L_\xi^2}\\
 &\lesssim
 \bigl[\gamma\nu^{2/3}(\nu k^2)^{-2/3}
                         +(\nu k^2)^{-1/3}\bigr]
                       \|Wf_k\|_{L_t^2L_\xi^2}^{\,2}\\
 &\lesssim(\nu k^2)^{-1/3}\|Wf_k\|_{L_t^2L_\xi^2}^{\,2},
\end{align*}
since $\nu^{2/3}(\nu k^2)^{-1/3}\le1$ for $|k|\ge1$ and $\nu\le1$.
Therefore
\[
 \sqrt\nu\|r_kW(\mathcal T_Qf)_k\|_{L_t^2L_\xi^2}
 \lesssim(\nu k^2)^{-1/6}\|Wf_k\|_{L_t^2L_\xi^2}.
\]
The preceding weighted semigroup bound also gives, for
$p\in\{1,8/7,4/3\}$,
\[
 \|\sqrt\nu|k|W\mathbb{S}_{\nu,k}(t)Q_{\nu,k}\|_{L_t^p(L^2\to L^2)}
 \lesssim
 (\nu k^2)^{1/2}\big((\nu k^2)^{1/3}+\nu k^2\big)^{-1/p}
 \lesssim1.
\]
In particular,
\begin{align*}
 &\|W(\mathcal T_Qf)_k\|_{L_t^\infty L_\xi^2}
 +(\nu k^2)^{1/6}\|W(\mathcal T_Qf)_k\|_{L_t^2L_\xi^2}
 +\sqrt\nu\|r_kW(\mathcal T_Qf)_k\|_{L_t^2L_\xi^2}\\
 &\qquad\lesssim
 (\nu k^2)^{-1/6}\|Wf_k\|_{L_t^2L_\xi^2}
 =\nu^{-1/6}|k|^{-1/3}\|Wf_k\|_{L_t^2L_\xi^2}.
\end{align*}
Finally Young's inequality, with $7/8+7/8=1+3/4$, yields
\begin{align*}
 \sqrt\nu|k|\|W(\mathcal T_Qf)_k\|_{L_t^{4/3}L_\xi^2}
 &\le
 \|\sqrt\nu|k|W\mathbb{S}_{\nu,k}(t)Q_{\nu,k}\|_{L_t^{8/7}(L^2\to L^2)}
 \|Wf_k\|_{L_t^{8/7}L_\xi^2}\\
 &\lesssim\|Wf_k\|_{L_t^{8/7}L_\xi^2}.
\end{align*}
The weighted square sums prove
\eqref{upgrade:L1-map}--\eqref{upgrade:horizontal-map}.
\end{proof}

For $k\ne0$, define the physical slow and fast fields by
\begin{align}
 \widehat u_k^{\rm sl}(\xi)
 &=\frac{\ii(\xi,-k)^{\mathsf T}}{r_k(\xi)}
                         (S_k(\xi))_1,
 &\widehat h_k^{\rm sl}(\xi)
 &=\frac{\ii(\xi,-k)^{\mathsf T}}{r_k(\xi)}
                         (S_k(\xi))_2,\notag\\
 \widehat u_k^{\rm fa}(\xi)
 &=\frac{\ii(\xi,-k)^{\mathsf T}}{r_k(\xi)}
                         (F_k(\xi))_1,
 &\widehat h_k^{\rm fa}(\xi)
 &=\frac{\ii(\xi,-k)^{\mathsf T}}{r_k(\xi)}
                         (F_k(\xi))_2,
 \label{eq:physical-sl-fa-definition}\\
 (u^{\rm sl},h^{\rm sl})(x,y)
 &=\sum_{k\ne0}e^{\ii kx}\mathcal F_\xi^{-1}
                (\widehat u_k^{\rm sl},\widehat h_k^{\rm sl})(y),
 \notag\\
 (u^{\rm fa},h^{\rm fa})(x,y)
 &=\sum_{k\ne0}e^{\ii kx}\mathcal F_\xi^{-1}
                (\widehat u_k^{\rm fa},\widehat h_k^{\rm fa})(y).
 \notag
\end{align}
Recall that the slow eigenfunction constructed in
Proposition~\ref{spectral:slow} and Lemma~\ref{spectral:profile} satisfies
\[
 \Phi_{\nu k^2}(\zeta)
 =\binom{\mathbf a_{\nu k^2}(\zeta)}{\mathbf b_{\nu k^2}(\zeta)},
 \qquad
 L_{\nu k^2}\Phi_{\nu k^2}
 =-\lambda_{\nu,k}\Phi_{\nu k^2},
 \qquad
 \Phi_{\nu k^2}(0)=\binom01,
\]
with $\mathbf a_{\nu k^2}$ odd, $\mathbf b_{\nu k^2}$ even, and
\[
 \Phi_{\nu k^2}^*
 =\binom{-\mathbf a_{\nu k^2}}{\mathbf b_{\nu k^2}},
 \qquad
 L_{\nu k^2}^*\Phi_{\nu k^2}^*
 =-\lambda_{\nu,k}\Phi_{\nu k^2}^*.
\]
For $0<\nu k^2<\delta_0$, set
\begin{align}
 \Psi_k(\xi)
 &:=\frac{|k|^{-1/2}\Phi_{\nu k^2}(\xi/k)}
                  {\|\Phi_{\nu k^2}\|_{L_\zeta^2}},
 &\Psi_k^*(\xi)
 &:=\frac{|k|^{-1/2}\Phi_{\nu k^2}^*(\xi/k)}
                  {\|\Phi_{\nu k^2}\|_{L_\zeta^2}},
 \notag\\
 c_k(t)
 &:=\frac{\langle G_k(t),\Psi_k^*\rangle_{L_\xi^2}}
                  {\langle\Psi_k,\Psi_k^*\rangle_{L_\xi^2}},
 &S_k(t,\xi)&=P_{\nu,k}G_k(t,\xi)=c_k(t)\Psi_k(\xi).
 \label{eq:normalized-slow-coefficient}
\end{align}
In particular,
\[
 \|\Psi_k\|_2=\|\Psi_k^*\|_2=1,\qquad
 |c_k(t)|=\|S_k(t)\|_2,\qquad
 \Psi_k^*=(-(\Psi_k)_1,(\Psi_k)_2)^{\mathsf T}.
\]
For $\nu k^2\ge\delta_0$, set $c_k=0$; the corresponding slow
component vanishes.

\begin{lemma}\label{lem:ch6-interpolation}
For the fields $S,F$ of the full nonlinear solution,
\begin{align*}
 &\nu^{1/4}\|W(u^{\rm sl},h^{\rm sl})\|_{\widetilde L_t^{8/3}\dot H_x^sL_y^\infty}
 +\sqrt\nu\||k|WS\|_{\widetilde L_t^{4/3}\mathcal H^s}
 +\sqrt\nu\|r_kWS_k\|_{\widetilde L_t^2\mathcal H^s}
 \lesssim_s \|G\|_{X_2},\\
 &\nu^{1/4}\|W(u^{\rm fa},h^{\rm fa})\|_{\widetilde L_t^4\dot H_x^sL_y^\infty}
 +\nu^{1/4}\|W(u^{y,\rm fa},h^{y,\rm fa})\|_{\widetilde L_t^2\dot H_x^sL_y^\infty}
 \lesssim_s \|G\|_{X_2},\\
 &\nu^{1/4}\|W(u^{y,\rm fa},h^{y,\rm fa})\|_{\widetilde L_t^{8/3}\dot H_x^sL_y^\infty}
 +\sqrt\nu\||k|^{1/2}W(u^{\rm fa},h^{\rm fa})\|_{\widetilde L_t^{8/5}\dot H_x^sL_y^\infty}
 \lesssim_s \|G\|_{X_2}.
\end{align*}
\end{lemma}
\begin{proof}
For $1\le p\le\infty$,
\[
 \|Wc_k\|_{L_t^p}
 \le\|Wc_k\|_\infty^{1-1/p}\|Wc_k\|_1^{1/p}.
\]
The slow profile estimates give
\[
 \|W(u_k^{\rm sl},h_k^{\rm sl})\|_{L_t^pL_y^\infty}
 \lesssim |k|^{1/2}\|Wc_k\|_{L_t^p},\qquad
 \|r_kS_k(t)\|_2\lesssim\nu^{-1/6}|k|^{2/3}|c_k(t)|.
\]
For the fast fields,
\begin{align*}
 \|W(u_k^{\rm fa},h_k^{\rm fa})\|_{L_t^4L_y^\infty}
 &\lesssim\|WF_k\|_{L_t^\infty L_\xi^2}^{1/2}
                   \|r_kWF_k\|_{L_t^2L_\xi^2}^{1/2},\\
 \|W(u_k^{y,\rm fa},h_k^{y,\rm fa})\|_{L_t^2L_y^\infty}
 &\lesssim |k|^{1/2}\|WF_k\|_{L_t^2L_\xi^2},\\
 \|W(u_k^{y,\rm fa},h_k^{y,\rm fa})\|_{L_t^{8/3}L_y^\infty}
 &\lesssim\|WF_k\|_{L_t^\infty L_\xi^2}^{1/2}
                   \||k|WF_k\|_{L_t^{4/3}L_\xi^2}^{1/2},\\
 \||k|^{1/2}W(u_k^{\rm fa},h_k^{\rm fa})\|_{L_t^{8/5}L_y^\infty}
 &\lesssim\||k|WF_k\|_{L_t^{4/3}L_\xi^2}^{1/2}
                   \|r_kWF_k\|_{L_t^2L_\xi^2}^{1/2}.
\end{align*}
Cauchy--Schwarz in $k$, the displayed definition of $\|G\|_{X_2}$,
and
\[
 |k|^{1/2}\min\{\nu^{-1/6}|k|^{-1/3},
                       \nu^{-1/2}|k|^{-1}\}\le\nu^{-1/4}
\]
prove the estimates.
\end{proof}
\subsection{Nonlinear estimates}
For two nonzero-mode sequences $G^{(1)},G^{(2)}$ and
$\ell,m\ne0$, write the normalized modes as
\[
 G_\ell^{(1)}=(G_{\ell,1}^{(1)},G_{\ell,2}^{(1)})^{\mathsf T},
 \qquad
 G_m^{(2)}=(G_{m,1}^{(2)},G_{m,2}^{(2)})^{\mathsf T},
\]
define
\begin{align}
 \widehat u_\ell^{(1)}(\eta)
 &=\frac{\ii(\eta,-\ell)^{\mathsf T}}{r_\ell(\eta)}G_{\ell,1}^{(1)}(\eta),
 &\widehat h_\ell^{(1)}(\eta)
 &=\frac{\ii(\eta,-\ell)^{\mathsf T}}{r_\ell(\eta)}G_{\ell,2}^{(1)}(\eta),
 \notag\\
 \widehat u_m^{(2)}(\eta)
 &=\frac{\ii(\eta,-m)^{\mathsf T}}{r_m(\eta)}G_{m,1}^{(2)}(\eta),
 &\widehat h_m^{(2)}(\eta)
 &=\frac{\ii(\eta,-m)^{\mathsf T}}{r_m(\eta)}G_{m,2}^{(2)}(\eta).
 \label{eq:bilinear-mode-reconstruction}
\end{align}
For the zero mode $M=(u_0^x,h_0^x)$, set
\[
 u_\ell^M=\mathbf1_{\{\ell=0\}}(u_0^x,0)^{\mathsf T},
 \qquad h_\ell^M=\mathbf1_{\{\ell=0\}}(h_0^x,0)^{\mathsf T}.
\]
The physical forcing terms of Section~\ref{sec:nonlinear} extend
bilinearly as
\begin{align}
 \mathcal N_k^u(G^{(1)},G^{(2)})
 &:=-\mathbb P_k\sum_{\ell+m=k}
 \left[(\ii m u_\ell^{(1),x}+u_\ell^{(1),y}\partial_y)u_m^{(2)}
       -(\ii m h_\ell^{(1),x}+h_\ell^{(1),y}\partial_y)h_m^{(2)}\right],
 \notag\\
 \mathcal N_k^h(G^{(1)},G^{(2)})
 &:=-\mathbb P_k\sum_{\ell+m=k}
 \left[(\ii m u_\ell^{(1),x}+u_\ell^{(1),y}\partial_y)h_m^{(2)}
       -(\ii m h_\ell^{(1),x}+h_\ell^{(1),y}\partial_y)u_m^{(2)}\right].
 \label{eq:physical-bilinear-extension}
\end{align}
Define the corresponding ordered contributions to the existing nonlinearities by
\begin{equation}\label{eq:normalized-bilinear-definition}
 \binom{N_a(G^{(1)},G^{(2)})_k(\xi)}{N_b(G^{(1)},G^{(2)})_k(\xi)}:=\frac1{r_k(\xi)}
 \binom{
 \ii k\,\widehat{\mathcal N_k^u(G^{(1)},G^{(2)})}^{\,y}(\xi)
 -\ii\xi\,\widehat{\mathcal N_k^u(G^{(1)},G^{(2)})}^{\,x}(\xi)}
 {
 \ii k\,\widehat{\mathcal N_k^h(G^{(1)},G^{(2)})}^{\,y}(\xi)
 -\ii\xi\,\widehat{\mathcal N_k^h(G^{(1)},G^{(2)})}^{\,x}(\xi)} .
\end{equation}
Thus
\begin{gather*}
 (N_a,N_b)_k(G,G)=\binom{N_a^{\ne0,\ne0}}{N_b^{\ne0,\ne0}}_k,\\
 \|(N_a,N_b)_k(G^{(1)},G^{(2)})\|_{L_\xi^2}
 \approx \|(\mathcal N_k^u(G^{(1)},G^{(2)}),
               \mathcal N_k^h(G^{(1)},G^{(2)}))\|_{L_y^2}.
\end{gather*}
Here $(N_a,N_b)_k(G_\ell^{(1)},G_m^{(2)})$, $\ell+m=k$, denotes the
single summand in \eqref{eq:physical-bilinear-extension} followed by
\eqref{eq:normalized-bilinear-definition}. In particular,
\[
 (N_a,N_b)_k(G,G)+(N_a,N_b)_k(M,G)+(N_a,N_b)_k(G,M)
 =\binom{N_a}{N_b}_k
\]
when the right-hand side includes all the interactions in
\eqref{eq:Na}--\eqref{eq:Nb}.

\begin{lemma}
\label{lem:forcing-equivalence}
For $k\ne0$ and each ordered interaction defined above,
\begin{align*}
 &\|N_a(G^{(1)},G^{(2)})_k\|_{L_\xi^2}^2+\|N_b(G^{(1)},G^{(2)})_k\|_{L_\xi^2}^2\\
 &\qquad=2\pi\left(
 \|\mathcal N_k^u(G^{(1)},G^{(2)})\|_{L_y^2}^2
 +\|\mathcal N_k^h(G^{(1)},G^{(2)})\|_{L_y^2}^2\right).
\end{align*}
Consequently, for $1\le p\le\infty$ and scalar weights $w_k(t)$,
\begin{align*}
 &\left(\sum_{k\ne0}|k|^{2s}
       \|w_k(N_a,N_b)_k(G^{(1)},G^{(2)})\|_{L_t^pL_\xi^2}^2\right)^{1/2}\\
 &\qquad=\sqrt{2\pi}
 \left(\sum_{k\ne0}|k|^{2s}
 \|w_k(\mathcal N_k^u(G^{(1)},G^{(2)}),
             \mathcal N_k^h(G^{(1)},G^{(2)}))
                    \|_{L_t^pL_y^2}^2\right)^{1/2}.
\end{align*}
\end{lemma}
\begin{proof}
For either solenoidal forcing $g_k=\mathcal N_k^u$ or $\mathcal N_k^h$,
\[
 k\widehat g_k^x+\xi\widehat g_k^y=0,\qquad
 \frac{|\ii k\widehat g_k^y-\ii\xi\widehat g_k^x|^2}
      {k^2+\xi^2}=|\widehat g_k^x|^2+|\widehat g_k^y|^2 .
\]
Apply Plancherel, then the time norm and the weighted square sum.
\end{proof}
\begin{lemma}\label{lem:ch6-ff}
It holds that
\begin{equation}\label{upgrade:ff}
 \Norm{W(N_a,N_b)(F,F)}{\CL1}
                \lesssim_s\nu^{-3/4}\|G\|_{X_2}^2.
\end{equation}
\end{lemma}
\begin{proof}
Lemma~\ref{lem:forcing-equivalence} gives, for every $k\ne0$,
\begin{equation*}
 \|(N_a,N_b)_k(F,F)\|_{L_\xi^2}
 =\sqrt{2\pi}\,
       \|(\mathcal N_k^u(F,F),\mathcal N_k^h(F,F))\|_{L_y^2}.
\end{equation*}
By \eqref{eq:physical-Nu}--\eqref{eq:physical-Nh},
\begin{align*}
 \mathcal N_k^u(F,F)
 &=-\mathbb P_k\sum_{\substack{\ell+m=k\\\ell,m\ne0}}
 \bigl[\ii m u_\ell^{x,\rm fa}u_m^{\rm fa}
       +u_\ell^{y,\rm fa}\partial_yu_m^{\rm fa}\\
 &\hspace{43mm}
       -\ii m h_\ell^{x,\rm fa}h_m^{\rm fa}
       -h_\ell^{y,\rm fa}\partial_yh_m^{\rm fa}\bigr],\\
 \mathcal N_k^h(F,F)
 &=-\mathbb P_k\sum_{\substack{\ell+m=k\\\ell,m\ne0}}
 \bigl[\ii m u_\ell^{x,\rm fa}h_m^{\rm fa}
       +u_\ell^{y,\rm fa}\partial_yh_m^{\rm fa}\\
 &\hspace{43mm}
       -\ii m h_\ell^{x,\rm fa}u_m^{\rm fa}
       -h_\ell^{y,\rm fa}\partial_yu_m^{\rm fa}\bigr].
\end{align*}
As in \eqref{eq:Leray-orthogonal},
\[
 \|\mathbb P_k f_k\|_{L_y^2}^2
 =\|f_k\|_{L_y^2}^2-\|(I-\mathbb P_k)f_k\|_{L_y^2}^2
 \le\|f_k\|_{L_y^2}^2.
\]
Removing the two projections, then applying the triangle inequality,
$L_y^\infty\cdot L_y^2\subset L_y^2$, and $W\ge1$, we obtain
\begin{align*}
 &\|W(\mathcal N_k^u(F,F),\mathcal N_k^h(F,F))\|_{L_t^1L_y^2}\\
 &\quad\lesssim
 \sum_{\substack{\ell+m=k\\\ell,m\ne0}}
 \|W(u_\ell^{\rm fa},h_\ell^{\rm fa})\|_{L_t^4L_y^\infty}
 |m|\|W(u_m^{\rm fa},h_m^{\rm fa})\|_{L_t^{4/3}L_y^2}\\
 &\qquad+
 \sum_{\substack{\ell+m=k\\\ell,m\ne0}}
 \|W(u_\ell^{y,\rm fa},h_\ell^{y,\rm fa})\|_{L_t^2L_y^\infty}
 \|W\partial_y(u_m^{\rm fa},h_m^{\rm fa})\|_{L_t^2L_y^2}.
\end{align*}
Here $1/4+3/4=1$ and $1/2+1/2=1$. Weighted Young convolution
in the horizontal modes ($s>1/2$), followed by
Lemma~\ref{lem:ch6-interpolation} and \eqref{eq:biot}, gives
\begin{align*}
 &\|W(N_a,N_b)(F,F)\|_{\widetilde L_t^1\mathcal H^s}\\
 &\quad\lesssim_s
 \|W(u^{\rm fa},h^{\rm fa})\|_{\widetilde L_t^4\dot H_x^sL_y^\infty}
 \||k|WF\|_{\widetilde L_t^{4/3}\mathcal H^s}\\
 &\qquad+
 \|W(u^{y,\rm fa},h^{y,\rm fa})\|_{\widetilde L_t^2\dot H_x^sL_y^\infty}
 \|r_kWF_k\|_{\widetilde L_t^2\mathcal H^s}\\
 &\quad\lesssim_s
 (\nu^{-1/4}\|G\|_{X_2})(\nu^{-1/2}\|G\|_{X_2})
 +(\nu^{-1/4}\|G\|_{X_2})(\nu^{-1/2}\|G\|_{X_2})
 \lesssim_s\nu^{-3/4}\|G\|_{X_2}^2.
\end{align*}
\end{proof}

\begin{lemma}\label{lem:ch6-ss-slow}
It holds that
\begin{equation}\label{upgrade:pss}
 \Norm{WP_\nu(N_a,N_b)(S,S)}{\CL1}
                    \lesssim_s\nu^{-2/3}\|G\|_{X_2}^2.
\end{equation}
\end{lemma}
\begin{proof}
By Lemma~\ref{spectral:physical-gradient}, the normalized adjoint profile
in \eqref{eq:normalized-slow-coefficient} satisfies
\[
 \left\|(\ii k,\partial_y)\mathcal F_\xi^{-1}
 \left[\frac{\ii(\xi,-k)^{\mathsf T}}{r_k}
                    (\Psi_k^*)^{\mathsf T}\right]\right\|_{L_y^1}
 \lesssim |k|^{1/2}.
\]

The projection formula is
\[
 P_{\nu,k}(N_a,N_b)_k(S_\ell,S_m)
 =\frac{\langle(N_a,N_b)_k(S_\ell,S_m),\Psi_k^*\rangle}
        {\langle\Psi_k,\Psi_k^*\rangle}\Psi_k,\qquad
 |\langle\Psi_k,\Psi_k^*\rangle|\ge c>0.
\]
Lemma~\ref{spectral:physical} and
$\|\Psi_j\|_2=1$ give
\[
 \|(u_j^{\rm sl},h_j^{\rm sl})\|_{L_y^\infty}
 \lesssim |j|^{1/2}\|S_j\|_2
 =|j|^{1/2}|c_j|,\qquad j\ne0.
\]
Combining this bound with Lemma~\ref{lem:forcing-equivalence},
divergence form, and integration by parts against the physical adjoint field,
\begin{align*}
 &\|P_{\nu,k}(N_a,N_b)_k(S_\ell,S_m)\|_2\\
 &\quad\lesssim
 \left\|(\ii k,\partial_y)\mathcal F_\xi^{-1}
 \left[\frac{\ii(\xi,-k)^{\mathsf T}}{r_k}
                      (\Psi_k^*)^{\mathsf T}\right]\right\|_1
 \|(u_\ell^{\rm sl},h_\ell^{\rm sl})\|_\infty
 \|(u_m^{\rm sl},h_m^{\rm sl})\|_\infty\\
 &\quad\lesssim |k\ell m|^{1/2}|c_\ell c_m|,
 \qquad \ell+m=k .
\end{align*}
For $|\ell|\ge|m|$,
\[
 |k|^s\lesssim_s|\ell|^s,\qquad
 |k\ell m|^{1/2}|\ell|^{-4/3}
 \lesssim|\ell|^{-1/3}|m|^{1/2}\le |m|^{1/6}.
\]
Taking $c_\ell$ in $L_t^1$ and $c_m$ in $L_t^\infty$ yields
\begin{align*}
 &|k|^s
 \|WP_{\nu,k}(N_a,N_b)_k(S_\ell,S_m)\|_{L_t^1L_\xi^2}\\
 &\qquad\lesssim_s
 \bigl(|\ell|^{s+4/3}\|Wc_\ell\|_{L_t^1}\bigr)
 \bigl(|m|^{1/6}\|Wc_m\|_{L_t^\infty}\bigr).
\end{align*}
For $|m|>|\ell|$, interchange $\ell,m$ in this time assignment.
Moreover,
\[
 \sum_{m\ne0}|m|^{1/6}\|Wc_m\|_\infty
 \le\left(\sum_{m\ne0}|m|^{1/3-2s}\right)^{1/2}
       \|WS\|_{\widetilde L_t^\infty\mathcal H^s}
 \lesssim_s\|WS\|_{\widetilde L_t^\infty\mathcal H^s},
 \quad s>2/3.
\]
Weighted Young convolution now gives
\begin{align*}
 \|WP_\nu(N_a,N_b)(S,S)\|_{\widetilde L_t^1\mathcal H^s}
 &\lesssim_s
 \||k|^{4/3}WS\|_{\widetilde L_t^1\mathcal H^s}
 \|WS\|_{\widetilde L_t^\infty\mathcal H^s}\\
 &\lesssim_s\nu^{-2/3}\|G\|_{X_2}^2.
\end{align*}
\end{proof}

\begin{lemma}\label{lem:ch6-sg-slow}
It holds that
\begin{equation}\label{upgrade:psg}
 \Norm{WP_\nu(N_a,N_b)(S,F)}{\CL1}
 +\Norm{WP_\nu(N_a,N_b)(F,S)}{\CL1}
                \lesssim_s\nu^{-3/4}\|G\|_{X_2}\|G\|_{X_2}.
\end{equation}
\end{lemma}
\begin{proof}

Integration by parts in the divergence form against the adjoint profile gives, in either order,
\[
 \|P_{\nu,k}(N_a,N_b)_k(S_\ell,F_m)\|_2
 \lesssim |k\ell|^{1/2}|c_\ell|
              \|(u_m^{\rm fa},h_m^{\rm fa})\|_\infty.
\]
For $|\ell|>2|m|$, $|k|\approx |\ell|$, and
\[
 \|WP_{\nu,k}(N_a,N_b)_k(S_\ell,F_m)\|_{L_t^1L_\xi^2}
 \lesssim|\ell|\|Wc_\ell\|_{L_t^{4/3}}
       \|W(u_m^{\rm fa},h_m^{\rm fa})\|_{L_t^4L_y^\infty}.
\]
For $|\ell|\le2|m|$, $|k|\lesssim|m|$, and
\[
 \|WP_{\nu,k}(N_a,N_b)_k(S_\ell,F_m)\|_{L_t^1L_\xi^2}
 \lesssim|\ell|^{1/2}\|Wc_\ell\|_{L_t^{8/3}}
       \||m|^{1/2}W(u_m^{\rm fa},h_m^{\rm fa})\|_{L_t^{8/5}L_y^\infty}.
\]
The interpolation identities and the definition of $\|G\|_{X_2}$ give
\begin{align*}
 |\ell|\|Wc_\ell\|_{4/3}
 &\le \nu^{-1/2}\|Wc_\ell\|_\infty^{1/4}
 \bigl(\nu^{2/3}|\ell|^{4/3}\|Wc_\ell\|_1\bigr)^{3/4},\\
 |\ell|^{1/2}\|Wc_\ell\|_{8/3}
 &\le \nu^{-1/4}\|Wc_\ell\|_\infty^{5/8}
 \bigl(\nu^{2/3}|\ell|^{4/3}\|Wc_\ell\|_1\bigr)^{3/8}.
\end{align*}
Consequently, by H\"older in the horizontal square sum,
\begin{align*}
 \left(\sum_{\ell\ne0}|\ell|^{2s+2}
                \|Wc_\ell\|_{4/3}^2\right)^{1/2}
 &\lesssim\nu^{-1/2}\|G\|_{X_2},\\
 \left(\sum_{\ell\ne0}|\ell|^{2s+1}
                \|Wc_\ell\|_{8/3}^2\right)^{1/2}
 &\lesssim\nu^{-1/4}\|G\|_{X_2}.
\end{align*}
For $s>1/2$, Cauchy--Schwarz also gives
\begin{align*}
 \sum_{m\ne0}\|W(u_m^{\rm fa},h_m^{\rm fa})\|_{L_t^4L_y^\infty}
 &\lesssim_s\nu^{-1/4}\|G\|_{X_2},\\
 \sum_{\ell\ne0}|\ell|^{1/2}\|Wc_\ell\|_{8/3}
 &\lesssim_s\nu^{-1/4}\|G\|_{X_2}.
\end{align*}
Here $\sum_{j\ne0}|j|^{-2s}<\infty$.
In the region $|\ell|>2|m|$, assign the weight $|k|^s$ to $\ell$;
in the region $|\ell|\le2|m|$, assign it to $m$.
Young's $\ell^2*\ell^1\to\ell^2$ inequality and
Lemma~\ref{lem:ch6-interpolation} yield
\begin{align*}
 &\|WP_\nu(N_a,N_b)(S,F)\|_{\widetilde L_t^1\mathcal H^s}\\
 &\lesssim_s
 \left(\sum_{\ell\ne0}|\ell|^{2s+2}\|Wc_\ell\|_{4/3}^2\right)^{1/2}
 \sum_{m\ne0}\|W(u_m^{\rm fa},h_m^{\rm fa})\|_{L_t^4L_y^\infty}\\
 &\quad+
 \sum_{\ell\ne0}|\ell|^{1/2}\|Wc_\ell\|_{8/3}
 \left(\sum_{m\ne0}|m|^{2s+1}
 \|W(u_m^{\rm fa},h_m^{\rm fa})\|_{L_t^{8/5}L_y^\infty}^2\right)^{1/2}\\
 &\lesssim_s
 (\nu^{-1/2}\nu^{-1/4}+\nu^{-1/4}\nu^{-1/2})\|G\|_{X_2}^2
 \lesssim_s\nu^{-3/4}\|G\|_{X_2}^2.
\end{align*}
For $(N_a,N_b)(F,S)$, label the slow mode by $\ell$ and the fast
mode by $m$. Integration by parts gives the same initial projection bound. The two frequency estimates then apply to $(N_a,N_b)(F,S)$.
\end{proof}

\begin{lemma}\label{lem:ch6-sg-fast}
It holds that
\begin{equation}\label{upgrade:q-mixed}
 \|\mathcal T_Q((N_a,N_b)(S,F)+(N_a,N_b)(F,S))\|_{X_2}
 \lesssim_s\nu^{-3/4}\|G\|_{X_2}\|G\|_{X_2}.
\end{equation}
\end{lemma}
\begin{proof}
By \eqref{upgrade:L2-map} and \eqref{upgrade:horizontal-map} in
Lemma~\ref{lem:ch6-convolution},
\begin{align*}
 &\|\mathcal T_Q((N_a,N_b)(S,F)+(N_a,N_b)(F,S))\|_{X_2}\\
 &\quad\lesssim_s
 \nu^{-1/6}\bigl\||k|^{-1/3}W
 \bigl((N_a,N_b)(S,F)+(N_a,N_b)(F,S)\bigr)
 \bigr\|_{\widetilde L_t^2\mathcal H^s}\\
 &\qquad+
 \bigl\|W\bigl((N_a,N_b)(S,F)+(N_a,N_b)(F,S)\bigr)
 \bigr\|_{\widetilde L_t^{8/7}\mathcal H^s}.
\end{align*}
Thus it suffices to prove the two forcing estimates
\begin{align*}
 &\||k|^{-1/3}W(N_a,N_b)(S,F)\|_{\widetilde L_t^2\mathcal H^s}
 +\||k|^{-1/3}W(N_a,N_b)(F,S)\|_{\widetilde L_t^2\mathcal H^s}
 \lesssim_s\nu^{-7/12}\|G\|_{X_2}^2,\\
 &\|W(N_a,N_b)(S,F)\|_{\widetilde L_t^{8/7}\mathcal H^s}
 +\|W(N_a,N_b)(F,S)\|_{\widetilde L_t^{8/7}\mathcal H^s}
 \lesssim_s\nu^{-3/4}\|G\|_{X_2}^2,
\end{align*}
since $\nu^{-1/6}\nu^{-7/12}=\nu^{-3/4}$.

At index $s-1/3>1/2$, weighted Young gives
\begin{align*}
 \||k|^{-1/3}W(N_a,N_b)(S,F)\|_{\widetilde L_t^2\mathcal H^s}
 &\lesssim_s
 \|W(u^{\rm sl},h^{\rm sl})\|_{\widetilde L_t^\infty\dot H_x^{s-1/3}L_y^\infty}
 \|r_kWF_k\|_{\widetilde L_t^2\mathcal H^s}\\
 &\lesssim_s K_\nu^{1/6}\|G\|_{X_2}\nu^{-1/2}\|G\|_{X_2}
 \lesssim_s\nu^{-7/12}\|G\|_{X_2}^2.
\end{align*}
For the reverse order,
\[
 |k|\|Wc_k\|_{L_t^4}
 \le |k|\|Wc_k\|_\infty^{3/4}\|Wc_k\|_1^{1/4},
 \qquad
 \|r_kS_k(t)\|_2\lesssim\nu^{-1/6}|k|^{2/3}|c_k(t)|.
\]
Consequently,
\[
 \||k|^{-1/3}W(N_a,N_b)(F,S)\|_{\widetilde L_t^2\mathcal H^s}
 \lesssim_s\nu^{-1/4}\nu^{-1/6}K_\nu^{1/3}\|G\|_{X_2}^2
 \lesssim_s\nu^{-7/12}\|G\|_{X_2}^2.
\]
The time pairings $L^{8/3}\cdot L^2$, $L^4\cdot L^{8/5}$
and $L^{8/3}\cdot L^2$ give
\[
 \|W(N_a,N_b)(S,F)\|_{\widetilde L_t^{8/7}\mathcal H^s}
 +\|W(N_a,N_b)(F,S)\|_{\widetilde L_t^{8/7}\mathcal H^s}
 \lesssim_s\nu^{-3/4}\|G\|_{X_2}^2.
\]
Lemma~\ref{lem:ch6-convolution} yields the claimed bound:
\[
 \|\mathcal T_Q((N_a,N_b)(S,F)+(N_a,N_b)(F,S))\|_{X_2}
 \lesssim_s[\nu^{-1/6}\nu^{-7/12}+\nu^{-3/4}]\|G\|_{X_2}^2.
\]

\end{proof}

\begin{lemma}\label{lem:ch6-ss-fast}
It holds that
\begin{equation}\label{upgrade:q-nonzero}
 \|\mathcal T_Q(N_a,N_b)(S,S)\|_{X_2}
 \lesssim_s\nu^{-3/4}\|G\|_{X_2}^2 .
\end{equation}
\end{lemma}
\begin{proof}
By \eqref{upgrade:L2-map} and \eqref{upgrade:horizontal-map} in
Lemma~\ref{lem:ch6-convolution},
\begin{align*}
 \|\mathcal T_Q(N_a,N_b)(S,S)\|_{X_2}
 &\lesssim_s
 \nu^{-1/6}\||k|^{-1/3}W(N_a,N_b)(S,S)\|_{\widetilde L_t^2\mathcal H^s}\\
 &\quad+\|W(N_a,N_b)(S,S)\|_{\widetilde L_t^{8/7}\mathcal H^s}.
\end{align*}
Thus it suffices to prove
\begin{align*}
 \||k|^{-1/3}W(N_a,N_b)(S,S)\|_{\widetilde L_t^2\mathcal H^s}
 &\lesssim_s\nu^{-7/12}\|G\|_{X_2}^2,\\
 \|W(N_a,N_b)(S,S)\|_{\widetilde L_t^{8/7}\mathcal H^s}
 &\lesssim_s\nu^{-3/4}\|G\|_{X_2}^2,
\end{align*}
since $\nu^{-1/6}\nu^{-7/12}=\nu^{-3/4}$.

Using the convolution algebra at index $s-1/3$,
\begin{align*}
 \||k|^{-1/3}W(N_a,N_b)(S,S)\|_{\widetilde L_t^2\mathcal H^s}
 &\lesssim_s K_\nu^{1/6}\|G\|_{X_2}\nu^{-1/2}\|G\|_{X_2}
 \lesssim_s\nu^{-7/12}\|G\|_{X_2}^2,\\
 \|W(N_a,N_b)(S,S)\|_{\widetilde L_t^{8/7}\mathcal H^s}
 &\lesssim_s
 \|W(u^{\rm sl},h^{\rm sl})\|_{\widetilde L_t^{8/3}\dot H_x^sL_y^\infty}
 \|r_kWS_k\|_{\widetilde L_t^2\mathcal H^s}\\
 &\lesssim_s\nu^{-1/4}\nu^{-1/2}\|G\|_{X_2}^2.
\end{align*}
Hence Lemma~\ref{lem:ch6-convolution} gives
\[
 \|\mathcal T_Q(N_a,N_b)(S,S)\|_{X_2}
 \lesssim_s[\nu^{-1/6}\nu^{-7/12}+\nu^{-3/4}]\|G\|_{X_2}^2.
\]

\end{proof}

\begin{lemma}\label{lem:ch6-zero}
With the definition of \eqref{eq:physical-N-0n}--\eqref{eq:physical-N-n0}, we have the following estimates for the zero-mode non-zero-mode interactions. 
\begin{align*}
 \|W(N_a,N_b)(M,G)\|_{\widetilde L_t^1\mathcal H^s}
 &\lesssim_s\nu^{-3/4}\|M\|_{Z_2}\|G\|_{X_2},\\
 \|W(N_a,N_b)(F,M)\|_{\widetilde L_t^1\mathcal H^s}
 &\lesssim_s\nu^{-3/4}\|G\|_{X_2}\|M\|_{Z_2},\\
 \|WP_\nu(N_a,N_b)(S,M)\|_{\widetilde L_t^1\mathcal H^s}
 +\|\mathcal T_Q(N_a,N_b)(S,M)\|_{X_2}
 &\lesssim_s\nu^{-3/4}\|G\|_{X_2}\|M\|_{Z_2} .
\end{align*}
Moreover, $\|M\|_{Z_2}\lesssim\|M^{\rm in}\|_2+
\nu^{-2/3}\|G\|_{X_2}^2$.
\end{lemma}
\begin{proof}

The one-dimensional GN estimate gives
\begin{equation}\label{upgrade:mean-L4}
 \norm M_{L_t^4L_y^\infty}
 \lesssim\norm M_{L_t^\infty L_y^2}^{1/2}
           \norm{\partial_yM}_{L_t^2L_y^2}^{1/2}
 \lesssim\nu^{-1/4}\|M\|_{Z_2}.
\end{equation}
For mean advection, \eqref{eq:physical-N-0n} reads, for $k\ne0$,
\[
 \mathcal N_k^{u;0,\ne0}
 =\mathbb P_k[-\ii k u_0^xu_k+\ii k h_0^xh_k],\qquad
 \mathcal N_k^{h;0,\ne0}
 =\mathbb P_k[-\ii k u_0^xh_k+\ii k h_0^xu_k].
\]
By Lemma~\ref{lem:forcing-equivalence} and the $L_y^2$ contraction
\eqref{eq:Leray-orthogonal},
\begin{align*}
 \|(N_a,N_b)_k(M,G)\|_{L_\xi^2}
 &\lesssim
 \|(\mathcal N_k^{u;0,\ne0},\mathcal N_k^{h;0,\ne0})\|_{L_y^2}\\
 &\lesssim |k|(\|u_0^x\|_\infty+\|h_0^x\|_\infty)
                 (\|u_k\|_2+\|h_k\|_2)\\
 &\lesssim |k|\|M\|_{L_y^\infty}\|G_k\|_{L_\xi^2}.
\end{align*}
Here $G_k=S_k+F_k$ and
$\|(u_k,h_k)\|_{L_y^2}=\|G_k\|_{L_\xi^2}$ by \eqref{eq:biot}.
H\"older in time within each mode, followed by the horizontal square sum,
gives
\begin{align}
 \|W(N_a,N_b)(M,G)\|_{\widetilde L_t^1\mathcal H^s}
 &\lesssim \|M\|_{L_t^4L_y^\infty}
 \left(\sum_{k\ne0}|k|^{2s+2}
          \|WG_k\|_{L_t^{4/3}L_\xi^2}^2\right)^{1/2}\notag\\
 &\lesssim_s(\nu^{-1/4}\|M\|_{Z_2})
                (\nu^{-1/2}\|G\|_{X_2})
 \lesssim_s \nu^{-3/4}\|M\|_{Z_2}\|G\|_{X_2}.
 \label{upgrade:mean-advection}
\end{align}
The product bound uses \eqref{upgrade:mean-L4}, the fast horizontal term
in $\|G\|_{X_2}$, and the slow horizontal estimate in
Lemma~\ref{lem:ch6-interpolation}.

By Lemmas~\ref{lem:forcing-equivalence} and
\ref{lem:ch6-interpolation},
\begin{align}
 \|W(N_a,N_b)(F,M)\|_{\widetilde L_t^1\mathcal H^s}
 &\lesssim
 \|W(u^{y,\rm fa},h^{y,\rm fa})\|_{\widetilde L_t^2\dot H_x^sL_y^\infty}
 \|\partial_yM\|_{L_t^2L_y^2}\notag\\
 &\lesssim_s(\nu^{-1/4}\|G\|_{X_2})(\nu^{-1/2}\|M\|_{Z_2})
 \lesssim_s\nu^{-3/4}\|G\|_{X_2}\|M\|_{Z_2}.
 \label{upgrade:fast-mean-gradient}
\end{align}
For a slow vertical component differentiating the mean, first
consider the slow projection. Integration by parts against the
adjoint slow field, using Lemmas~\ref{spectral:physical} and
\ref{spectral:physical-gradient}, gives
\begin{align*}
 \|P_{\nu,k}(N_a,N_b)_k(S,M)\|_2
 &\lesssim \|M\|_\infty
 \left[|k|^{1/2}\|(u_k^{\rm sl},h_k^{\rm sl})\|_\infty
       +\|\partial_y(u_k^{y,\rm sl},h_k^{y,\rm sl})\|_2\right]\\
 &\lesssim |k|\|M\|_\infty\|S_k\|_2
 =|k|\|M\|_\infty|c_k|.
\end{align*}
The derivative of the vertical component is controlled by
\[
 \partial_y(u_k^{y,\rm sl},h_k^{y,\rm sl})
 =-\ii k(u_k^{x,\rm sl},h_k^{x,\rm sl}),
 \qquad \|(u_k^{\rm sl},h_k^{\rm sl})\|_2=\|S_k\|_2.
\]
It follows from \eqref{upgrade:mean-L4} and slow $|k|c_k$ in $L_t^{4/3}$ that
\begin{equation}\label{upgrade:psmean}
 \Norm{WP_\nu(N_a,N_b)(S,M)}{\CL1}
                    \lesssim_s\nu^{-3/4}\|G\|_{X_2}\|M\|_{Z_2}.
\end{equation}

On the fast subspace, \eqref{upgrade:L2-map} and
\eqref{upgrade:horizontal-map} in Lemma~\ref{lem:ch6-convolution} give
\begin{align*}
 \|\mathcal T_Q(N_a,N_b)(S,M)\|_{X_2}
 &\lesssim_s\nu^{-1/6}
 \||k|^{-1/3}W(N_a,N_b)(S,M)\|_{\widetilde L_t^2\mathcal H^s}\\
 &\quad+\|W(N_a,N_b)(S,M)\|_{\widetilde L_t^{8/7}\mathcal H^s}.
\end{align*}
Lemma~\ref{spectral:physical}, the support $|k|\le K_\nu$ of $S_k$,
and Lemma~\ref{lem:ch6-interpolation} imply
\begin{align*}
 \||k|^{-1/3}W(N_a,N_b)(S,M)\|_{\widetilde L_t^2\mathcal H^s}
 &\lesssim_s K_\nu^{1/6}
 \|WS\|_{\widetilde L_t^\infty\mathcal H^s}
 \|\partial_yM\|_{L_t^2L_y^2}\\
 &\lesssim_s\nu^{-7/12}\|G\|_{X_2}\|M\|_{Z_2},\\
 \|W(N_a,N_b)(S,M)\|_{\widetilde L_t^{8/7}\mathcal H^s}
 &\lesssim
 \|W(u^{y,\rm sl},h^{y,\rm sl})\|_{\widetilde L_t^{8/3}\dot H_x^sL_y^\infty}
 \|\partial_yM\|_{L_t^2L_y^2}\\
 &\lesssim_s\nu^{-1/4}\|G\|_{X_2}\nu^{-1/2}\|M\|_{Z_2}.
\end{align*}
Thus Lemma~\ref{lem:ch6-convolution} implies
\begin{equation}\label{upgrade:qsmean}
 \|\mathcal T_Q(N_a,N_b)(S,M)\|_{X_2}
                     \lesssim_s\nu^{-3/4}\|G\|_{X_2}\|M\|_{Z_2}.
\end{equation}

For the mean flux, \eqref{eq:slow-component-dissipation} and
$\|Wc_k\|_2\le\|Wc_k\|_\infty^{1/2}\|Wc_k\|_1^{1/2}$ imply
\begin{align*}
 \nu^{1/6}\||k|^{1/3}W(S_k)_1\|_{\widetilde L_t^2\mathcal H^s}
 &\lesssim
 \nu^{1/3}\||k|^{2/3}WS\|_{\widetilde L_t^2\mathcal H^s}
 \lesssim\|G\|_{X_2},\\
 \nu^{1/6}\||k|^{1/3}Wa_k\|_{\widetilde L_t^2\mathcal H^s}
 +\nu^{1/6}\||k|^{1/3}WF\|_{\widetilde L_t^2\mathcal H^s}
 &\lesssim\|G\|_{X_2}.
\end{align*}
Using the slow--slow velocity-flux cancellation proved in
Lemma~\ref{prop:zero-nonlinear}, and then Cauchy--Schwarz in $k$, gives
\begin{align}
 \|\mathcal R_0\|_{L_t^2L_y^2}
 &\lesssim\sum_{k\ne0}|k|^{1/2}
 \bigl(\|WF_k\|_{L_t^2L_\xi^2}+\|Wa_k\|_{L_t^2L_\xi^2}\bigr)
 \|WG_{-k}\|_{L_t^\infty L_\xi^2}\notag\\
 &\lesssim_s\nu^{-1/6}\|G\|_{X_2}^2,
 \label{upgrade:mean-flux}
\end{align}
where $|k|^{1/6-2s}\le1$.
The zero-mode heat energy inequality gives
\begin{align}
 \|M\|_{Z_2}&\lesssim\|M^{\rm in}\|_2+\nu^{-1/2}\|\mathcal R_0\|_{L_t^2L_y^2}\notag\\
 &\lesssim_s\|M^{\rm in}\|_2
                 +\nu^{-2/3}\|G\|_{X_2}^2.
 \label{upgrade:mean-energy}
\end{align}
\end{proof}

\subsection{The low-order bilinear estimate and closure}
For $X=(G,M)$, let $\mathcal B(X,X)$ denote the full zero-initial-data MHD
quadratic response, including the mean heat response. The preceding
estimates imply
\begin{equation}\label{upgrade:general-bilinear}
 \|\mathcal B(X,X)_{\ne0}\|_{X_2}+\|\mathcal B(X,X)_0\|_{Z_2}
                     \lesssim_s\nu^{-3/4}(\|G\|_{X_2}+\|M\|_{Z_2})^2.
\end{equation}
Polarization gives the corresponding symmetric bilinear and
difference estimates. In the mean velocity flux the slow--slow
cancellation persists under polarization of the quadratic flux.
We do not claim the same cancellation for each arbitrarily ordered
unsymmetrized term separately.

For the full nonlinear solution, the preceding estimates give, uniformly in $T$,
\begin{equation}\label{upgrade:direct-bootstrap}
 (\|G\|_{X_2}+\|M\|_{Z_2})
 \le C_s\epsilon_{\rm in}
     +C_s\nu^{-3/4}(\|G\|_{X_2}+\|M\|_{Z_2})^2.
\end{equation}
Choose $c_s$ sufficiently small. Under
$\epsilon_{\rm in}\le c_s\nu^{3/4}$, this inequality improves the
bootstrap bound $2C_s\epsilon_{\rm in}$. The polarized estimates
make the physical Duhamel map, together with the mean heat equation,
a contraction on the same ball in the space of real divergence-free
fields. All estimates
are uniform in the terminal time, giving the global solution and
uniqueness in this class. The energy supremum and $W$ give the
claimed nonzero-mode decay. This proves Theorem~\ref{main:nonlinear}.

\section{Proof of nonlinear stability with horizontal Gevrey regularity}
\label{sec:gevrey}

Use $S=P_\nu G$, $F=Q_\nu G$, $M=(u_0^x,h_0^x)$, and
$W=e^{\gamma\nu^{2/3}t}$ as in Section~\ref{sec:three-quarters}.
The horizontal multiplier $e^{\tau(t)|D_x|^{2/3}}$ acts by
$e^{\tau(t)|k|^{2/3}}$. Throughout the estimates, assume
$\tau(t)\ge\tau(0)/2$.

\subsection{Spectral energy and the radius}

The Gevrey energy is
\[
 \mathcal{E}(t)=\sum_{k\ne0}|k|^{2s}W^2 e^{2\tau(t)|k|^{2/3}}
 \left[\|S_k\|_2^2+\|F_k\|_2^2+
   \big((\nu k^2)^{1/3}+\nu k^2\big)
   \int_0^\infty\|\mathbb{S}_{\nu,k}(r)F_k\|_2^2\,dr\right].
\]
Theorem~\ref{main:linear} and the heat bound give
\begin{gather*}
 \|\mathbb{S}_{\nu,k}(r)Q_{\nu,k}\|_{2\to2}
 \lesssim e^{-c((\nu k^2)^{1/3}+\nu k^2)r},\\
 \big((\nu k^2)^{1/3}+\nu k^2\big)
    \int_0^\infty\|\mathbb{S}_{\nu,k}(r)F_k\|_2^2\,dr
 \lesssim\|F_k\|_2^2 .
\end{gather*}
Differentiating \eqref{eq:ch6-integral-slow} and
\eqref{eq:ch6-integral-fast} gives
\[
 \partial_t S_k=-\lambda_{\nu,k}S_k+P_{\nu,k}(N_a,N_b)_k,\qquad
 \partial_t F_k=L_{\nu,k}F_k+Q_{\nu,k}(N_a,N_b)_k .
\]
On the slow band and on the fast complement, respectively,
\begin{align*}
 \tfrac12\partial_t\|S_k\|_2^2+\lambda_{\nu,k}\|S_k\|_2^2
   &=\Rea\langle P_{\nu,k}(N_a,N_b)_k,S_k\rangle,\\
 \tfrac12\partial_t\|F_k\|_2^2+\nu\|r_kF_k\|_2^2
   &=\Rea\langle Q_{\nu,k}(N_a,N_b)_k,F_k\rangle,
\end{align*}
where
\[
 \Rea\langle L_{\nu,k}F_k,F_k\rangle+\nu\|r_kF_k\|_2^2
 =-k\Rea\int_\R\partial_\xi\big((F_k)_2\overline{(F_k)_1}\big)\,d\xi=0 .
\]
For the semigroup integral, $\mathbb{S}_{\nu,k}(r)L_{\nu,k}F_k
=\partial_r(\mathbb{S}_{\nu,k}(r)F_k)$ gives
\begin{align*}
 &\tfrac12\partial_t\int_0^\infty\|\mathbb{S}_{\nu,k}(r)F_k\|_2^2\,dr\\
 &\quad=\tfrac12\left[\|\mathbb{S}_{\nu,k}(r)F_k\|_2^2\right]_{r=0}^{r=\infty}
 +\Rea\int_0^\infty
      \langle\mathbb{S}_{\nu,k}(r)Q_{\nu,k}(N_a,N_b)_k,
                        \mathbb{S}_{\nu,k}(r)F_k\rangle\,dr\\
 &\quad=-\tfrac12\|F_k\|_2^2
 +\Rea\int_0^\infty
      \langle\mathbb{S}_{\nu,k}(r)Q_{\nu,k}(N_a,N_b)_k,
                        \mathbb{S}_{\nu,k}(r)F_k\rangle\,dr .
\end{align*}
Thus the weight identity
\[
 \partial_t(W^2e^{2\tau(t)|k|^{2/3}})
   =2(\gamma\nu^{2/3}+\tau'(t)|k|^{2/3})W^2e^{2\tau(t)|k|^{2/3}}
\]
gives the exact modal balance
\begin{align*}
 &\left(\tfrac12\partial_t-\tau'(t)|k|^{2/3}-\gamma\nu^{2/3}\right)
 \left\{W^2e^{2\tau(t)|k|^{2/3}}
   \left[\|S_k\|_2^2+\|F_k\|_2^2\right.\right.\\
 &\qquad\qquad\left.\left.
    +\big((\nu k^2)^{1/3}+\nu k^2\big)
                \int_0^\infty\|\mathbb{S}_{\nu,k}(r)F_k\|_2^2\,dr\right]\right\}\\
 &\quad+W^2e^{2\tau(t)|k|^{2/3}}
   \left[\lambda_{\nu,k}\|S_k\|_2^2+\nu\|r_kF_k\|_2^2
      +\tfrac12\big((\nu k^2)^{1/3}+\nu k^2\big)\|F_k\|_2^2\right]\\
 &=W^2e^{2\tau(t)|k|^{2/3}}\Rea\Big[
       \langle P_{\nu,k}(N_a,N_b)_k,S_k\rangle
       +\langle Q_{\nu,k}(N_a,N_b)_k,F_k\rangle\\
 &\qquad+\big((\nu k^2)^{1/3}+\nu k^2\big)
       \int_0^\infty
        \langle\mathbb{S}_{\nu,k}(r)Q_{\nu,k}(N_a,N_b)_k,
                         \mathbb{S}_{\nu,k}(r)F_k\rangle\,dr\Big]\\
&=I_{S}+I_{F,1}+I_{F,2}.                         
\end{align*}
Since $|k|\ge1$ and $0<\nu\le1$, Theorem~\ref{main:linear} gives
\begin{align*}
 &\gamma\nu^{2/3}
 \left[\|S_k\|_2^2+\|F_k\|_2^2+
    \big((\nu k^2)^{1/3}+\nu k^2\big)
         \int_0^\infty\|\mathbb{S}_{\nu,k}(r)F_k\|_2^2\,dr\right]\\
 &\qquad\le\tfrac14\lambda_{\nu,k}\|S_k\|_2^2
      +\tfrac18\big((\nu k^2)^{1/3}+\nu k^2\big)\|F_k\|_2^2
\end{align*}
for sufficiently small $\gamma$. Summing with $|k|^{2s}$, we have 
\begin{align*}
 \tfrac12\frac{d}{dt}\mathcal E+\mathcal{CK}
 +c(\mathcal{ED}_S+\mathcal{ED}_F+\mathcal D)
 \le \sum_{k\ne0}|k|^{2s}(|I_S|+|I_{F,1}|+|I_{F,2}|),
\end{align*} 
for a uniform $c>0$, where
\begin{equation} \label{eq:gevrey-dissipation}
\begin{aligned}
 &\mathcal{ED}_S=\nu^{2/3}\||k|^{2/3}We^{\tau(t)|D_x|^{2/3}}S\|_{\mathcal H^s}^2\\
&\mathcal{ED}_F= \nu^{1/3}\||k|^{1/3}We^{\tau(t)|D_x|^{2/3}}F\|_{\mathcal H^s}^2\\
&\mathcal{D}= \nu\|r_kWe^{\tau(t)|D_x|^{2/3}}F_k\|_{\mathcal H^s}^2
\\
 &\mathcal{CK}=(-\tau'(t))\left(\||k|^{1/3}We^{\tau(t)|D_x|^{2/3}}S\|_{\mathcal H^s}^2
              +\||k|^{1/3}We^{\tau(t)|D_x|^{2/3}}F\|_{\mathcal H^s}^2\right).
\end{aligned}
\end{equation}
Here the Gevrey radius $\tau(t)$  is determined in the proof, see Corollary~\ref{cor:gevrey-nonzero} and Lemma~\ref{lem:gevrey-mean}, choose $C_s$ sufficiently large in
\begin{align}
 -\tau'(t)=C_s\big[&
 \nu^{-2/3}\|e^{\tau(t)|D_x|^{2/3}}
                   (u^{\rm fa},h^{\rm fa})\|_{\dot H_x^sL_y^\infty}^2
 +\nu^{-1/3}\|r_ke^{\tau(t)|D_x|^{2/3}}F_k\|_{\mathcal H^s}^2
 \notag\\
 &\qquad+\nu^{-1/3}\|\partial_y M\|_2^2+\nu^{-5/3}\|M\|_\infty^4\big].
 \label{eq:gevrey-radius}
\end{align}

\subsection{Nonzero-mode interactions}

Let $0<|\ell|\le |m|$, $k=\ell+m\ne0$, and take
$G_\ell^{(1)}\in\{S_\ell,F_\ell\}$, $G_m^{(2)}\in\{S_m,F_m\}$
with physical fields as in \eqref{eq:bilinear-mode-reconstruction}. In the estimates, we always assume that $0<|\ell|\le |m|$. 
For $\tau(t)\ge\tau(0)/2$, we have
\begin{align*}
 |k|&\le 2|m|,\\
 |k|<|m|/4&\quad\Longrightarrow\quad
 |\ell|^{2/3}+|m|^{2/3}-|k|^{2/3}\gtrsim |m|^{2/3},\\
 |k|^s e^{\tau(t)|k|^{2/3}}
       \left(1+\frac{|m|}{|k|}\right)
 &\lesssim_{s,\tau(0)} |m|^s e^{\tau(t)|\ell|^{2/3}}
                                    e^{\tau(t)|m|^{2/3}} .
\end{align*}

By \eqref{eq:slow-component-dissipation} and
\eqref{spectral:physical-bound},
\begin{equation}\label{eq:gevrey-profile}
 \|r_kS_k\|_2\lesssim\nu^{-1/6}|k|^{2/3}\|S_k\|_2,
 \qquad
 \|(u_k^{\rm sl},h_k^{\rm sl})\|_\infty
       \lesssim |k|^{1/2}\|S_k\|_2 .
\end{equation}
In addition, \eqref{eq:biot} gives
$\|(u_k^y,h_k^y)\|_\infty\lesssim |k|^{1/2}\|G_k\|_2$. In
particular, Cauchy--Schwarz in the low mode gives
\begin{align*}
 &\sum_{\ell\ne0}e^{\tau(t)|\ell|^{2/3}}
 \left(\|(u_\ell^{\rm sl},h_\ell^{\rm sl})\|_\infty
       +\nu^{1/6}\|r_\ell S_\ell\|_2+|\ell|^{1/2}\|F_\ell\|_2\right)\\
 &\qquad\lesssim_s\|We^{\tau(t)|D_x|^{2/3}}S\|_{\mathcal H^s}
                  +\|We^{\tau(t)|D_x|^{2/3}}F\|_{\mathcal H^s},\\
 &\sum_{\ell\ne0}e^{\tau(t)|\ell|^{2/3}}
             \|(u_\ell^{\rm fa},h_\ell^{\rm fa})\|_\infty
  \lesssim_s \|e^{\tau(t)|D_x|^{2/3}}(u^{\rm fa},h^{\rm fa})\|
                              _{\dot H_x^sL_y^\infty},\\
 &\sum_{\ell\ne0}e^{\tau(t)|\ell|^{2/3}}\|r_\ell F_\ell\|_2
  \lesssim_s \|r_ke^{\tau(t)|D_x|^{2/3}} F_k\|_{\mathcal H^s}.
\end{align*}

Recall \eqref{eq:normalized-slow-coefficient}, which gives
\[
 \langle P_{\nu,k}(N_a,N_b)_k,S_k\rangle
 =\frac{\overline{c_k}}{\langle\Psi_k,\Psi_k^*\rangle}
                  \langle(N_a,N_b)_k,\Psi_k^*\rangle .
\]
By $\ii\ell u_\ell^{(1),x}+\partial_yu_\ell^{(1),y}=0$,
\[
 (\ii m u_\ell^{(1),x}+u_\ell^{(1),y}\partial_y)u_m^{(2)}
  =\ii k(u_m^{(2)}u_\ell^{(1),x})
    +\partial_y(u_m^{(2)}u_\ell^{(1),y}).
\]
The adjoint field is solenoidal, so
\begin{align*}
 &\left\langle
 \mathbb P_k\big[(\ii m u_\ell^{(1),x}
                      + u_\ell^{(1),y}\partial_y)u_m^{(2)}\big],
 \mathcal F_\xi^{-1}\left[
         \frac{\ii(\xi,-k)^{\mathsf T}}{r_k}(\Psi_k^*)_1\right]
             \right\rangle_{L_y^2}\\
 &\quad=-\left\langle
       u_m^{(2)}\otimes u_\ell^{(1)},
       (\ii k,\partial_y)\mathcal F_\xi^{-1}\left[
         \frac{\ii(\xi,-k)^{\mathsf T}}{r_k}(\Psi_k^*)_1\right]
             \right\rangle_{L_y^2}.
\end{align*}
Applying the same identity to the magnetic terms,
Lemma~\ref{spectral:physical-gradient} and $|c_k|=\|S_k\|_2$ give
\begin{equation}
 \big|\langle P_{\nu,k}
       (N_a,N_b)_k(G_\ell^{(1)},G_m^{(2)}),S_k\rangle\big|
 \lesssim |k|^{1/2}\|S_k\|_2\,
         \|(u_\ell^{(1)},h_\ell^{(1)})\|_\infty
         \|(u_m^{(2)},h_m^{(2)})\|_\infty .
 \label{eq:gevrey-adjoint-pairing}
\end{equation}
The fast mode satisfies
\begin{align*}
 \|(u_m^{\rm fa},h_m^{\rm fa})\|_\infty
 &\lesssim\|F_m\|_2^{1/2}\|r_mF_m\|_2^{1/2}\\
 &\lesssim \nu^{-1/3}|m|^{-1/6}
       \big((\nu m^2)^{1/3}\|F_m\|_2^2
                          +\nu\|r_mF_m\|_2^2\big)^{1/2}.
\end{align*}

\begin{lemma}
It holds that
\label{lem:gevrey-ss-projection}
\begin{align*}
 &\big|\langle P_{\nu,k}(N_a,N_b)_k(S_\ell,S_m),S_k\rangle\big|
 +\big|\langle P_{\nu,k}(N_a,N_b)_k(S_m,S_\ell),S_k\rangle\big|\\
 &\qquad\lesssim \nu^{-2/3}|\ell|^{1/2}\|S_\ell\|_2
       \big((\nu m^2)^{1/3}\|S_m\|_2\big)
       \big((\nu k^2)^{1/3}\|S_k\|_2\big).
\end{align*}
\end{lemma}

\begin{proof}
By \eqref{eq:gevrey-adjoint-pairing} and
\eqref{eq:gevrey-profile}, the coefficient of
$\|S_\ell\|_2\|S_m\|_2\|S_k\|_2$ is at most
$C|\ell|^{1/2}|m|^{1/2}|k|^{1/2}$. Since
\[
 |m|^{1/2}|k|^{1/2}
 \le |m|^{2/3}|k|^{2/3}
 =\nu^{-2/3}(\nu m^2)^{1/3}(\nu k^2)^{1/3},
\]
which gives the bound.
\end{proof}

\begin{lemma}
It holds that
\label{lem:gevrey-sg-projection}
\begin{align*}
 &\big|\langle P_{\nu,k}(N_a,N_b)_k(S_\ell,F_m),S_k\rangle\big|
 + \big|\langle P_{\nu,k}(N_a,N_b)_k(F_m,S_\ell),S_k\rangle\big|\\
 &\qquad\lesssim \nu^{-2/3}|\ell|^{1/2}\|S_\ell\|_2
       \big((\nu m^2)^{1/3}\|F_m\|_2^2+\nu\|r_mF_m\|_2^2\big)^{1/2}
       \big((\nu k^2)^{1/3}\|S_k\|_2\big).
\end{align*}
\end{lemma}

\begin{proof}
Apply \eqref{eq:gevrey-adjoint-pairing} in both orders, using the
slow profile bound at $\ell$ and the fast interpolation bound at $m$. We have
\begin{align*}
&\big|\langle P_{\nu,k}(N_a,N_b)_k(S_\ell,F_m),S_k\rangle\big|
 + \big|\langle P_{\nu,k}(N_a,N_b)_k(F_m,S_\ell),S_k\rangle\big|\\
 &\lesssim |k|^{1/2}\|S_k\|_2\|(u^{\rm fa}_{m},h^{\rm fa}_m)\|_{\infty}
             \|(u_\ell^{\rm sl},h_\ell^{\rm sl})\|_{\infty}\\
 &\lesssim |k|^{1/2}\|S_k\|_2\|F_{m}\|_2^{1/2}\|r_mF_m\|_2^{1/2}|\ell|^{1/2}\|S_{\ell}\|_2\\
 &\lesssim \nu^{-2/3}\frac{|m|^{-1/6}|k|^{1/2}|\ell|^{1/2}}{|k|^{2/3}}(\nu |k|^2)^{1/3}\|S_k\|_2((\nu m^2)^{1/3}\|F_{m}\|_2^2)^{1/4}(\nu\|r_mF_m\|_2^2)^{1/4}\|S_{\ell}\|_2
\end{align*}
The coefficient left with $\|S_k\|_2$ satisfies
\[
 \nu^{-1/3}|k|^{1/2}|m|^{-1/6}
 \lesssim\nu^{-1/3}|k|^{1/3}
 \le\nu^{-2/3}(\nu k^2)^{1/3}.
\]
\end{proof}

\begin{lemma}
It holds that
\label{lem:gevrey-gs-projection}
\begin{align*}
 &\big|\langle P_{\nu,k}(N_a,N_b)_k(F_\ell,S_m),S_k\rangle\big|
 + \big|\langle P_{\nu,k}(N_a,N_b)_k(S_m,F_\ell),S_k\rangle\big|\\
 &\qquad\lesssim\nu^{-1/3}\|(u_\ell^{\rm fa},h_\ell^{\rm fa})\|_\infty
       \big((\nu m^2)^{1/3}\|S_m\|_2\big)|k|^{1/3}\|S_k\|_2 .
\end{align*}
\end{lemma}

\begin{proof}
By \eqref{eq:gevrey-adjoint-pairing}, the slow profile bound
in Lemma~\ref{spectral:physical}, and $|k|\le 2|m|$,
\begin{align*}
 &\big|\langle P_{\nu,k}(N_a,N_b)_k(F_\ell,S_m),S_k\rangle\big|
  +\big|\langle P_{\nu,k}(N_a,N_b)_k(S_m,F_\ell),S_k\rangle\big|\\
 &\lesssim |k|^{1/2}\|S_k\|_2
     \|(u_\ell^{\rm fa},h_\ell^{\rm fa})\|_\infty
     \|(u_m^{\rm sl},h_m^{\rm sl})\|_\infty\\
 &\lesssim |k|^{1/2}|m|^{1/2}\|S_k\|_2
     \|(u_\ell^{\rm fa},h_\ell^{\rm fa})\|_\infty\|S_m\|_2\\
 &\lesssim \nu^{-1/3}\|(u_\ell^{\rm fa},h_\ell^{\rm fa})\|_\infty
     \big((\nu m^2)^{1/3}\|S_m\|_2\big)|k|^{1/3}\|S_k\|_2 .
\end{align*}
\end{proof}

\begin{lemma}
It holds that
\label{lem:gevrey-gg-projection}
\begin{align*}
 &\big|\langle P_{\nu,k}(N_a,N_b)_k(F_\ell,F_m),S_k\rangle\big|
 + \big|\langle P_{\nu,k}(N_a,N_b)_k(F_m,F_\ell),S_k\rangle\big|\\
 &\qquad\lesssim\nu^{-1/3}\|(u_\ell^{\rm fa},h_\ell^{\rm fa})\|_\infty
       \big((\nu m^2)^{1/3}\|F_m\|_2^2+\nu\|r_mF_m\|_2^2\big)^{1/2}
       |k|^{1/3}\|S_k\|_2 .
\end{align*}
\end{lemma}

\begin{proof}
By \eqref{eq:gevrey-adjoint-pairing} and fast interpolation,
\begin{align*}
 &\big|\langle P_{\nu,k}(N_a,N_b)_k(F_\ell,F_m),S_k\rangle\big|
  +\big|\langle P_{\nu,k}(N_a,N_b)_k(F_m,F_\ell),S_k\rangle\big|\\
 &\lesssim |k|^{1/2}\|S_k\|_2
     \|(u_\ell^{\rm fa},h_\ell^{\rm fa})\|_\infty
     \|(u_m^{\rm fa},h_m^{\rm fa})\|_\infty\\
 &\lesssim |k|^{1/2}\|S_k\|_2
     \|(u_\ell^{\rm fa},h_\ell^{\rm fa})\|_\infty
     \|F_m\|_2^{1/2}\|r_mF_m\|_2^{1/2}\\
 &=\nu^{-1/3}|k|^{1/2}|m|^{-1/6}
     \|S_k\|_2\|(u_\ell^{\rm fa},h_\ell^{\rm fa})\|_\infty\\
 &\qquad{}\times
      \big((\nu m^2)^{1/3}\|F_m\|_2^2\big)^{1/4}
      \big(\nu\|r_mF_m\|_2^2\big)^{1/4}\\
 &\lesssim \nu^{-1/3}\|(u_\ell^{\rm fa},h_\ell^{\rm fa})\|_\infty
     \big((\nu m^2)^{1/3}\|F_m\|_2^2+\nu\|r_mF_m\|_2^2\big)^{1/2}
     |k|^{1/3}\|S_k\|_2 .
\end{align*}
The last line uses $|k|^{1/2}|m|^{-1/6}\lesssim |k|^{1/3}$.
\end{proof}

By $Q_{\nu,k}F_k=F_k$ and Cauchy--Schwarz,
\begin{align*}
 &\big|\Rea\langle Q_{\nu,k}(N_a,N_b)_k(G,G),F_k\rangle\big|
 \le \|Q_{\nu,k}\|_{2\to2}\|(N_a,N_b)_k(G,G)\|_2\|F_k\|_2,\\
 &\big((\nu k^2)^{1/3}+\nu k^2\big)
 \left|\Rea\int_0^\infty
    \big\langle\mathbb S_{\nu,k}(r)Q_{\nu,k}(N_a,N_b)_k(G,G),
                   \mathbb S_{\nu,k}(r)F_k\big\rangle\,dr\right|\\
 &\quad\le \|(N_a,N_b)_k(G,G)\|_2\|F_k\|_2
 \big((\nu k^2)^{1/3}+\nu k^2\big)
 \int_0^\infty\|\mathbb S_{\nu,k}(r)Q_{\nu,k}\|_{2\to2}^{\,2}\,dr .
\end{align*}
Theorem~\ref{main:linear} and the heat bound give
\[
 \|Q_{\nu,k}\|_{2\to2}
 +\big((\nu k^2)^{1/3}+\nu k^2\big)
    \int_0^\infty\|\mathbb S_{\nu,k}(r)Q_{\nu,k}\|_{2\to2}^{\,2}\,dr
 \lesssim 1.
\]
Therefore, we obtain that
\begin{equation}\label{eq:gevrey-fast-forcing}
\sum_{k\ne0}|k|^{2s}\bigl(|I_{F,1}|+|I_{F,2}|\bigr)
\leq 
 C\sum_{k\ne0}|k|^{2s}W^2e^{2\tau(t)|k|^{2/3}}
             \|(N_a,N_b)_k(G,G)\|_{L_\xi^2}\|F_k\|_2 .
\end{equation}

Lemma~\ref{lem:forcing-equivalence} and the Leray contraction
\eqref{eq:Leray-orthogonal} reduce the norm in
\eqref{eq:gevrey-fast-forcing} to the physical products in
\eqref{eq:physical-bilinear-extension}. Ordering the two frequencies
by $0<|\ell|\le |m|$ and using \eqref{eq:biot}, we obtain
\begin{align}
 &\|(N_a,N_b)_k(G,G)\|_{L_\xi^2}
 \approx  \|(\mathcal N_k^u(G,G),\mathcal N_k^h(G,G))\|_{L_y^2}\notag\\
 &\leq C \sum_{\substack{\ell+m=k\\0<|\ell|\le|m|}}
 \Big(
   |m|\|(u_\ell,h_\ell)\|_{L_y^\infty}\|G_m\|_2
  +|\ell|^{1/2}\|G_\ell\|_2\|r_mG_m\|_2\notag\\
 &\qquad\qquad 
  +|m|^{1/2}\|G_m\|_2\|r_\ell G_\ell\|_2
 \Big).
 \label{eq:gevrey-nonlinear-L2}
\end{align}
The first summand is the horizontal part of the four interactions
that talk to fast. The last two are their vertical parts, with
the vertical field in $L_y^\infty$ and the differentiated field
in $L_y^2$.

\begin{lemma}\label{lem:gevrey-fast-horizontal}
Let $\kappa>0$ and $\tau(t)\ge\tau(0)/2$. For a sufficiently large
constant in \eqref{eq:gevrey-radius},
\begin{align}
 &\sum_{k\ne0}|k|^{2s}W^2e^{2\tau(t)|k|^{2/3}}\|F_k\|_2
    \sum_{\substack{\ell+m=k\\0<|\ell|\le|m|}}
 \left(\begin{aligned}
   &|m|\|(u_\ell,h_\ell)\|_{L_y^\infty}\|G_m\|_2
     +|\ell|^{1/2}\|G_\ell\|_2\|r_mG_m\|_2\\[-1mm]
   &{}+|m|^{1/2}\|G_m\|_2\|r_\ell G_\ell\|_2
 \end{aligned}\right)\notag\\
 &\quad\le
  \Big[\kappa+C_s\nu^{-2/3}
   \big(\|We^{\tau(t)|D_x|^{2/3}}S\|_{\mathcal H^s}
       +\|We^{\tau(t)|D_x|^{2/3}}F\|_{\mathcal H^s}\big)\Big]\notag\\
 &\qquad{}\times(\mathcal{ED}_S+\mathcal{ED}_F+\mathcal D)+\tfrac1{12}\mathcal{CK}.
 \label{eq:gevrey-fast-horizontal}
\end{align}
\end{lemma}

\begin{proof}
Use \eqref{eq:gevrey-profile} and
\begin{equation}\label{eq:gevrey-fast-dissipation-comparison}
 (\nu j^2)^{2/3}\le(\nu j^2)^{1/3}+\nu j^2,\qquad
 \big((\nu j^2)^{1/3}\|F_j\|_2\big)^2
 \le(\nu j^2)^{1/3}\|F_j\|_2^2+\nu\|r_jF_j\|_2^2.
\end{equation}
All sums below carry the weights in \eqref{eq:gevrey-fast-horizontal}.
The Gevrey weight inequality at the start of this subsection absorbs
$1+|m|/|k|$ and its powers of order at most one. Use $\ell^1$ at
$\ell$ and $\ell^2$ at $m,k$.

\medskip
\noindent\textit{Horizontal derivatives.}
The horizontal bound in \eqref{eq:gevrey-nonlinear-L2}
includes both orders, since the multiplier is bounded by $|m|$
and the field at $\ell$ is placed in $L_y^\infty$.

\emph{Slow--slow talks to fast.}
\begin{align*}
 &|m|\|(u_\ell^{\rm sl},h_\ell^{\rm sl})\|_\infty\|S_m\|_2\|F_k\|_2\\
 &\quad\lesssim\nu^{-2/3}\left(1+\frac{|m|}{|k|}\right)
    |\ell|^{1/2}\|S_\ell\|_2
    \big((\nu m^2)^{1/3}\|S_m\|_2\big)
    \big((\nu k^2)^{1/3}\|F_k\|_2\big).
\\
\shortintertext{\emph{Slow--fast talks to fast.}}
 &|m|\|(u_\ell^{\rm sl},h_\ell^{\rm sl})\|_\infty\|F_m\|_2\|F_k\|_2\\
 &\quad\lesssim\nu^{-2/3}\left(1+\frac{|m|}{|k|}\right)
    |\ell|^{1/2}\|S_\ell\|_2
    \big((\nu m^2)^{1/3}\|F_m\|_2\big)
    \big((\nu k^2)^{1/3}\|F_k\|_2\big).
\\
\shortintertext{\emph{Fast--slow talks to fast.}}
 &|m|\|(u_\ell^{\rm fa},h_\ell^{\rm fa})\|_\infty\|S_m\|_2\|F_k\|_2\\
 &\quad=\nu^{-1/3}\left(\frac{|m|}{|k|}\right)^{2/3}
    \|(u_\ell^{\rm fa},h_\ell^{\rm fa})\|_\infty
    |m|^{1/3}\|S_m\|_2\big((\nu k^2)^{1/3}\|F_k\|_2\big).
\\
\shortintertext{\emph{Fast--fast talks to fast.}}
 &|m|\|(u_\ell^{\rm fa},h_\ell^{\rm fa})\|_\infty\|F_m\|_2\|F_k\|_2\\
 &\quad=\nu^{-1/3}\left(\frac{|m|}{|k|}\right)^{2/3}
    \|(u_\ell^{\rm fa},h_\ell^{\rm fa})\|_\infty
    |m|^{1/3}\|F_m\|_2\big((\nu k^2)^{1/3}\|F_k\|_2\big).
\end{align*}
The first two sums are bounded by
\[
 C_s\nu^{-2/3}\|We^{\tau(t)|D_x|^{2/3}}S\|_{\mathcal H^s}
          (\mathcal{ED}_S+\mathcal{ED}_F+\mathcal D).
\]
The last two leave $|m|^{1/3}$ on the higher mode. Their sum is bounded by
\begin{align*}
 &C_s\nu^{-1/3}
 \|e^{\tau(t)|D_x|^{2/3}}(u^{\rm fa},h^{\rm fa})\|_{\dot H_x^sL_y^\infty}
 (\mathcal{ED}_F+\mathcal D)^{1/2}\\
 &\qquad{}\times\big(
 \||k|^{1/3}We^{\tau(t)|D_x|^{2/3}}S\|_{\mathcal H^s}
 +\||k|^{1/3}We^{\tau(t)|D_x|^{2/3}}F\|_{\mathcal H^s}\big)\\
 &\quad\le \tfrac{\kappa}{2}(\mathcal{ED}_F+\mathcal D)
  +C_{s,\kappa}\nu^{-2/3}
       \|e^{\tau(t)|D_x|^{2/3}}(u^{\rm fa},h^{\rm fa})\|_{\dot H_x^sL_y^\infty}^2\\
 &\qquad{}\times\big(
 \||k|^{1/3}We^{\tau(t)|D_x|^{2/3}}S\|_{\mathcal H^s}^2
 +\||k|^{1/3}We^{\tau(t)|D_x|^{2/3}}F\|_{\mathcal H^s}^2\big)\\
 &\quad\le \tfrac{\kappa}{2}(\mathcal{ED}_F+\mathcal D)
                  +\tfrac1{24}\mathcal{CK}.
\end{align*}
The squared horizontal factor is $|m|^{2/3}$, and the last line uses
\eqref{eq:gevrey-radius}.

\medskip
\noindent\textit{Vertical derivatives.}
The two lines of each pair below correspond to differentiation
at $m$ and at $\ell$, respectively.

\emph{Slow--slow talks to fast.}
\begin{align*}
  |\ell|^{1/2}\|S_\ell\|_2\|r_mS_m\|_2\|F_k\|_2
 &\lesssim\nu^{-2/3}|\ell|^{1/2}\|S_\ell\|_2
    \big((\nu m^2)^{1/3}\|S_m\|_2\big)
    \big((\nu k^2)^{1/6}\|F_k\|_2\big),\\
  |m|^{1/2}\|r_\ell S_\ell\|_2\|S_m\|_2\|F_k\|_2
 &\lesssim \nu^{-2/3}|\ell|^{2/3}\|S_\ell\|_2
    \big((\nu m^2)^{1/3}\|S_m\|_2\big)
    \big((\nu k^2)^{1/6}\|F_k\|_2\big).
\\
\shortintertext{\emph{Slow--fast talks to fast.}}
  |\ell|^{1/2}\|S_\ell\|_2\|r_mF_m\|_2\|F_k\|_2
 &\lesssim\nu^{-2/3}|\ell|^{1/2}\|S_\ell\|_2
    \big(\sqrt\nu\|r_mF_m\|_2\big)
    \big((\nu k^2)^{1/6}\|F_k\|_2\big),\\
  |m|^{1/2}\|r_\ell S_\ell\|_2\|F_m\|_2\|F_k\|_2
 &\lesssim \nu^{-2/3}|\ell|^{2/3}\|S_\ell\|_2
    \big((\nu m^2)^{1/3}\|F_m\|_2\big)
    \big((\nu k^2)^{1/6}\|F_k\|_2\big).
\\
\shortintertext{\emph{Fast--slow talks to fast.}}
  |\ell|^{1/2}\|F_\ell\|_2\|r_mS_m\|_2\|F_k\|_2
 &\lesssim\nu^{-2/3}|\ell|^{1/2}\|F_\ell\|_2
    \big((\nu m^2)^{1/3}\|S_m\|_2\big)
    \big((\nu k^2)^{1/6}\|F_k\|_2\big),\\
  |m|^{1/2}\|r_\ell F_\ell\|_2\|S_m\|_2\|F_k\|_2
 &\lesssim \nu^{-1/6}\left(\frac{|m|}{|k|}\right)^{1/3}
     \|r_\ell F_\ell\|_2 |m|^{1/6}\|S_m\|_2
     \big((\nu k^2)^{1/6}\|F_k\|_2\big).
\\
\shortintertext{\emph{Fast--fast talks to fast.}}
  |\ell|^{1/2}\|F_\ell\|_2\|r_mF_m\|_2\|F_k\|_2
 &\lesssim\nu^{-2/3}|\ell|^{1/2}\|F_\ell\|_2
    \big(\sqrt\nu\|r_mF_m\|_2\big)
    \big((\nu k^2)^{1/6}\|F_k\|_2\big),\\
  |m|^{1/2}\|r_\ell F_\ell\|_2\|F_m\|_2\|F_k\|_2
 &\lesssim \nu^{-1/6}\left(\frac{|m|}{|k|}\right)^{1/3}
     \|r_\ell F_\ell\|_2 |m|^{1/6}\|F_m\|_2
     \big((\nu k^2)^{1/6}\|F_k\|_2\big).
\end{align*}
The terms with a derivative at $m$, and those with a derivative
on $S_\ell$, are bounded after summation by
\[
 C_s\nu^{-2/3}
 \big(\|We^{\tau(t)|D_x|^{2/3}}S\|_{\mathcal H^s}
     +\|We^{\tau(t)|D_x|^{2/3}}F\|_{\mathcal H^s}\big)
 (\mathcal{ED}_S+\mathcal{ED}_F+\mathcal D).
\]
For the two terms with a derivative on $F_\ell$, use
$|k|^{1/6}\le |k|^{1/3}$ after convolution. Their sum is bounded by
\begin{align*}
 &C_s\nu^{-1/6}
     \|r_ke^{\tau(t)|D_x|^{2/3}}F_k\|_{\mathcal H^s}\mathcal{ED}_F^{1/2}\\
 &\qquad{}\times\big(
 \||k|^{1/3}We^{\tau(t)|D_x|^{2/3}}S\|_{\mathcal H^s}
 +\||k|^{1/3}We^{\tau(t)|D_x|^{2/3}}F\|_{\mathcal H^s}\big)\\
 &\quad\le\tfrac{\kappa}{2}\mathcal{ED}_F+
     C_{s,\kappa}\nu^{-1/3}\|r_ke^{\tau(t)|D_x|^{2/3}}F_k\|_{\mathcal H^s}^2\\
 &\qquad{}\times\big(
 \||k|^{1/3}We^{\tau(t)|D_x|^{2/3}}S\|_{\mathcal H^s}^2
 +\||k|^{1/3}We^{\tau(t)|D_x|^{2/3}}F\|_{\mathcal H^s}^2\big)\\
 &\quad\le\tfrac{\kappa}{2}\mathcal{ED}_F+\tfrac1{24}\mathcal{CK}.
\end{align*}
Adding the horizontal and vertical bounds gives \eqref{eq:gevrey-fast-horizontal}.
\end{proof}

\begin{corollary}[Nonzero-mode energy estimate]\label{cor:gevrey-nonzero}
For $\kappa>0$ and $\tau(t)\ge\tau(0)/2$, take the constant in
\eqref{eq:gevrey-radius} sufficiently large. Then
\begin{align*}
 &2\sum_{k\ne0}|k|^{2s}W^2e^{2\tau(t)|k|^{2/3}}
 \Bigl(
 \big|\Rea\langle P_{\nu,k}(N_a,N_b)_k(G,G),S_k\rangle\big|\\
 &\qquad+\big|\Rea\langle Q_{\nu,k}(N_a,N_b)_k(G,G),F_k\rangle\big|\\
 &\qquad+\big((\nu k^2)^{1/3}+\nu k^2\big)\Bigl|\Rea\int_0^\infty
       \big\langle \mathbb{S}_{\nu,k}(r)Q_{\nu,k}(N_a,N_b)_k(G,G),
                     \mathbb{S}_{\nu,k}(r)F_k\big\rangle\,dr
       \Bigr|\Bigr)\\
 &\le
  \Big[\kappa+C_s\nu^{-2/3}
   \big(\|We^{\tau(t)|D_x|^{2/3}}S\|_{\mathcal H^s}
       +\|We^{\tau(t)|D_x|^{2/3}}F\|_{\mathcal H^s}\big)\Big]\\
 &\qquad{}\times(\mathcal{ED}_S+\mathcal{ED}_F+\mathcal D)
              +\tfrac14\mathcal{CK}.
\end{align*}
\end{corollary}

\begin{proof}
For the interactions that talk to fast, insert \eqref{eq:gevrey-nonlinear-L2}
into \eqref{eq:gevrey-fast-forcing} and apply
Lemma~\ref{lem:gevrey-fast-horizontal}. Choose its Young parameter
and the constant in \eqref{eq:gevrey-radius} to account for the
prefactor in \eqref{eq:gevrey-fast-forcing}. This gives
$\kappa/2$ times $\mathcal{ED}_F+\mathcal D$ for the Young terms
and at most $\mathcal{CK}/8$ from the radius.
For the interactions that talk to slow, insert the Gevrey weights in
Lemmas~\ref{lem:gevrey-ss-projection}--\ref{lem:gevrey-gg-projection}
and sum by convolution. The first two bounds give
\[
 C_s\nu^{-2/3}\big(
       \|We^{\tau(t)|D_x|^{2/3}}S\|_{\mathcal H^s}
       +\|We^{\tau(t)|D_x|^{2/3}}F\|_{\mathcal H^s}\big)
       (\mathcal{ED}_S+\mathcal{ED}_F+\mathcal D).
\]
For the other two, Young's inequality gives
$\tfrac{\kappa}{2}(\mathcal{ED}_S+\mathcal{ED}_F+\mathcal D)$ plus
\begin{align*}
 &C_{s,\kappa}\nu^{-2/3}
    \|e^{\tau(t)|D_x|^{2/3}}(u^{\rm fa},h^{\rm fa})\|
       _{\dot H_x^sL_y^\infty}^2
    \||k|^{1/3}We^{\tau(t)|D_x|^{2/3}}S\|_{\mathcal H^s}^2
    \le \frac18\mathcal{CK}
\end{align*}
by \eqref{eq:gevrey-radius}.
\end{proof}

\subsection{Zero-mode interactions and the determination of \texorpdfstring{$\tau(t)$}{tau(t)}}

\begin{lemma}\label{lem:gevrey-mean}
For every $\kappa>0$, the sum of the absolute real energy terms from
$(N_a,N_b)(M,G)+(N_a,N_b)(G,M)$ is bounded by
\[
 \kappa(\mathcal{ED}_S+\mathcal{ED}_F+\mathcal D)
       +\tfrac14\mathcal{CK}
\]
with a sufficiently large constant in \eqref{eq:gevrey-radius}.
Moreover,
\begin{align}
 \|M\|_{Z_2}
 &\lesssim_s \|M^{\rm in}\|_2+
 \nu^{-2/3}\|We^{\tau(t)|D_x|^{2/3}}G\|_{L_t^\infty\mathcal H^s}
 \left(\int_0^T(\mathcal{ED}_S+\mathcal{ED}_F)\,dt\right)^{1/2}.
 \label{eq:gevrey-mean-energy}
\end{align}
\end{lemma}

\begin{proof}
\emph{Interactions with a fast factor.}
For $(G_k^{(1)},G_k^{(2)})\in\{(S_k,F_k),(F_k,S_k),(F_k,F_k)\}$,
\eqref{eq:physical-N-0n}--\eqref{eq:physical-N-n0},
the Leray contraction, and \eqref{eq:biot} give
\begin{align*}
 \|(N_a,N_b)_k(M,G^{(1)})\|_2\,\|G_k^{(2)}\|_2
 &\lesssim |k|\|M\|_\infty\|G_k^{(1)}\|_2\|G_k^{(2)}\|_2,\\
 \|(N_a,N_b)_k(G^{(1)},M)\|_2\,\|G_k^{(2)}\|_2
 &\lesssim |k|^{1/2}\|\partial_yM\|_2
                         \|G_k^{(1)}\|_2\|G_k^{(2)}\|_2.
\end{align*}
The projected energy terms obey these bounds up to constants since
\[
 \|P_{\nu,k}\|_{2\to2}+\|Q_{\nu,k}\|_{2\to2}
 +\big((\nu k^2)^{1/3}+\nu k^2\big)
   \int_0^\infty\|\mathbb{S}_{\nu,k}(r)Q_{\nu,k}\|_{2\to2}^{\,2}\,dr
 \lesssim 1 .
\]
For horizontal transport, Young's inequality gives
\begin{equation}\label{eq:gevrey-horizontal-young}
 |k|xz\le\kappa(\nu k^2)^{2/3}z^2+
       C_\kappa\nu^{-2/3}|k|^{2/3}x^2,
 \qquad x,z\ge0 .
\end{equation}
With $z=\|F_k\|_2$ and $x=\|S_k\|_2$ or $\|F_k\|_2$, this gives
\begin{align*}
 \|M\|_\infty\le\kappa\sqrt{\nu}
 &\quad\Longrightarrow\quad
 |k|\|M\|_\infty xz
 \le \tfrac{\kappa}{2}\big((\nu k^2)^{2/3}x^2+
                                      (\nu k^2)^{1/3}z^2\big),\\
 \|M\|_\infty>\kappa\sqrt{\nu}
 &\quad\Longrightarrow\quad
 |k|\|M\|_\infty xz
 \le \kappa(\nu k^2)^{2/3}z^2
       +C_\kappa\nu^{-5/3}\|M\|_\infty^4 |k|^{2/3}x^2 ,
\end{align*}
The last estimate applies \eqref{eq:gevrey-horizontal-young} with
$\|M\|_\infty x$ in place of $x$, using
\[
 \nu^{-2/3}\|M\|_\infty^2\le\kappa^{-2}\nu^{-5/3}\|M\|_\infty^4 .
\]
For the vertical derivative, Young's inequality gives
\begin{equation}\label{eq:gevrey-vertical-young}
 |k|^{1/2}xz\le\kappa(\nu k^2)^{1/3}z^2+
        C_\kappa\nu^{-1/3}|k|^{1/3}x^2,
 \qquad x,z\ge0 .
\end{equation}
Apply \eqref{eq:gevrey-vertical-young} with $\|\partial_yM\|_2x$
in place of $x$. The dissipative terms are controlled by
\eqref{eq:gevrey-fast-dissipation-comparison} for a fast factor,
and $|k|^{1/3}\le |k|^{2/3}$ controls the CK terms.

\emph{Zero-mode interactions in the slow equation.}
On the support of $P_{\nu,k}$, the physical adjoint field associated
with $c_k\Psi_k^*$ is $(-u_k^{\rm sl},h_k^{\rm sl})$. The real, odd
velocity profile and the real, even magnetic profile in
\eqref{eq:normalized-slow-coefficient} give
\[
 u_k^{x,\rm sl},\ h_k^{y,\rm sl}\in\ii c_k\mathbb R,
 \qquad
 u_k^{y,\rm sl},\ h_k^{x,\rm sl}\in c_k\mathbb R
 \qquad (y\in\mathbb R).
\]
The profile normalization gives
\[
 \langle\Psi_k,\Psi_k^*\rangle
 =1-2\|(\Psi_k)_1\|_2^2\gtrsim 1
\]
by \eqref{eq:slow-component-dissipation} and the choice of the slow band.
By \eqref{eq:normalized-slow-coefficient},
\eqref{eq:physical-N-0n}--\eqref{eq:physical-N-n0}, and
Lemma~\ref{lem:forcing-equivalence}, the two slow-equation terms are
\begin{align*}
 &\langle\Psi_k,\Psi_k^*\rangle
     \Rea\langle P_{\nu,k}(N_a,N_b)_k(M,S),S_k\rangle\\
 &\quad= \Rea\int_\R \ii k u_0^x
        \big(|u_k^{\rm sl}|^2-|h_k^{\rm sl}|^2\big)\,dy
        +\Rea\int_\R \ii k h_0^x
        \big(u_k^{\rm sl}\cdot\overline{h_k^{\rm sl}}
            -h_k^{\rm sl}\cdot\overline{u_k^{\rm sl}}\big)\,dy,\\
 &\langle\Psi_k,\Psi_k^*\rangle
     \Rea\langle P_{\nu,k}(N_a,N_b)_k(S,M),S_k\rangle\\
 &\quad= \Rea\int_\R \partial_yu_0^x
      \big(u_k^{y,\rm sl}\overline{u_k^{x,\rm sl}}
         +h_k^{y,\rm sl}\overline{h_k^{x,\rm sl}}\big)\,dy
         -\Rea\int_\R \partial_yh_0^x
      \big(h_k^{y,\rm sl}\overline{u_k^{x,\rm sl}}
         +u_k^{y,\rm sl}\overline{h_k^{x,\rm sl}}\big)\,dy .
\end{align*}
The $u_0^x$ integrals have zero real part. By
\eqref{eq:slow-component-dissipation} and \eqref{eq:gevrey-profile},
\begin{align*}
 \big|\Rea\langle P_{\nu,k}(N_a,N_b)_k(M,S),S_k\rangle\big|
 &\lesssim |k|\|h_0^x\|_\infty\|u_k^{\rm sl}\|_2\|h_k^{\rm sl}\|_2\\
 &\lesssim \nu^{1/6}|k|^{4/3}\|M\|_\infty\|S_k\|_2^2,\\
 \big|\Rea\langle P_{\nu,k}(N_a,N_b)_k(S,M),S_k\rangle\big|
 &\lesssim \|\partial_y h_0^x\|_2
                      \|u_k^{\rm sl}\|_2\|h_k^{\rm sl}\|_\infty\\
 &\lesssim \nu^{1/6}|k|^{5/6}\|\partial_y M\|_2\|S_k\|_2^2 .
\end{align*}
On the slow band $|k|\lesssim \nu^{-1/2}$, using
\eqref{eq:gevrey-vertical-young} with $x=\|\partial_y M\|_2$ and
$z=(\nu k^2)^{1/6}$ in the last estimate gives
\begin{align*}
 \|M\|_\infty\le\kappa\sqrt{\nu}
 &\quad\Longrightarrow\quad
 \nu^{1/6}|k|^{4/3}\|M\|_\infty\le\kappa(\nu k^2)^{2/3},\\
 \|M\|_\infty>\kappa\sqrt{\nu}
 &\quad\Longrightarrow\quad
 \nu^{1/6}|k|^{4/3}\|M\|_\infty
 \lesssim \nu^{-1/6}|k|^{2/3}\|M\|_\infty
 \le C_\kappa\nu^{-5/3}\|M\|_\infty^4 |k|^{2/3},\\
 \nu^{1/6}|k|^{5/6}\|\partial_y M\|_2
 &\le \kappa(\nu k^2)^{2/3}
       +C_\kappa\nu^{-1/3}\|\partial_y M\|_2^2 |k|^{1/3}.
\end{align*}
Multiplication by $|k|^{2s}W^2e^{2\tau(t)|k|^{2/3}}$ and summation
give the pairing estimate by \eqref{eq:gevrey-radius}.

\emph{Zero-mode energy.}
Lemma~\ref{prop:zero-nonlinear} gives
$\mathcal R_0^{u;{\rm s},{\rm s}}=0$. By
\eqref{eq:slow-component-dissipation} and Cauchy--Schwarz,
\begin{align*}
 \|\mathcal R_0(t)\|_2
 &\lesssim \sum_{k\ne0}|k|^{1/2}
    \big(\|F_k(t)\|_2+\|(S_k)_1(t)\|_2\big)\|G_{-k}(t)\|_2\\
 &\lesssim_s \nu^{-1/6}\|We^{\tau(t)|D_x|^{2/3}}G\|_{\mathcal H^s}
             (\mathcal{ED}_S+\mathcal{ED}_F)^{1/2},
\end{align*}
which gives
\begin{align*}
 \tfrac12\frac{d}{dt}\|M\|_2^2+\nu\|\partial_yM\|_2^2
 &= -\langle\partial_y\mathcal R_0,M\rangle
  = \langle\mathcal R_0,\partial_yM\rangle\\
 &\le \tfrac{\nu}{2}\|\partial_yM\|_2^2
        +\tfrac1{2\nu}\|\mathcal R_0\|_2^2 .
\end{align*}
Thus
\[
 \|M\|_{Z_2}\lesssim\|M^{\rm in}\|_2+
                          \nu^{-1/2}\|\mathcal R_0\|_{L_t^2L_y^2},
\]
which gives \eqref{eq:gevrey-mean-energy}.
\end{proof}

The one-dimensional Gagliardo--Nirenberg inequality, $W\ge1$, and
$|k|\ge1$ give
\begin{align*}
 &\nu^{-2/3}\int_0^T
 \|e^{\tau(t)|D_x|^{2/3}}(u^{\rm fa},h^{\rm fa})\|_{\dot H_x^sL_y^\infty}^{\,2}\,dt\\
 &\quad\lesssim \nu^{-2/3}
 \|We^{\tau(t)|D_x|^{2/3}}F\|_{\widetilde L_t^2\mathcal H^s}
 \|r_kWe^{\tau(t)|D_x|^{2/3}}F_k\|_{\widetilde L_t^2\mathcal H^s}\\
 &\quad\lesssim \nu^{-4/3}\int_0^T(\mathcal{ED}_F+\mathcal D)\,dt,\\
 &\nu^{-1/3}\int_0^T\|r_ke^{\tau(t)|D_x|^{2/3}}F_k\|_{\mathcal H^s}^2\,dt
 \le \nu^{-4/3}\int_0^T\mathcal D\,dt,\\
 &\nu^{-1/3}\int_0^T\|\partial_yM\|_2^2\,dt
 \le \nu^{-4/3}\|M\|_{Z_2}^2,\\
 &\nu^{-5/3}\int_0^T\|M\|_\infty^4\,dt
 \lesssim \nu^{-5/3}\|M\|_{L_t^\infty L_y^2}^2
                           \|\partial_yM\|_{L_t^2L_y^2}^2
 \le \nu^{-8/3}\|M\|_{Z_2}^4.
\end{align*}
Integrating \eqref{eq:gevrey-radius} yields
\begin{align}
 \tau(0)-\tau(T)
 \lesssim_s \nu^{-4/3}\int_0^T(\mathcal{ED}_F+\mathcal D)\,dt
          +\nu^{-4/3}\|M\|_{Z_2}^2+\nu^{-8/3}\|M\|_{Z_2}^4 .
 \label{eq:gevrey-radius-budget}
\end{align}

\subsection{Closure of the spectral estimates}

Assume $\tau(t)\ge\tau(0)/2$ and that the left side of
\eqref{eq:gevrey-spectral-closure} is at most $2C\epsilon_{\rm in}$.
\[
 \nu^{-2/3}
 \big(\|We^{\tau(t)|D_x|^{2/3}}S\|_{\mathcal H^s}
      +\|We^{\tau(t)|D_x|^{2/3}}F\|_{\mathcal H^s}\big)\le 2Cc .
\]
For small $\kappa$ and small data constant $c$,
Corollary~\ref{cor:gevrey-nonzero} and Lemma~\ref{lem:gevrey-mean}
absorb the sum of the absolute real nonlinear energy terms into
the dissipation and CK terms. Integration gives
\begin{align*}
 &\sup_{0\le t\le T}
   \big(\|We^{\tau(t)|D_x|^{2/3}}S\|_{\mathcal H^s}^2
        +\|We^{\tau(t)|D_x|^{2/3}}F\|_{\mathcal H^s}^2\big)\\
 &\quad+\int_0^T(\mathcal{ED}_S+\mathcal{ED}_F+\mathcal D+\mathcal{CK})\,dt
 \lesssim_s\epsilon_{\rm in}^2 .
\end{align*}
The same right side bounds the sum of the integrated absolute real
nonlinear energy terms by the two estimates just used. Integrating the modal balance
before taking each time supremum thus gives
\[
 \|We^{\tau(t)|D_x|^{2/3}}S\|_{\widetilde L_t^\infty\mathcal H^s}^2
 +\|We^{\tau(t)|D_x|^{2/3}}F\|_{\widetilde L_t^\infty\mathcal H^s}^2
 \lesssim_s\epsilon_{\rm in}^2 .
\]
By \eqref{eq:gevrey-mean-energy} and \eqref{eq:gevrey-radius-budget},
\begin{align*}
 \|M\|_{Z_2}
 &\lesssim_s \|M^{\rm in}\|_2+\nu^{-2/3}\epsilon_{\rm in}^2,\\
 \tau(0)-\tau(T)
 &\lesssim_s \nu^{-4/3}\epsilon_{\rm in}^2+\nu^{-8/3}\epsilon_{\rm in}^4
 \lesssim_s c^2+c^4 .
\end{align*}
For sufficiently small $c$, both bootstrap bounds improve to
\begin{align}
 &\|We^{\tau(t)|D_x|^{2/3}}S\|_{\widetilde L_t^\infty\mathcal H^s}
 +\nu^{1/3}\||k|^{2/3}We^{\tau(t)|D_x|^{2/3}}S\|_{\widetilde L_t^2\mathcal H^s}
 \notag\\
 &\quad+\|We^{\tau(t)|D_x|^{2/3}}F\|_{\widetilde L_t^\infty\mathcal H^s}
 +\nu^{1/6}\||k|^{1/3}We^{\tau(t)|D_x|^{2/3}}F\|_{\widetilde L_t^2\mathcal H^s}
 \notag\\
 &\quad+\sqrt\nu\|r_kWe^{\tau(t)|D_x|^{2/3}}F_k\|_{\widetilde L_t^2\mathcal H^s}
 +\|M\|_{Z_2}
 \le C\epsilon_{\rm in},
 \qquad \tau(T)\ge\tfrac34\tau(0).
 \label{eq:gevrey-spectral-closure}
\end{align}

For local existence at fixed $\nu$ and radius $\tau(0)$, horizontal
convolution, the one-dimensional Gagliardo--Nirenberg inequality and
H\"older in time give
\begin{align*}
 &\|e^{\tau(0)|D_x|^{2/3}}(u\cdot\nabla h)\|_{L_t^1H_x^sL_y^2}\\
 &\quad\lesssim_s T^{1/4}
   \|e^{\tau(0)|D_x|^{2/3}}u\|_{L_t^\infty H_x^sL_y^2}^{1/2}
   \|\partial_y e^{\tau(0)|D_x|^{2/3}}u\|_{L_t^2H_x^sL_y^2}^{1/2}
   \|\nabla e^{\tau(0)|D_x|^{2/3}}h\|_{L_t^2H_x^sL_y^2}.
\end{align*}
The same inequality holds with either field replaced by $u$ or $h$.
With the linear energy estimate and its heat analogue on $k=0$, this
gives the local Duhamel contraction. The bounds in
\eqref{eq:gevrey-radius-budget}, with the radius frozen at $\tau(0)$
and $W=1$, give an $L_t^1$ majorant for the right side of
\eqref{eq:gevrey-radius} on $0\le\tau\le\tau(0)$. This right side is
continuous and nondecreasing in the radius, by modewise dominated
convergence, so the scalar equation gives a locally absolutely
continuous and nonincreasing $\tau$. The modal identities hold by
smooth approximation in the local energy class.

At any time $T$ in the existence interval, the same contraction starts at the radius
$\tau(T)$ with a lifespan bounded below in terms of $\nu$, $s$ and
the bound in \eqref{eq:gevrey-spectral-closure}. The scalar equation
restarts at $\tau(T)$. Continuation and $T\to\infty$ give
\eqref{eq:gevrey-slow}--\eqref{eq:gevrey-mean}.

\section{Sharpness of the enhanced dissipation threshold}
\label{sec:sharpness}
In this section, we prove the sharpness of the $\nu^{2/3}$ size for the nonlinear enhanced dissipation. We first present the global well-posedness results with an unbounded magnetic field; see Lemma \ref{lem:sharp-energy}, and derive the near-conservation of the $C_z(t)$ defined in Lemma \ref{lem:sharp-flux-integrals}. Then we prove that at the level $z=4/5$, only the non-zero modes contribute; see Lemma \ref{lem:sharp-lower}. 
\begin{lemma}
\label{lem:sharp-energy}
For fixed $\nu>0$ and real divergence-free initial data in $H^1$,
\eqref{eq:perturbation} has a unique global solution in
$C([0,\infty);H^1)\cap L_{\rm loc}^2([0,\infty);H^2)$.
The pressure can be normalized so that, for almost every $t$,
\begin{equation}\label{eq:sharp-pressure}
\begin{aligned}
 \|p\|_2&\lesssim \|h\|_2+\|(u,h)\|_4^2,\\
 \|\nabla p\|_2&\lesssim \|h\|_2+\|u\cdot\nabla u\|_2
                                      +\|h\cdot\nabla h\|_2.
\end{aligned}
\end{equation}
For every $t\ge0$,
\begin{equation}\label{eq:sharp-energy}
 \frac12\|(u,h)(t)\|_2^2+
 \nu\int_0^t\|\nabla(u,h)(r)\|_2^2\,\dd r
 =\frac12\|(u,h)(0)\|_2^2.
\end{equation}
Moreover, for almost every $t$,
\begin{equation}\label{eq:sharp-H1}
 \frac{\dd}{\dd t}\|\nabla(u,h)\|_2^2+\nu\|\nabla^2(u,h)\|_2^2
 \le C_\nu\bigl(1+\|\nabla(u,h)\|_2^2\bigr)\|\nabla(u,h)\|_2^2.
\end{equation}
\end{lemma}

\begin{proof}
{\bf Proof of \eqref{eq:sharp-pressure}.} Taking the divergence of the velocity equation gives
\begin{equation}\label{eq:sharp-pressure-poisson}
 \Delta p=2\partial_xh^y+
 \sum_{\ell,m\in\{x,y\}}\partial_\ell\partial_m(h^\ell h^m-u^\ell u^m)
 =2\partial_xh^y+\nabla\cdot(h\cdot\nabla h-u\cdot\nabla u).
\end{equation}
On $k\ne0$, the Fourier
multipliers $\Delta^{-1}\partial_x$, $\Delta^{-1}\partial_\ell\partial_m$,
and $\nabla\Delta^{-1}\partial_\ell$ are bounded on $L^2$. On $k=0$,
the vertical velocity equation gives
\[
 \partial_y p_0=\partial_y\bigl((h^y)^2-(u^y)^2\bigr)_0
                 =(h\cdot\nabla h^y-u\cdot\nabla u^y)_0 .
\]
Choosing $p_0=\bigl((h^y)^2-(u^y)^2\bigr)_0$ yields
\eqref{eq:sharp-pressure}.

{\bf Proof of \eqref{eq:sharp-energy}.} Fix $0\le\chi\le1$ in $C_c^\infty(\R)$, with $\chi=1$ on
$[-1,1]$ and $\chi=0$ outside $[-2,2]$, and put $\chi_R(y)=\chi(y/R)$.
On a local existence interval, $\partial_t(u,h)\in L_t^2L^2$
on the support of $\chi_R$, by \eqref{eq:sharp-pressure} and
$C_tH^1\cap L_t^2H^2$. Test with $\chi_R u$ and $\chi_R h$.
All spatial integrals without a domain below are over $\T\times\R$.
The terms with $y\partial_x$ sum to
$\int\chi_R y\partial_x(u\cdot h)=0$. The remaining linear shear
term can be written using the stream functions of Section~\ref{sec:basic} as
\[
 \int_\T(u^xh^y-u^yh^x)\,\dd x
  =\partial_y\int_\T(\partial_x\psi_{\nezero})\phi_{\nezero}\,\dd x.
\]
Indeed, integration by parts in $x$ gives this identity for the
nonzero modes, and the cross terms with a zero mode integrate to zero.
Integrating the transport, pressure, and diffusion terms by parts yields
\begin{align}
 &\frac12\frac{\dd}{\dd t}
      \int\chi_R(|u|^2+|h|^2)
  +\nu\int\chi_R(|\nabla u|^2+|\nabla h|^2) \notag\\
 &= \int\chi_R'\left[
        \tfrac12u^y(|u|^2+|h|^2)-h^y(u\cdot h)
        +pu^y-(\partial_x\psi_{\nezero})\phi_{\nezero}\right]
    +\frac{\nu}{2}\int\chi_R''(|u|^2+|h|^2).
 \label{eq:sharp-energy-cutoff}
\end{align}
Since $\partial_x\psi_{\nezero}=u^y$ and
$\|\phi_{\nezero}\|_2\lesssim\|h\|_2$, the right side in absolute
value is bounded by
\[
 \frac{C}{R}\left(\|(u,h)\|_3^3+\|p\|_2\|u\|_2+\|u\|_2\|h\|_2\right)
  +\frac{C\nu}{R^2}\|(u,h)\|_2^2.
\]
Integrating \eqref{eq:sharp-energy-cutoff} in time on any interval
of local $H^1$ existence and sending $R\to\infty$ proves
\eqref{eq:sharp-energy}.

{\bf Proof of \eqref{eq:sharp-H1}.} Differentiating \eqref{eq:perturbation} in $y$ gives
\begin{equation}\label{eq:sharp-y-derivative}
\left\{
\begin{aligned}
 (\partial_t+u\cdot\nabla-\nu\Delta)\partial_y u+\nabla\partial_y p
  &=(y\partial_x+h\cdot\nabla)\partial_y h
    +\partial_xh+(\partial_yh^y)(1,0)\\
  &\quad-(\partial_y u)\cdot\nabla u+(\partial_y h)\cdot\nabla h,\\
 (\partial_t+u\cdot\nabla-\nu\Delta)\partial_y h
  &=(y\partial_x+h\cdot\nabla)\partial_y u
    +\partial_xu-(\partial_yu^y)(1,0)\\
  &\quad-(\partial_y u)\cdot\nabla h+(\partial_y h)\cdot\nabla u,\\
 \nabla\cdot\partial_y u&=\nabla\cdot\partial_y h=0.
\end{aligned}
\right.
\end{equation}
The $\partial_x$ equations follow by replacing the differentiated
fields and pressure by their $\partial_x$ derivatives and omitting
the commutator terms $\partial_xh,\partial_xu$ on the right.
Test each differentiated system against the differentiated fields.
The principal shear, the transport by $u$ and $h$, and the pressure
cancel in the full-space energy. The remaining shear terms involving
$(1,0)$ cancel by the identity used in \eqref{eq:sharp-energy-cutoff}
applied to $(\partial_\ell u,\partial_\ell h)$.
To justify these calculations at $H^1$ regularity, first test with
$\chi_R$ times the differentiated fields, using time mollification
on the support of $\chi_R$. With $\ell=x,y$, the cutoff errors in
absolute value are bounded by
\begin{align*}
 &\frac{C}{R}\left(
     \|(u,h)\|_2\|\partial_\ell(u,h)\|_4^2
     +\|\partial_\ell p\|_2\|\partial_\ell u\|_2
     +\|\partial_\ell u\|_2\|\partial_\ell h\|_2\right)
   +\frac{C\nu}{R^2}\|\partial_\ell(u,h)\|_2^2.
\end{align*}
The coefficients of $R^{-1}$ and $R^{-2}$ are time integrable on
each local interval by \eqref{eq:sharp-pressure} and
$L_t^\infty H^1\cap L_t^2 H^2$. After summing in $\ell$ and taking
$R\to\infty$, the energy identity is
\begin{align}
 &\frac12\frac{\dd}{\dd t}\|\nabla(u,h)\|_2^2
      +\nu\|\nabla^2(u,h)\|_2^2 \notag\\
 &= \int(\partial_xh\cdot\partial_yu+\partial_xu\cdot\partial_yh)
 \notag\\
 &\quad+\sum_{\ell\in\{x,y\}}\int
 \bigl[-(\partial_\ell u)\cdot\nabla u+(\partial_\ell h)\cdot\nabla h\bigr]
      \cdot\partial_\ell u
 \notag\\
 &\quad+\sum_{\ell\in\{x,y\}}\int
 \bigl[-(\partial_\ell u)\cdot\nabla h+(\partial_\ell h)\cdot\nabla u\bigr]
      \cdot\partial_\ell h .
 \label{eq:sharp-differentiated-energy}
\end{align}
The first integral is at most $C\|\nabla(u,h)\|_2^2$ in absolute
value. The two sums are bounded in absolute value by
\begin{align*}
 C\|\nabla(u,h)\|_2\|\nabla(u,h)\|_4^2
 &\le C\|\nabla(u,h)\|_2^2
            \bigl(\|\nabla(u,h)\|_2+\|\nabla^2(u,h)\|_2\bigr)\\
 &\le \tfrac{\nu}{2}\|\nabla^2(u,h)\|_2^2
   +C_\nu\bigl(1+\|\nabla(u,h)\|_2^2\bigr)\|\nabla(u,h)\|_2^2 .
\end{align*}
This proves \eqref{eq:sharp-H1}.

{\bf Proof of GWP.} For local existence, use the linear evolution of
Theorem~\ref{main:linear} and the heat semigroup on the zero modes.
The undifferentiated and differentiated linear energy identities
with forcing $(f,g)$ give, on $0<T\le1$,
\[
 \|(u,h)\|_{C_tH^1}+\|(u,h)\|_{L_t^2H^2}
 \le C_\nu\bigl(\|(u,h)(0)\|_{H^1}+\|(f,g)\|_{L_t^2L^2}\bigr).
\]
Indeed, the differentiated forcing is paired with $-\Delta(u,h)$
after integration by parts, and the linear commutator is bounded by
the $H^1$ energy. To justify the estimate for the Duhamel evolution,
apply the linear $L^2$ energy identity to the vertical difference
quotients $D_y^a v=(v(x,y+a)-v(x,y))/a$. The commutator with
$y\partial_x$ is $\partial_xv(x,y+a)$, bounded in $L_t^2L^2$ by
the undifferentiated linear energy estimate. For the forcing,
$D_y^a f=\partial_y\int_0^1 f(x,y+\theta a)\,\dd\theta$, so testing
against $D_y^a u$ costs at most $\|f\|_2\|\partial_yD_y^a u\|_2$.
The translated commutators, forcing averages, and initial difference
quotients converge in $L_t^2L^2$, $L_t^2L^2$, and $L^2$,
respectively. The same energy estimate for their differences gives
convergence in $C_tL^2\cap L_t^2H^1$ for each differentiated field.
For horizontal difference quotients the commutator is zero.
For the nonlinear Duhamel map, $H^1\subset L^4$ and
interpolation of $\|\nabla h\|_4$ give
\[
 \|u\cdot\nabla h\|_{L_t^2L^2}
 \lesssim T^{1/4}\|u\|_{L_t^\infty H^1}
             \|h\|_{L_t^\infty H^1}^{1/2}\|h\|_{L_t^2H^2}^{1/2}.
\]
The same estimate applies to the other quadratic terms and their
polarizations. The Leray projection of the velocity forcing is
bounded on $L^2$. This yields a contraction in
$C_tH^1\cap L_t^2H^2$ for a time depending on $\nu$ and the
initial $H^1$ norm. On every finite interval, \eqref{eq:sharp-energy}
makes $1+\|\nabla(u,h)\|_2^2$ integrable in time. Gr\"onwall's
inequality in \eqref{eq:sharp-H1} bounds the $H^1$ norm up to
any finite time, which gives continuation in the same class.
\end{proof}

\begin{lemma}
\label{lem:sharp-total-flux}
Let $(u,h)$ be the solution of Lemma~\ref{lem:sharp-energy},
and suppose $h_0^x(0)=0$. There is a magnetic potential
$h=\nabla^\perp\phi$ with
$\phi_0\in C([0,\infty);H_y^1)\cap L_{\rm loc}^2([0,\infty);H_y^2)$
and $\phi_0(0)=0$, such that $\Phi=-y^2/2+\phi$ satisfies
\begin{equation}\label{eq:sharp-flux-equation}
 \partial_t\Phi+u\cdot\nabla\Phi=\nu(\Delta\Phi+1)=\nu\Delta\phi.
\end{equation}
For every $t\ge0$,
\begin{equation}\label{eq:sharp-traces}
\begin{aligned}
 |\phi_0(t,y)-\phi_0(t,0)|
    &\le |y|^{1/2}\|h_0^x(t)\|_{L_y^2},\\
 \|\phi_{\nezero}(t)\|_{L_y^\infty L_x^p}
    &\lesssim_p\|h_{\nezero}(t)\|_2,\qquad 2\le p<\infty .
\end{aligned}
\end{equation}
\end{lemma}

For smooth ideal flows, \eqref{eq:sharp-flux-equation} with $\nu=0$
transports $\Phi$ by a volume-preserving flow, so its distribution
is conserved in the sense that $\int_{\T\times\R} f(\Phi)\,\dd x\dd y$
is constant whenever $f(\Phi(0))$ is integrable
\cite[Eq.~(6)]{isichenkoGruzinov1994relaxation}.

\begin{proof}
With any primitive
$\phi_0$ of $-h_0^x$, we have $h=\nabla^\perp\phi$ and
$\nabla\cdot u=0$ gives
\[
 (u^y h^x-h^y u^x)_0=-(u\cdot\nabla\phi)_0
                        =-\partial_y(u^y\phi_{\nezero})_0 .
\]
In the last equality, the term containing $\phi_0$ vanishes
because $u_0^y=0$. In particular the right side here is already
determined by $\phi_{\nezero}$. Equation~\eqref{eq:mean} and the
choice of the zero-mode primitive give
\begin{equation}\label{eq:sharp-mean-flux}
\begin{aligned}
 (\partial_t-\nu\partial_y^2)h_0^x
  &=-\partial_y(u^y h^x-h^y u^x)_0
    =\partial_y^2(u^y\phi_{\nezero})_0, & h_0^x(0)&=0,\\
 (\partial_t-\nu\partial_y^2)\phi_0
  &=(u^y h^x-h^y u^x)_0
    =-\partial_y(u^y\phi_{\nezero})_0, & \phi_0(0)&=0 .
\end{aligned}
\end{equation}
H\"older's inequality and the horizontal averaging bound give
\begin{align*}
 \|(u^y h^x-h^y u^x)_0\|_{L_y^2}
    &\lesssim \|u\|_4\|h\|_4
     \lesssim \|u\|_{H^1}\|h\|_{H^1},\\
 \|\partial_y(u^y h^x-h^y u^x)_0\|_{L_y^2}
    &\lesssim \|\partial_y u\|_4\|h\|_4+\|u\|_4\|\partial_y h\|_4 .
\end{align*}
The first bound is in $L_{\rm loc}^\infty$ in time. The second is
in $L_{\rm loc}^2$, since $\partial_y(u,h)\in L_{\rm loc}^2 H^1$.
The heat energy estimate, testing the second equation in
\eqref{eq:sharp-mean-flux} against $\phi_0-\partial_y^2\phi_0$,
gives $\phi_0\in C_tH_y^1\cap L_{\rm loc}^2H_y^2$.
Differentiating that equation and using uniqueness for the heat
equation gives $-\partial_y\phi_0=h_0^x$.

Since $\mathbf B=\nabla^\perp\Phi$, the induction equation and
$\nabla\cdot u=0$ imply
$\nabla^\perp(\partial_t\Phi+u\cdot\nabla\Phi-\nu\Delta\phi)=0$.
The scalar in parentheses is independent of $x$ and $y$. Its
horizontal average vanishes by the second equation in
\eqref{eq:sharp-mean-flux} and $(yu^y)_0=0$, proving
\eqref{eq:sharp-flux-equation}. For the first bound in
\eqref{eq:sharp-traces}, integrate $-\partial_y\phi_0=h_0^x$ and
apply Cauchy--Schwarz. For the second, use
\[
 |k|\sup_y|\phi_k(y)|^2
  \le 2|k|\|\phi_k\|_{L_y^2}\|\partial_y\phi_k\|_{L_y^2}
  \le |k|^2\|\phi_k\|_{L_y^2}^2+\|\partial_y\phi_k\|_{L_y^2}^2 .
\]
Summing over $k$ yields
\[
 \|\phi_{\nezero}\|_{L_y^\infty H_x^{1/2}}^2
 \lesssim \sum_{k\ne0}|k|\sup_y|\phi_k(y)|^2
 \lesssim \|h_{\nezero}\|_2^2 .
\] 
The embedding $H^{1/2}(\T)\subset L^p(\T)$
for finite $p$ yields the result.
\end{proof}

\pagebreak[3]
\begin{lemma}
\label{lem:sharp-flux-integrals}
For the solution of Lemma~\ref{lem:sharp-total-flux}, suppose
$\|(u,h)(0)\|_2\lesssim\epsilon$. For $z\in\{0,4/5\}$, define
\[
 C_z(t)=\int_{\T\times\R}(\Phi(t,x,y)-\epsilon z)_+^2\,\dd x\dd y,
 \qquad a_+=\max(a,0).
\]
Then $C_z$ is locally absolutely continuous and
\begin{equation}\label{eq:sharp-flux-differential}
 \frac12 C_z'(t)=\nu\int_{\T\times\R}(\Phi-\epsilon z)_+\Delta\phi\,\dd x\dd y
 \quad\text{for almost every }t.
\end{equation}
In particular, for every $t\ge0$,
\begin{equation}\label{eq:sharp-flux-drift}
 \big|\sqrt{C_z(t)}-\sqrt{C_z(0)}\big|
 \le\nu\int_0^t\|\Delta\phi(r)\|_2\,\dd r
 \lesssim\epsilon\sqrt{\nu t}.
\end{equation}
\end{lemma}

\begin{proof}
Fix $T<\infty$. By $\phi_0\in C([0,T];H_y^1)$ and the
one-dimensional Sobolev embedding, one may take
\[
 R_T=1+2\left(\sup_{0\le t\le T}\|\phi_0(t)\|_{L_y^\infty}\right)^{1/2}.
\]
For $0\le t\le T$ and $|y|\ge R_T$, we have $\phi_0(t,y)\le y^2/4$.
Since $z\ge0$, it follows that
\[
 \Phi-\epsilon z=\phi_{\nezero}+\phi_0-y^2/2-\epsilon z
 \le\phi_{\nezero}-y^2/4 .
\]
The radius $R_T$ can depend on $T$ and on the solution. We take
the cutoff limit with $T$ fixed.

Let $w=(\Phi-\epsilon z)_+$. Applying
$(a-A)_+^m\le |a|^{2m}/A^m$ for $A>0$ with $A=y^2/4$, and using
\eqref{eq:sharp-traces} and \eqref{eq:sharp-energy}, gives
\begin{equation}\label{eq:sharp-flux-tails}
\begin{aligned}
 &\sup_{0\le t\le T}\iint_{|y|\ge R} w^m\,\dd x\dd y
 \lesssim_m \iint_{|y|\ge R}(\phi_{\neq 0}-y^2/4)_+^m\, \dd x\dd y\\
& \lesssim_m \epsilon^{2m}\int_{|y|\ge R}|y|^{-2m}\,\dd y
 \lesssim_m \epsilon^{2m}R^{1-2m},\qquad R\ge R_T,\quad m=2,4 .
 \end{aligned}
\end{equation}
On $|y|\le R_T$, $w\le|\phi_0|+|\phi_{\nezero}|$, so
\eqref{eq:sharp-traces} bounds the integrals of $w^2$ and $w^4$
there uniformly on $[0,T]$. Thus $w\in L_t^\infty(L^2\cap L^4)$.

Use the cutoff $\chi_R$ from Lemma~\ref{lem:sharp-energy}. On its
support, \eqref{eq:sharp-flux-equation} gives $\partial_t\Phi\in L_t^2L^2$:
$\Delta\phi\in L_t^2L^2$, $yu^y$ is locally in $L_t^\infty L^2$,
and $\|u\cdot\nabla\phi\|_2\le\|u\|_4\|h\|_4$.
Also $w^2$ has spatial gradient $2w\nabla\Phi$ in
$L^{4/3}$ on compact subsets. Hence the local chain rule in time
and incompressibility in space yield
\begin{align}
 \frac12\frac{\dd}{\dd t}\int\chi_R w^2
 &=-\frac12\int\chi_R u\cdot\nabla(w^2)+\nu\int\chi_R w\Delta\phi
 \notag\\
 &=\frac12\int\chi_R' u^y w^2+\nu\int\chi_R w\Delta\phi .
 \label{eq:sharp-flux-localized}
\end{align}
The left side is the derivative of an absolutely continuous
function on $[0,T]$. The estimates for the three terms in the
cutoff limit, using \eqref{eq:sharp-flux-tails}, are
\begin{align*}
 \sup_{0\le t\le T}\left|C_z(t)-\int\chi_R w^2\right|
 &\lesssim \epsilon^4 R^{-3},\\
 \int_0^T\left|\int\chi_R' u^y w^2\right|\,\dd t
 &\lesssim R^{-1}\int_0^T\|u\|_2\|w\mathbf1_{\{|y|\ge R\}}\|_4^2\,\dd t
 \lesssim T\epsilon^5R^{-9/2},\\
 \nu\int_0^T\left|\int(1-\chi_R)w\Delta\phi\right|\,\dd t
 &\lesssim \nu\epsilon^2 R^{-3/2}\int_0^T\|\Delta\phi\|_2\,\dd t
 \lesssim \epsilon^3\sqrt{\nu T}R^{-3/2}.
\end{align*}
For the last estimate we used $\|\Delta\phi\|_2=\|\nabla h\|_2$
and \eqref{eq:sharp-energy}. The integral
$\int_0^T|\int w\Delta\phi|\,\dd t$ is finite by Cauchy--Schwarz
and the bound on $w$. Integrating \eqref{eq:sharp-flux-localized}
from $0$ to $t$, then sending $R\to\infty$, gives
$C_z(t)=C_z(0)+2\nu\int_0^t\int w\Delta\phi\,\dd r$, hence
\eqref{eq:sharp-flux-differential}. For $\eta>0$,
\[
 \left|\frac{\dd}{\dd t}\sqrt{C_z(t)+\eta}\right|
 \le \nu\,\frac{\|w\|_2}{\sqrt{C_z(t)+\eta}}\|\Delta\phi(t)\|_2
 \le\nu\|\Delta\phi(t)\|_2.
\]
Integrate in time and let $\eta\downarrow0$ to obtain
\eqref{eq:sharp-flux-drift}.
\end{proof}

We now choose the initial data for Theorem~\ref{main:sharpness}.
Use the eigenfunction
$\Phi_\nu=(\mathbf a_\nu,\mathbf b_\nu)^{\mathsf T}$ of
Lemma~\ref{spectral:profile} and set
\[
 \varphi_\nu(y)=\frac{1}{2\pi}\int_\R
 \e^{\ii y\xi}\frac{\mathbf b_\nu(\xi)}{\sqrt{1+\xi^2}}\,\dd\xi .
\]
This is real and even. By \eqref{spectral:positive}--\eqref{spectral:pointwise},
the integrand without the exponential is bounded by $C/(1+\xi^2)$ and
converges pointwise to $(1+\xi^2)^{-1}$ as $\nu \to 0$. Consequently, as $\nu \to 0$, 
\begin{equation}\label{eq:sharp-profile-limit}
 \varphi_\nu\longrightarrow \tfrac12\e^{-|y|}
 \quad\text{uniformly in }y,\qquad
 \varphi_\nu(0)\longrightarrow\tfrac12.
\end{equation}
Define the nonzero modes and the zero modes by
\begin{equation}\label{eq:sharp-data}
\begin{aligned}
 G_1^{\rm in}(\xi)&=-\frac{\epsilon}{2\varphi_\nu(0)}\Phi_\nu(\xi),
 &G_{-1}^{\rm in}(\xi)&=\overline{G_1^{\rm in}(-\xi)},\\
 G_k^{\rm in}&=0\quad(|k|\ne1,\ k\ne0),
 &(u_0^{x,\rm in},h_0^{x,\rm in})&=0 .
\end{aligned}
\end{equation}
The relation between the modes $1$ and $-1$ gives real fields under
\eqref{eq:biot}. The slow eigenspaces at these modes are spanned by
$\Phi_\nu(\xi)$ and $\Phi_\nu(-\xi)$, respectively, by the rescaling in
Lemma~\ref{spectral:physical}. Thus $P_{\nu,k}G_k^{\rm in}=G_k^{\rm in}$
and $F_k(0)=0$ for every $k\ne0$. The vertical components of the zero
modes vanish by incompressibility. The tail in \eqref{spectral:positive}
gives smooth data at each fixed $\nu$.
Since $\|\Phi_\nu\|_2\approx1$, the initial Gevrey norm is comparable
to $\epsilon$ for fixed $s,\tau(0)$, and
$\|(u^{\rm in},h^{\rm in})\|_2\lesssim\epsilon$.

With $\nabla^\perp=(-\partial_y,\partial_x)$ as in
Section~\ref{sec:basic}, write $h=\nabla^\perp\phi$.
Then $\widehat\phi_k=-b_k/r_k$ for $k\ne0$. The choice of primitive in Lemma~\ref{lem:sharp-total-flux} gives
\begin{equation}\label{eq:sharp-flux-in}
 \phi^{\rm in}(x,y)=\epsilon\frac{\varphi_\nu(y)}{\varphi_\nu(0)}\cos x .
\end{equation}

\begin{lemma}
\label{lem:sharp-lower}
For the data \eqref{eq:sharp-data}, there are $\nu_0,\epsilon_0,c>0$
such that for every $0<\nu\le\nu_0$, $0<\epsilon\le\epsilon_0$,
and $0\le t\le c\sqrt{\epsilon}/\nu$,
\begin{equation}\label{eq:sharp-mean-gap}
 \Phi_0(t,y)-\frac45\epsilon\le -c\epsilon-\frac{y^2}{4},
 \qquad y\in\R .
\end{equation}
On the same interval, \eqref{eq:sharp-nonzero-lower} holds.
\end{lemma}

\begin{proof}
By \eqref{eq:sharp-profile-limit} and \eqref{eq:sharp-flux-in},
the positive parts of $\Phi(0)-\epsilon z$ and
$\epsilon\cos x-y^2/2-\epsilon z$ are supported on
$|y|\le C\sqrt{\epsilon}$ for $z=0,4/5$. On this strip the two
fluxes differ by $o(\epsilon)$ uniformly as $\nu,\epsilon\to0$,
and both positive parts are $O(\epsilon)$. Thus
\[
 C_z(0)=\int_{\T\times\R}(\epsilon\cos x-y^2/2-\epsilon z)_+^2
                  \,\dd x\dd y+o(\epsilon^{5/2}).
\]
Write $\langle f\rangle_x=(2\pi)^{-1}\int_\T f\,\dd x$.
Direct integration of the parabolic profile gives
\[
 2\pi\int_\R(a-y^2/2)_+^2\,\dd y=K(a_+)^{5/2},
 \qquad K=2\pi\int_\R(1-y^2/2)_+^2\,\dd y.
\]
Applying this identity at each $x$ yields
\begin{equation}\label{eq:sharp-initial-moments}
 \frac{C_z(0)}{K\epsilon^{5/2}}
 =\big\langle(\cos x-z)_+^{5/2}\big\rangle_x+o(1),
 \qquad z=0,4/5 .
\end{equation}
In particular, the initial ratio is at most $1/2+o(1)$ at $z=0$
and has a positive limit at $z=4/5$.

Put $m=\phi_0(t,0)$. By \eqref{eq:sharp-traces} and \eqref{eq:sharp-energy},
\[
 |\phi_0(t,y)-m|\le C\epsilon|y|^{1/2}
 \le \frac{y^2}{16}+C\epsilon^{4/3},
\]
so
\[
 m-\frac{9}{16}y^2-C\epsilon^{4/3}
 \le \Phi_0(t,y)\le m-\frac14y^2+C\epsilon^{4/3}.
\]
Jensen's inequality in $x$ gives
\[
 \frac{C_0(t)}{K\epsilon^{5/2}}
 \ge\frac{2\pi}{K\epsilon^{5/2}}\int_\R(\Phi_0(t,y))_+^2\,\dd y
 \ge\sqrt{\frac89}\left(\frac m\epsilon-C\epsilon^{1/3}\right)_+^{5/2}.
\]
For $0\le t\le c_1\sqrt{\epsilon}/\nu$, the drift bound
\eqref{eq:sharp-flux-drift} and \eqref{eq:sharp-initial-moments}
give
\[
 \left(\frac{C_0(t)}{K\epsilon^{5/2}}\right)^{1/2}
 \le 2^{-1/2}+C\sqrt{c_1}+o(1).
\]
Combining these bounds gives
$m/\epsilon\le (9/32)^{1/5}+C\sqrt{c_1}+o(1)$.
Since $(9/32)^{1/5}<4/5$, we can fix $c_1,\nu_0,\epsilon_0>0$
small enough that $m+C\epsilon^{4/3}\le(4/5-c_1)\epsilon$
on this interval. This proves \eqref{eq:sharp-mean-gap} with $c_1$
in place of $c$.

After decreasing $c_1$ if necessary, \eqref{eq:sharp-flux-drift}
and the positive initial limit at $z=4/5$ in \eqref{eq:sharp-initial-moments}
give, uniformly for $0\le t\le c_1\sqrt{\epsilon}/\nu$,
\[
 \sqrt{C_{4/5}(t)}
 \ge \sqrt{C_{4/5}(0)}-C\epsilon\sqrt{\nu t}
 \gtrsim \epsilon^{5/4}.
\]
By \eqref{eq:sharp-mean-gap},
$\Phi-4\epsilon/5\le\phi_{\nezero}-(c_1\epsilon+y^2/4)$.
Using $(a-A)_+^2\le |a|^4/A^2$ for $A>0$ and
\eqref{eq:sharp-traces}, we obtain
\begin{align}
 C_{4/5}(t)
 &\le \int_\R\frac{\|\phi_{\nezero}(t,\cdot,y)\|_{L_x^4}^4}
                         {(c_1\epsilon+y^2/4)^2}\,\dd y \notag\\
 &\lesssim \epsilon^{-3/2}\|h_{\nezero}(t)\|_2^4 .
 \label{eq:sharp-high-flux}
\end{align}
Here $\int_\R(c_1\epsilon+y^2/4)^{-2}\,\dd y
=\pi(c_1\epsilon)^{-3/2}$ and $c_1$ is fixed. The lower bound on
$C_{4/5}(t)$ and \eqref{eq:sharp-high-flux} give
$\|h_{\nezero}(t)\|_2\gtrsim\epsilon$ on the whole interval.
Choosing the common constant $c$ small enough gives
\eqref{eq:sharp-mean-gap} and \eqref{eq:sharp-nonzero-lower}.
\end{proof}

\subsection{Magnetic flux and concentration on the slow modes}

For $k\ne0$, define the magnetic potential of the fast component by
\[
 \widehat{\phi_k^{\rm fa}}(t,\xi)=-\frac{(F_k)_2(t,\xi)}{r_k(\xi)},
 \qquad
 \phi^{\rm fa}(t,x,y)=\sum_{k\ne0}\e^{\ii kx}\phi_k^{\rm fa}(t,y).
\]

\begin{lemma}\label{lem:sharp-fast-trace}
For $k\ne0$ and $t\ge0$,
\begin{equation}\label{eq:sharp-fast-trace-mode}
 |\phi_k^{\rm fa}(t,0)|\lesssim
 \frac{1}{|k|^{1/2}}
 \begin{cases}
   (\nu k^2)^{1/6}\|F_k(t)\|_2,&0<\nu k^2<\delta_0,\\
   \|F_k(t)\|_2,&\nu k^2\ge\delta_0 .
 \end{cases}
\end{equation}
For the data \eqref{eq:sharp-data}, one has
\begin{equation}\label{eq:sharp-fast-trace}
 \|\phi^{\rm fa}(t,\cdot,0)\|_{L_x^2}
 \lesssim\nu^{1/6}\|F(t)\|_2\lesssim\nu^{1/6}\epsilon .
\end{equation}
\end{lemma}

\begin{proof}
The inverse rescaling \eqref{eq:projection-original} sends
$\Phi_{\mathrm{inv}}$ to the unit vector
$\sqrt{|k|/\pi}\,(0,r_k^{-1})^{\mathsf T}$. By \eqref{eq:fourier},
\begin{equation}\label{eq:sharp-trace-ideal-pairing}
 \left\langle G_k(t),\sqrt{\frac{|k|}{\pi}}
                  \begin{pmatrix}0\\ r_k^{-1}\end{pmatrix}
 \right\rangle_{L_\xi^2}=-2\sqrt{\pi|k|}\,\phi_k(t,0).
\end{equation}
The same identity holds with $F_k$ and $\phi_k^{\rm fa}$. When
$\nu k^2<\delta_0$, $P_{\nu,k}F_k=0$ implies
$\langle F_k,\Psi_k^*\rangle_{L_\xi^2}=0$, where $\Psi_k^*$ is defined
in \eqref{eq:normalized-slow-coefficient}. From
\eqref{resolvent:profile-projection} and
\eqref{resolvent:adjoint-profile-projection},
\[
 \left\|\sqrt{\frac{|k|}{\pi}}
         \begin{pmatrix}0\\r_k^{-1}\end{pmatrix}
        -\Psi_k^*\right\|_2
 \lesssim(\nu k^2)^{1/6}.
\]
Subtracting $\Psi_k^*$ in \eqref{eq:sharp-trace-ideal-pairing} gives
the first bound in \eqref{eq:sharp-fast-trace-mode}. When
$\nu k^2\ge\delta_0$, we apply Cauchy--Schwarz directly to the
unit vector in \eqref{eq:sharp-trace-ideal-pairing}. The two factors
in \eqref{eq:sharp-fast-trace-mode} satisfy
\[
 |k|^{-1/2}(\nu k^2)^{1/6}=\nu^{1/6}|k|^{-1/6}
 \le\nu^{1/6},
 \qquad
 |k|^{-1/2}\le\delta_0^{-1/4}\nu^{1/4}
             \lesssim\nu^{1/6}\quad(\nu k^2\ge\delta_0).
\]
Hence \eqref{eq:sharp-fast-trace} follows by Plancherel in $x$,
uniform boundedness of $Q_{\nu,k}$, and
$\|G(t)\|_{\mathcal H^0}\le\|(u,h)(t)\|_2\lesssim\epsilon$
from \eqref{eq:biot} and \eqref{eq:sharp-energy}.
\end{proof}

\begin{remark}\label{rem:sharp-harmonic-minimizer}
For $k\ne0$, the harmonic extension of the trace $\phi_k(t,0)$ to
the two half-lines is $\phi_k(t,0)\e^{-|k||y|}$. It minimizes
$\int_\R(|\partial_y f|^2+k^2|f|^2)\,\dd y$ among $f\in H^1(\R)$
with trace $f(0)=\phi_k(t,0)$, with minimum $2|k||\phi_k(t,0)|^2$.
The magnetic energy splits into that of the harmonic extension
and that of the zero-trace remainder, namely,
\begin{align}
 \|h\|_2^2=&\int_\R\bigl(|\partial_y\phi_k(t,y)|^2+k^2|\phi_k(t,y)|^2\bigr)\,\dd y \notag\\
 =&2|k||\phi_k(t,0)|^2 \notag
 \quad+\int_\R\left|\partial_y\bigl(
        \phi_k(t,y)-\phi_k(t,0)\e^{-|k||y|}\bigr)\right|^2\,\dd y\notag\\
 &\quad+k^2\int_\R\left|\phi_k(t,y)-\phi_k(t,0)\e^{-|k||y|}\right|^2\,\dd y.
 \label{eq:sharp-harmonic-minimizer}
\end{align}
The field with zero velocity and this magnetic potential is the
orthogonal projection of $(u_k,h_k)$ onto the ideal slow eigenspace
in the physical energy inner product.
\end{remark}

Write the energy and its defect with respect to the ideal first
harmonics as
\begin{equation}\label{eq:sharp-defect}
 E(t)=\frac{1}{2\pi}\|(u,h)(t)\|_{L^2(\T\times\R)}^2,
 \qquad
 E^d(t)=\frac{E(0)-2\displaystyle\sum_{|k|=1}|\phi_k(t,0)|^2}{\epsilon^2}.
\end{equation}

\begin{lemma}\label{lem:sharp-energy-defect}
For the data \eqref{eq:sharp-data} and all $t\ge0$,
\begin{equation}\label{eq:sharp-defect-energy-identity}
 \epsilon^2 E^d(t)
 =E(0)-E(t)+\frac{1}{2\pi}
 \left\|(u,h)(t)-\left(0,\nabla^\perp\sum_{|k|=1}
     \phi_k(t,0)\e^{\ii kx-|k||y|}\right)\right\|_2^2.
\end{equation}
Moreover,
\begin{equation}\label{eq:sharp-defect-trace}
 0\le E^d(t)
 \le2\left(\frac{E(0)}{\epsilon^2}
           -\frac{2}{\epsilon^2}\sum_{k\ne0}|\phi_k(t,0)|^2\right),
 \qquad E^d(0)\lesssim\nu^{1/3}.
\end{equation}
The fast component satisfies
\begin{equation}\label{eq:sharp-fast-from-defect}
 \begin{aligned}
  \|F(t)\|_2
  &\lesssim \epsilon\sqrt{E^d(t)}
     +\nu^{1/6}\left(\sum_{|k|=1}|\phi_k(t,0)|^2\right)^{1/2}\\
  &\lesssim \epsilon\bigl(\sqrt{E^d(t)}+\nu^{1/6}\bigr).
 \end{aligned}
\end{equation}
\end{lemma}

\begin{proof}
Applying \eqref{eq:sharp-harmonic-minimizer} to $|k|=1$ and using
orthogonality of the horizontal Fourier modes gives
\eqref{eq:sharp-defect-energy-identity}. In particular $E^d\ge0$
by \eqref{eq:sharp-energy}. Applying the same energy bound to
every $k\ne0$ gives
\[
 E(0)\ge E(t)\ge 2\sum_{k\ne0}|k||\phi_k(t,0)|^2
 \ge 2\sum_{|k|=1}|\phi_k(t,0)|^2
        +4\sum_{|k|\ge2}|\phi_k(t,0)|^2 .
\]
This gives the upper bound for $E^d(t)$ in \eqref{eq:sharp-defect-trace}.
At $t=0$, \eqref{eq:sharp-defect-energy-identity}, \eqref{eq:biot},
and the minimizing property in Remark~\ref{rem:sharp-harmonic-minimizer}
give, using $G_k^{\rm in}=-\epsilon\Phi_\nu(\xi/k)/(2\varphi_\nu(0))$
for $|k|=1$ in \eqref{eq:sharp-data},
\begin{align*}
 2\pi\epsilon^2 E^d(0)
 &=\sum_{|k|=1}\left\|G_k^{\rm in}
       +2\phi_k(0,0)(0,r_k^{-1})^{\mathsf T}\right\|_{L_\xi^2}^2\\
 &\le\frac{\epsilon^2}{4|\varphi_\nu(0)|^2}
   \sum_{|k|=1}\left\|\Phi_\nu(\xi/k)-(0,r_k^{-1})^{\mathsf T}
                  \right\|_{L_\xi^2}^2
 \lesssim\epsilon^2\nu^{1/3},
\end{align*}
by \eqref{spectral:L2limit} and $\varphi_\nu(0)\to\tfrac12$
in \eqref{eq:sharp-profile-limit}.

For $|k|=1$, \eqref{eq:projection-original} and \eqref{spectral:L2limit}
give for the slow mode $\Phi_\nu(\xi/k)$, $ Q_{\nu,k}\Phi_\nu(\xi/k)=0$ and 
\begin{align*}
 \left\|Q_{\nu,k}\binom{0}{r_k^{-1}}\right\|_{L_\xi^2}
 &=\left\|Q_{\nu,k}
       \left(\binom{0}{r_k^{-1}}-\Phi_\nu(\xi/k)\right)\right\|_{L_\xi^2}
 \lesssim\nu^{1/6}.
\end{align*}
The ideal field in \eqref{eq:sharp-defect-energy-identity} has zero
velocity and magnetic coefficient
\[
 -r_k\,\widehat{\phi_k(t,0)\e^{-|y|}}(\xi)
 =-2\phi_k(t,0)r_k^{-1},\qquad |k|=1 .
\]
By \eqref{eq:biot} and the uniform boundedness of $Q_\nu$,
\begin{align*}
 \|F(t)\|_2
 &\lesssim
 \left\|(u,h)(t)-\left(0,\nabla^\perp\sum_{|k|=1}
                 \phi_k(t,0)\e^{\ii kx-|y|}\right)\right\|_2\\
 &\quad+
 \left(\sum_{|k|=1}|\phi_k(t,0)|^2
         \left\|Q_{\nu,k}\binom{0}{r_k^{-1}}\right\|_{L_\xi^2}^2
          \right)^{1/2}\\
 &\lesssim \epsilon\sqrt{E^d(t)}
       +\nu^{1/6}\left(\sum_{|k|=1}|\phi_k(t,0)|^2\right)^{1/2}
 \lesssim \epsilon\bigl(\sqrt{E^d(t)}+\nu^{1/6}\bigr),
\end{align*}
where the last line uses \eqref{eq:sharp-defect-energy-identity} and
$2\sum_{|k|=1}|\phi_k(t,0)|^2\le E(t)\le E(0)\lesssim\epsilon^2$.
\end{proof}

\begin{lemma}\label{lem:sharp-three-halves-flux}
For the data \eqref{eq:sharp-data} and $z\in[-2,2]$, set
\[
 \widetilde C_z(t)=\int_\R
        \big\langle(\Phi(t,x,y)-\epsilon z)_+^{3/2}\big\rangle_x\,\dd y,
 \qquad \langle f\rangle_x=\frac{1}{2\pi}\int_\T f(x)\,\dd x .
\]
On $0\le t\le c\sqrt\epsilon/\nu$, it holds that
\begin{align}
 \frac{|\widetilde C_z(t)-\widetilde C_z(0)|}{\epsilon^2}
 &\lesssim \left(\frac{\nu t}{\sqrt\epsilon}\right)^{1/2}
            \sqrt{E^d(t)}, \label{eq:sharp-three-halves-drift}\\
 \left|\frac{8\widetilde C_z(t)}{3\sqrt{2}\pi\epsilon^2}
      -\left\langle\left(\frac{\phi(t,x,0)}{\epsilon}-z\right)_+^2
                           \right\rangle_x\right|
 &\lesssim \sqrt\epsilon+\epsilon^{1/4}\sqrt{E^d(t)} .
 \label{eq:sharp-three-halves-freeze}
\end{align}
The implicit constants are independent of $z,\nu,\epsilon,t$.
\end{lemma}

\begin{proof}
We first bound the mean trace. At $y=0$, \eqref{eq:sharp-mean-gap}
gives $\phi_0(t,0)\le 4\epsilon/5$. If $\phi_0(t,0)<-\epsilon$, then
\eqref{eq:sharp-traces} and the energy bound give
\[
 \Phi-4\epsilon/5
 \le \phi_{\nezero}+\phi_0(t,0)-4\epsilon/5+C\epsilon^{4/3}-y^2/4
 \le \phi_{\nezero}-|\phi_0(t,0)|-y^2/4 .
\]
The lower bound for $C_{4/5}$ in the proof of Lemma~\ref{lem:sharp-lower}
and the $L_y^\infty L_x^4$ trace bound imply
\[
 \epsilon^{5/2}\lesssim C_{4/5}(t)
 \lesssim \epsilon^4\int_\R\frac{\dd y}{(|\phi_0(t,0)|+y^2/4)^2}
 \lesssim \epsilon^4|\phi_0(t,0)|^{-3/2}.
\]
Consequently $|\phi_0(t,0)|\lesssim\epsilon$ throughout the interval.

Set $w=(\Phi-\epsilon z)_+$ and
$\widetilde w=(\phi(t,x,0)-y^2/2-\epsilon z)_+$. For sufficiently large
fixed $A$ and $|y|\ge A\sqrt\epsilon$, the mean bound and
$|\phi_0(t,y)-\phi_0(t,0)|\le y^2/16+C\epsilon^{4/3}$ give
\[
 w\le(\phi_{\nezero}(t,x,y)-y^2/8)_+,\quad
 \widetilde w\le(\phi_{\nezero}(t,x,0)-y^2/8)_+.
\]
On $|y|\le A\sqrt\epsilon$, the trace bound gives
$\langle w^p+\widetilde w^p\rangle_x\lesssim_p\epsilon^p$.
On the exterior, apply $(a-B)_+^p\le |a|^{2p}/B^p$ with
$B=y^2/8$. Thus, for $p=1,3/2,3$,
\begin{align}
 \int_\R\langle w^p+\widetilde w^p\rangle_x\,\dd y
 &\lesssim_p\epsilon^{p+1/2},\notag\\
 \int_{|y|\ge R}\langle w^p+\widetilde w^p\rangle_x\,\dd y
 &\lesssim_p\epsilon^{2p}R^{1-2p},
 \qquad R\ge A\sqrt\epsilon .
 \label{eq:sharp-three-halves-tails}
\end{align}
For $|y|\ge A\sqrt\epsilon$, the stronger inequality
$(a-B)_+\le |a|^4/B^3$ and the $L_y^\infty L_x^4$ bound give
$\langle w+\widetilde w\rangle_x\lesssim\epsilon^4|y|^{-6}$.
Combining this with the interior bound at $p=1$ yields
\begin{equation}\label{eq:sharp-three-halves-weight}
 \big\langle w(t,x,y)+\widetilde w(t,x,y)\big\rangle_x^{1/2}
 \lesssim \sqrt\epsilon\,(1+|y|/\sqrt\epsilon)^{-3}.
\end{equation}

\emph{Time drift.}
Use the cutoff $\chi_R$ from Lemma~\ref{lem:sharp-energy}. As in
Lemma~\ref{lem:sharp-flux-integrals}, $\partial_t\Phi\in L_t^2 L_{\rm loc}^2$
and $\nabla\Phi\in L_t^\infty L_{\rm loc}^4$.
By \eqref{eq:sharp-three-halves-tails}, $w^{1/2}\in L_t^\infty L^2$,
so $\nabla(w^{3/2})=\frac32w^{1/2}\nabla\Phi\in L_t^\infty L_{\rm loc}^{4/3}$.
The local chain rule and $\nabla\cdot u=0$ give
\begin{equation}\label{eq:sharp-three-halves-localized}
 \frac{\dd}{\dd t}\int_\R\chi_R\langle w^{3/2}\rangle_x\,\dd y
 =\int_\R\chi_R'\langle u^y w^{3/2}\rangle_x\,\dd y
     +\frac32\nu\int_\R\chi_R\langle w^{1/2}\Delta\phi\rangle_x\,\dd y.
\end{equation}
The moment error is $O(\epsilon^3 R^{-2})$ at both time endpoints
by \eqref{eq:sharp-three-halves-tails}. The two integral errors satisfy
\begin{align*}
 \int_0^t\left|\int_\R\chi_R'\langle u^y w^{3/2}\rangle_x\,\dd y\right|\dd s
 &\lesssim R^{-1}\int_0^t\|u(s)\|_2
          \left(\int_{|y|\ge R}\langle w^3\rangle_x\,\dd y\right)^{1/2}\dd s
 \lesssim t\epsilon^4R^{-7/2},\\
 \nu\int_0^t\left|\int_\R(1-\chi_R)
                         \langle w^{1/2}\Delta\phi\rangle_x\,\dd y\right|\dd s
 &\lesssim \nu\epsilon R^{-1/2}\int_0^t\|\Delta\phi(s)\|_2\,\dd s .
\end{align*}
Integrating \eqref{eq:sharp-three-halves-localized} and letting
$R\to\infty$ therefore gives
\[
 \widetilde C_z(t)-\widetilde C_z(0)
 =\frac32\nu\int_0^t\int_\R\langle w^{1/2}\Delta\phi\rangle_x\,\dd y\,\dd s .
\]
The role of $E^d(t)$ is to control the dissipation accumulated up to $t$.
Indeed, \eqref{eq:sharp-energy} and \eqref{eq:sharp-defect-energy-identity} give
\begin{align*}
 \nu\int_0^t\|\Delta\phi(s)\|_2^2\,\dd s
 &=\nu\int_0^t\|\nabla h(s)\|_2^2\,\dd s
 \le\pi\bigl(E(0)-E(t)\bigr)
 \le\pi\epsilon^2E^d(t).
\end{align*}
By \eqref{eq:sharp-three-halves-tails} with $p=1$ and
Cauchy--Schwarz in space and time,
\begin{align*}
 |\widetilde C_z(t)-\widetilde C_z(0)|
 &\lesssim
 \left(\nu\int_0^t\int_\R\langle w\rangle_x\,\dd y\,\dd s\right)^{1/2}
 \left(\nu\int_0^t\|\Delta\phi(s)\|_2^2\,\dd s\right)^{1/2}\\
 &\lesssim (\nu t\epsilon^{3/2})^{1/2}\epsilon\sqrt{E^d(t)}
 =\epsilon^2\left(\frac{\nu t}{\sqrt\epsilon}\right)^{1/2}\sqrt{E^d(t)}.
\end{align*}
This proves \eqref{eq:sharp-three-halves-drift}.

\emph{Freezing at $y=0$.}
By \eqref{eq:sharp-defect} and \eqref{eq:sharp-defect-energy-identity},
\begin{align*}
 2\sum_{|k|=1}|\phi_k(t,0)|^2
 &\le E(t)\lesssim\epsilon^2,\\
 \left\|\partial_y\left(\phi(t,x,y)-
             \sum_{|k|=1}\phi_k(t,0)\e^{\ii kx-|y|}\right)\right\|_2
 &\le \sqrt{2\pi}\,\epsilon\sqrt{E^d(t)} .
\end{align*}
Thus $E^d(t)$ controls the vertical derivative of the potential
after subtracting the first harmonic extensions. In particular,
\begin{align*}
 \phi(t,x,y)-\phi(t,x,0)
 &=(\e^{-|y|}-1)\sum_{|k|=1}\phi_k(t,0)\e^{\ii kx}\\
 &\quad+\int_0^y\partial_\eta\left(\phi(t,x,\eta)
          -\sum_{|k|=1}\phi_k(t,0)\e^{\ii kx-|\eta|}\right)\dd\eta .
\end{align*}
Using $1-\e^{-|y|}\le|y|$ for the first term and Cauchy--Schwarz
for the second gives
\[
 \|\phi(t,\cdot,y)-\phi(t,\cdot,0)\|_{L_x^2}
 \lesssim\epsilon |y|+\epsilon |y|^{1/2}\sqrt{E^d(t)} .
\]
Since
\[
 |w^{3/2}-\widetilde w^{3/2}|
 \lesssim |\phi(t,x,y)-\phi(t,x,0)|(w^{1/2}+\widetilde w^{1/2}),
\]
Cauchy--Schwarz in $x$ and \eqref{eq:sharp-three-halves-weight} give
\begin{align*}
 \left|\widetilde C_z(t)-
         \int_\R\langle\widetilde w^{3/2}\rangle_x\,\dd y\right|
 &\lesssim \epsilon^{3/2}\int_\R
    \frac{|y|+|y|^{1/2}\sqrt{E^d(t)}}{(1+|y|/\sqrt\epsilon)^3}\,\dd y\\
 &=\epsilon^2\int_\R
   \frac{\sqrt\epsilon |Y|+\epsilon^{1/4}|Y|^{1/2}\sqrt{E^d(t)}}
        {(1+|Y|)^3}\,\dd Y\\
 &\lesssim\epsilon^2\bigl(\sqrt\epsilon+\epsilon^{1/4}\sqrt{E^d(t)}\bigr),
\end{align*}
where $y=\sqrt\epsilon Y$. Finally, integration in $Y$ gives
\begin{align*}
 \int_\R\langle\widetilde w^{3/2}\rangle_x\,\dd y
 &=\epsilon^2\int_\R
      \left\langle\left(\frac{\phi(t,x,0)}{\epsilon}-z-\frac{Y^2}{2}\right)_+^{3/2}
      \right\rangle_x\dd Y\\
 &=\frac{3\sqrt{2}\pi}{8}\epsilon^2
      \left\langle\left(\frac{\phi(t,x,0)}{\epsilon}-z\right)_+^2
      \right\rangle_x .
\end{align*}
This proves \eqref{eq:sharp-three-halves-freeze}.
\end{proof}

\begin{lemma}\label{lem:sharp-defect-bound}
For the data \eqref{eq:sharp-data} and $0\le t\le c\sqrt\epsilon/\nu$,
\begin{equation}\label{eq:sharp-defect-bound}
 E^d(t)\lesssim \nu^{1/3}+\sqrt\epsilon+
 \left(\epsilon^{1/4}+\left(\frac{\nu t}{\sqrt\epsilon}\right)^{1/2}\right)
 \sqrt{E^d(t)} .
\end{equation}
In particular,
\begin{equation}\label{eq:sharp-defect-bound-closed}
 \sqrt{E^d(t)}
 \lesssim \nu^{1/6}+\epsilon^{1/4}+\left(\frac{\nu t}{\sqrt\epsilon}\right)^{1/2}.
\end{equation}
\end{lemma}

\begin{proof}
The initial trace is $\phi(0,x,0)=\epsilon\cos x$. Applying
\eqref{eq:sharp-three-halves-freeze} at $t$ and at $0$, and using
\eqref{eq:sharp-three-halves-drift} and $E^d(0)\lesssim\nu^{1/3}$,
we get, uniformly for $|z|\le2$,
\begin{align}
 &\left|\left\langle\left(\frac{\phi(t,x,0)}{\epsilon}-z\right)_+^2
                            \right\rangle_x
       -\big\langle(\cos x-z)_+^2\big\rangle_x\right| \notag\\
 &\qquad\lesssim \sqrt\epsilon+\nu^{1/3}+
 \left(\epsilon^{1/4}+\left(\frac{\nu t}{\sqrt\epsilon}\right)^{1/2}\right)
 \sqrt{E^d(t)} .
 \label{eq:sharp-three-halves-trace-moments}
\end{align}
Here $\epsilon^{1/4}\sqrt{E^d(0)}\lesssim\sqrt\epsilon+\nu^{1/3}$.

Fix $t$ and set $b=\phi_0(t,0)/\epsilon$ to remove the zero mode
of the current trace, namely,
\[
 \frac{\phi(t,x,0)}{\epsilon}-b
 =\frac{1}{\epsilon}\sum_{k\ne0}\phi_k(t,0)\e^{\ii kx}.
\]
For $\chi$ as in Lemma~\ref{lem:sharp-energy}, put
$f_b(r)=\chi(r)(r-b)^2$. The bound $|b|\lesssim1$ proved above
gives $\|f_b'''\|_{L^1}\lesssim1$. The moment estimate
\eqref{eq:sharp-three-halves-trace-moments} compares the two traces
at each common level $z$. To turn it into a comparison for $f_b$,
we integrate the difference against the single weight $f_b'''(z)$.
We therefore keep $b=\phi_0(t,0)/\epsilon$ fixed when evaluating
the test function on the initial trace $\cos x$.
Two integrations by parts give
\[
 \frac12\int_{-\infty}^r f_b'''(z)(r-z)^2\,\dd z
 =\int_{-\infty}^r f_b''(z)(r-z)\,\dd z
 =\int_{-\infty}^r f_b'(z)\,\dd z
 = f_b(r).
\]
Since $f_b'''$ has support in $[-2,2]$, Fubini's theorem yields
\begin{align*}
 &\left\langle f_b\left(\frac{\phi(t,x,0)}{\epsilon}\right)\right\rangle_x
        -\langle f_b(\cos x)\rangle_x\\
 &\quad=\frac12\int_{-2}^2 f_b'''(z)
 \left[\left\langle\left(\frac{\phi(t,x,0)}{\epsilon}-z\right)_+^2
                           \right\rangle_x
        -\big\langle(\cos x-z)_+^2\big\rangle_x\right]\dd z .
\end{align*}
The cutoff only decreases the squared centered trace at time $t$.
Using $0\le\chi\le1$ and Parseval's identity, we obtain
\[
 \left\langle f_b\left(\frac{\phi(t,x,0)}{\epsilon}\right)\right\rangle_x
 \le \left\langle\left|\frac{\phi(t,x,0)}{\epsilon}-b\right|^2\right\rangle_x
 =\frac{1}{\epsilon^2}\sum_{k\ne0}|\phi_k(t,0)|^2 .
\]
At the initial time, $\chi(\cos x)=1$. Since $\langle\cos x\rangle_x=0$,
the fixed shift contributes a nonnegative term to the initial average,
namely,
\[
 \langle f_b(\cos x)\rangle_x
 =\langle\cos^2 x\rangle_x-2b\langle\cos x\rangle_x+b^2
 =\tfrac12+b^2 .
\]
Combining these two bounds with the Fubini identity and
\eqref{eq:sharp-three-halves-trace-moments} gives
\begin{align*}
 \frac{1}{\epsilon^2}\sum_{k\ne0}|\phi_k(t,0)|^2
 &\ge \left\langle f_b\left(\frac{\phi(t,x,0)}{\epsilon}\right)\right\rangle_x\\
 &\ge \frac12+b^2-C\biggl[\sqrt\epsilon+\nu^{1/3}
     +\left(\epsilon^{1/4}+\left(\frac{\nu t}{\sqrt\epsilon}\right)^{1/2}\right)
       \sqrt{E^d(t)}\biggr].
\end{align*}
Since $E(0)/\epsilon^2=1+E^d(0)=1+O(\nu^{1/3})$,
\eqref{eq:sharp-defect-trace} gives \eqref{eq:sharp-defect-bound}.
Young's inequality absorbs the term linear in $\sqrt{E^d(t)}$
and proves \eqref{eq:sharp-defect-bound-closed}.
\end{proof}

\begin{proof}[Proof of Theorem~\ref{main:sharpness}]
The data \eqref{eq:sharp-data} have the required mode support and
initial norm. Lemma~\ref{lem:sharp-energy} gives global existence,
and Lemma~\ref{lem:sharp-lower} gives \eqref{eq:sharp-nonzero-lower}.

By \eqref{eq:sharp-defect} and \eqref{eq:sharp-defect-bound-closed}, decreasing
$c,\epsilon_0,\nu_0$ if necessary gives
\[
 2\sum_{|k|=1}|\phi_k(t,0)|^2
 =E(0)-\epsilon^2E^d(t)\gtrsim\epsilon^2 .
\]
Using \eqref{eq:sharp-trace-ideal-pairing} on $S_k=G_k-F_k$ and
\eqref{eq:sharp-fast-trace-mode} on $F_k$, we obtain
\[
 \epsilon\lesssim\left(\sum_{|k|=1}|\phi_k(t,0)|^2\right)^{1/2}
 \lesssim \|S(t)\|_2+\nu^{1/6}\epsilon .
\]
Absorbing the last term gives $\|S(t)\|_2\gtrsim\epsilon$.
Combining this with \eqref{eq:sharp-fast-from-defect} and
\eqref{eq:sharp-defect-bound-closed} proves \eqref{eq:sharp-fast-ratio}.

Since $G=S+F$, the estimates \eqref{eq:gevrey-slow} and
\eqref{eq:gevrey-fast} imply \eqref{eq:sharp-ed} by \eqref{eq:biot},
$|k|\ge1$, and $\tau(t)>0$. To test that estimate at a larger
amplitude, fix $\max\{0,\beta\}<\alpha<2/3$ and take
$\epsilon=\nu^\alpha$. Then $\epsilon_{\rm in}=o(\nu^\beta)$.
At $t=c\sqrt{\epsilon}/\nu$, \eqref{eq:sharp-nonzero-lower} gives
for every $\gamma>0$
\[
 \frac{\|(u_{\nezero},h_{\nezero})(t)\|_2}
      {\epsilon_{\rm in}\e^{-\gamma\nu^{2/3}t}}
 \gtrsim \e^{\gamma c(\epsilon/\nu^{2/3})^{1/2}}
 \longrightarrow\infty .
\]
Thus these data violate \eqref{eq:sharp-ed} for every fixed
$C_*,\gamma>0$ as $\nu\to0$.
\end{proof}

\noindent{\bf Conflict of interest}  The authors declare that they have no conflict of interest. 

\noindent{\bf Data availability} Data sharing is not applicable to this article as no datasets were generated or analyzed during the current study.

\noindent{\bf Disclosure of AI assistance} Some of the key ideas underlying the proofs in this paper emerged from discussions between the authors and an AI system(ChatGPT 6.0). The authors also used the AI tools (ChatGPT 6.0 and DeepSeek V4.1) to help double check the proof. The authors take full responsibility for the accuracy of the entire paper, including the correctness of all mathematical statements and proofs.

\bibliographystyle{plain} 
\bibliography{references}

@article{lozier2003nist,
  title={NIST digital library of mathematical functions},
  author={Lozier, Daniel W},
  journal={Annals of Mathematics and Artificial Intelligence},
  volume={38},
  number={1},
  pages={105--119},
  year={2003},
  publisher={Springer}
}

@article{chen20221,
  title={The 1-dimensional nonlinear {S}chr{\"o}dinger equation with a weighted $L^1$ potential},
  author={Chen, Gong and Pusateri, Fabio},
  journal={Analysis \& PDE},
  volume={15},
  number={4},
  pages={937--982},
  year={2022},
  publisher={Mathematical Sciences Publishers}
}

@article{ZhaiZhangZhao2021,
	author = {Cuili Zhai and Zhifei Zhang and Weiren Zhao},
	journal = {Archive for Rational Mechanics and Analysis},
	month = {sep},
	number = {3},
	pages = {1317--1394},
	publisher = {Springer Science and Business Media {LLC}},
	title = {Long-Time Behavior of {A}lfv{\'{e}}n Waves in a Flowing Plasma: Generation of the Magnetic Island},
	volume = {242},
	year = 2021}

@article{BC2017,
	author = {Bedrossian, Jacob and Coti Zelati, Michele},
	journal = {Archive for Rational Mechanics and Analysis},
	issn = {0003-9527},
	number = {3},
	pages = {1161--1204},
	title = {Enhanced dissipation, hypoellipticity, and anomalous small noise inviscid limits in shear flows},
	volume = {224},
	year = {2017}}

@article{BM2015,
	author = {Bedrossian, Jacob and Masmoudi, Nader},
	journal = {Publications Math\'{e}matiques. Institut de Hautes \'{E}tudes Scientifiques},
	issn = {0073-8301},
	pages = {195--300},
	title = {Inviscid damping and the asymptotic stability of planar shear flows in the 2{D} {E}uler equations},
	volume = {122},
	year = {2015}}

@article{MasmoudiZhao2019,
	author = {Masmoudi, Nader and Zhao, Weiren},
	journal = {Annales de l'Institut Henri Poincar\'e C, Analyse Non lin\'eaire},
	number = {2},
	pages = {245-325},
	title = {Stability threshold of two-dimensional {C}ouette flow in {S}obolev spaces},
	volume = {39},
	year = {2022}}

@article{RenZhao2017,
	author = {Ren, Siqi and Zhao, Weiren},
	journal = {SIAM Journal on Mathematical Analysis},
	issn = {0036-1410},
	number = {3},
	pages = {2101--2137},
	title = {Linear damping of {A}lfv\'{e}n waves by phase mixing},
	volume = {49},
	year = {2017}}

@article{Wei2021,
	author = {Wei, Dongyi},
	fjournal = {Science China. Mathematics},
	journal = {Sci. China Math.},
	number = {3},
	pages = {507--518},
	title = {Diffusion and mixing in fluid flow via the resolvent estimate},
	volume = {64},
	year = {2021}}

@article{liu2022linear,
  title={Linear damping and depletion in flowing plasma with strong sheared magnetic fields},
  author={Liu, Han and Masmoudi, Nader and Zhai, Cuili and Zhao, Weiren},
  journal={Journal de Math{\'e}matiques Pures et Appliqu{\'e}es},
  volume={158},
  pages={1--41},
  year={2022},
  publisher={Elsevier}
}

@article{liMasmoudiZhao2022asymptotic,
  title={Asymptotic stability of two-dimensional {C}ouette flow in a viscous fluid},
  author={Li, Hui and Masmoudi, Nader and Zhao, Weiren},
  journal={Archive for Rational Mechanics and Analysis},
  volume={249},
  year={2025}
}

@article{BMV2016,
	author = {Bedrossian, Jacob and Masmoudi, Nader and Vicol, Vlad},
	journal = {Archive for Rational Mechanics and Analysis},
	issn = {0003-9527},
	number = {3},
	pages = {1087--1159},
	title = {Enhanced dissipation and inviscid damping in the inviscid limit of the {N}avier-{S}tokes equations near the two dimensional {C}ouette flow},
	volume = {219},
	year = {2016}}

@article{bardos1988longtime,
  title={Longtime dynamics of a conductive fluid in the presence of a strong magnetic field},
  author={Bardos, Claude and Sulem, Catherine and Sulem, P-L},
  journal={Transactions of the American Mathematical Society},
  volume={305},
  number={1},
  pages={175--191},
  year={1988}
}

@article{cai2018global,
  title={Global well-posedness of the incompressible magnetohydrodynamics},
  author={Cai, Yuan and Lei, Zhen},
  journal={Archive for Rational Mechanics and Analysis},
  volume={228},
  number={3},
  pages={969--993},
  year={2018},
  publisher={Springer}
}

@article{wei2017global,
  title={Global well-posedness of the {MHD} equations in a homogeneous magnetic field},
  author={Wei, Dongyi and Zhang, Zhifei},
  journal={Analysis \& PDE},
  volume={10},
  number={6},
  pages={1361--1406},
  year={2017},
  publisher={Mathematical Sciences Publishers}
}

@article{cai2026global,
  title={Global nonlinear stability of the 2D incompressible viscous non-resistive {MHD} under sheared magnetic field},
  author={Cai, Yuan and Han, Bin and Zhao, Na},
  journal={arXiv preprint arXiv:2606.29160},
  year={2026}
}

@article{ren2014global,
  title={Global existence and decay of smooth solution for the 2-D MHD equations without magnetic diffusion},
  author={Ren, Xiaoxia and Wu, Jiahong and Xiang, Zhaoyin and Zhang, Zhifei},
  journal={Journal of Functional Analysis},
  volume={267},
  number={2},
  pages={503--541},
  year={2014},
  publisher={Elsevier}
}

@article{zhao2024asymptotic,
  title={Asymptotic stability of Couette flow in a strong uniform magnetic field for the Euler-MHD system},
  author={Zhao, Weiren and Zi, Ruizhao},
  journal={Archive for Rational Mechanics and Analysis},
  volume={248},
  number={3},
  pages={47},
  year={2024},
  publisher={Springer}
}

@article{wang2026stability,
  title={The stability threshold for 2D MHD equations around Couette with general viscosity and magnetic resistivity},
  author={Wang, Fei and Zhang, Zeren},
  journal={Journal of Differential Equations},
  volume={462},
  pages={114166},
  year={2026},
  publisher={Elsevier}
}

@article{jin2025stability,
  title={Stability threshold of Couette flow for 2D MHD equations in the Sobolev space},
  author={Jin, Jiakun and Ren, Xiaoxia and Wei, Dongyi},
  journal={Nonlinearity},
  volume={38},
  number={5},
  pages={055009},
  year={2025}
}

@article{knobel2025suppression,
  title={Suppression of fluid echoes and Sobolev stability threshold for 2D dissipative fluid equations around Couette flow},
  author={Knobel, Niklas},
  journal={arXiv preprint arXiv:2505.23391},
  year={2025}
}

@article{dolce2024stability,
  title={Stability Threshold of the 2D Couette Flow in a Homogeneous Magnetic Field Using Symmetric Variables: M. Dolce},
  author={Dolce, Michele},
  journal={Communications in Mathematical Physics},
  volume={405},
  number={4},
  pages={94},
  year={2024},
  publisher={Springer}
}

@article{hirota2005resonance,
  title={Resonance between continuous spectra: Secular behavior of {A}lfv{\'e}n waves in a flowing plasma},
  author={Hirota, M and Tatsuno, T and Yoshida, Z},
  journal={Physics of plasmas},
  volume={12},
  number={1},
  year={2005},
  publisher={AIP Publishing}
}

@article{ren2021long,
  title={Long time behavior of Alfv{\'e}n waves in flowing plasma: the destruction of the magnetic island},
  author={Ren, Siqi and Wei, Dongyi and Zhang, Zhifei},
  journal={SIAM Journal on Mathematical Analysis},
  volume={53},
  number={5},
  pages={5548--5579},
  year={2021},
  publisher={SIAM}
}

@article{chen1991sufficient,
  title={A sufficient condition for the ideal instability of shear flow with parallel magnetic field},
  author={Chen, Xiao Ling and Morrison, Phillip J},
  journal={Physics of Fluids B: Plasma Physics},
  volume={3},
  number={4},
  pages={863--865},
  year={1991},
  publisher={American Institute of Physics}
}

@article{heyvaertsPriest1983coronal,
  author = {Heyvaerts, Jean and Priest, Eric R.},
  title = {Coronal heating by phase-mixed shear {Alfv\'en} waves},
  journal = {Astronomy and Astrophysics},
  volume = {117},
  pages = {220--234},
  year = {1983}
}

@article{hasegawaChen1974phase,
  author = {Hasegawa, Akira and Chen, Liu},
  title = {Plasma Heating by {Alfv\'en}-Wave Phase Mixing},
  journal = {Physical Review Letters},
  volume = {32},
  number = {9},
  pages = {454--456},
  year = {1974},
  doi = {10.1103/PhysRevLett.32.454}
}

@article{stern1963joint,
  author = {Stern, Melvin E.},
  title = {Joint Instability of Hydromagnetic Fields which are Separately Stable},
  journal = {The Physics of Fluids},
  volume = {6},
  number = {5},
  pages = {636--642},
  year = {1963},
  doi = {10.1063/1.1706793}
}

@article{knobelZillinger2025horizontal,
  author = {Knobel, Niklas and Zillinger, Christian},
  title = {On the {Sobolev} Stability Threshold for the {2D MHD} Equations with Horizontal Magnetic Dissipation},
  journal = {Journal of Nonlinear Science},
  volume = {35},
  pages = {54},
  year = {2025},
  doi = {10.1007/s00332-025-10148-5}
}

@misc{knobel2024nonresistive,
  author = {Knobel, Niklas},
  title = {{Sobolev} Stability for the {2D MHD} Equations in the Non-Resistive Limit},
  year = {2024},
  eprint = {2401.12548},
  archivePrefix = {arXiv},
  primaryClass = {math.AP},
  note = {arXiv:2401.12548},
  doi = {10.48550/arXiv.2401.12548}
}

@article{boffetta2000large,
  author = {Boffetta, G. and Celani, A. and Prandi, R.},
  title = {Large scale instabilities in two-dimensional magnetohydrodynamics},
  journal = {Physical Review E},
  volume = {61},
  number = {4},
  pages = {4329--4335},
  year = {2000},
  doi = {10.1103/PhysRevE.61.4329}
}

@article{rutherford1973tearing,
  author = {Rutherford, P. H.},
  title = {Nonlinear growth of the tearing mode},
  journal = {The Physics of Fluids},
  volume = {16},
  number = {11},
  pages = {1903--1908},
  year = {1973},
  doi = {10.1063/1.1694232}
}

@misc{faracoLindberg2018subsolutions,
  author = {Faraco, Daniel and Lindberg, Sauli},
  title = {Magnetic helicity and subsolutions in ideal {MHD}},
  year = {2018},
  eprint = {1801.04896},
  archivePrefix = {arXiv},
  note = {arXiv:1801.04896}
}

@article{isichenkoGruzinov1994relaxation,
  author = {Isichenko, M. B. and Gruzinov, A. V.},
  title = {Isotopological relaxation, coherent structures, and {Gaussian} turbulence in two-dimensional ({2-D}) magnetohydrodynamics ({MHD})},
  journal = {Physics of Plasmas},
  volume = {1},
  number = {6},
  pages = {1802--1816},
  year = {1994},
  doi = {10.1063/1.870634}
}

@article{ottoWestdickenberg2014relaxation,
  author = {Otto, Felix and Westdickenberg, Maria G.},
  title = {Relaxation to Equilibrium in the One-Dimensional {Cahn--Hilliard} Equation},
  journal = {SIAM Journal on Mathematical Analysis},
  volume = {46},
  number = {1},
  pages = {720--756},
  year = {2014},
  doi = {10.1137/130925517}
}

\end{document}